\documentclass[11pt,a4paper]{article}

\usepackage[margin=2.7cm]{geometry}
\usepackage{xcolor}
\usepackage{amsmath,amssymb,amsthm,mathtools}
\usepackage{enumitem}
\usepackage[colorlinks=true,linkcolor=blue!50!black,citecolor=blue!50!black,urlcolor=blue!50!black]{hyperref}
\usepackage{booktabs}

\usepackage{tikz}
\usetikzlibrary{calc,patterns}
\usepackage{subcaption}

\newtheorem{theorem}{Theorem}[section]
\newtheorem{proposition}[theorem]{Proposition}
\newtheorem{lemma}[theorem]{Lemma}
\newtheorem{corollary}[theorem]{Corollary}
\theoremstyle{definition}
\newtheorem{question}[theorem]{Question}
\newtheorem{definition}[theorem]{Definition}
\newtheorem{assumption}[theorem]{Assumption}
\theoremstyle{remark}
\newtheorem{remark}[theorem]{Remark}
\newtheorem{example}[theorem]{Example}

\newcommand{\R}{\mathbb{R}}
\newcommand{\PP}{\mathbb{P}}
\newcommand{\EE}{\mathbb{E}}
\newcommand{\cP}{\mathcal{P}}
\newcommand{\1}{\mathbf{1}}
\renewcommand{\Cap}{\operatorname{Cap}}
\newcommand{\dist}{\operatorname{dist}}
\newcommand{\CR}{\operatorname{CR}}
\newcommand{\diam}{\operatorname{diam}}
\newcommand{\eps}{\varepsilon}

\numberwithin{equation}{section}

\title{Capacity criteria for hitting probabilities\\
with applications to Brownian loop soups and SLE}

\author{Yifan Gao\thanks{Institute for Theoretical Sciences, Westlake University}
\qquad \qquad
Haoyu Liu\thanks{School of Mathematical Sciences, Peking University}
\qquad \qquad
Zijie Zhuang\thanks{Section of Mathematics, University of Geneva}}
\date{\today}

\begin{document}
\maketitle

\begin{abstract}
Let $X$ be a random closed subset of $\R^d$. We give general criteria under which
\[
    \PP(X \cap K \neq \emptyset) \asymp \Cap_g(K)
\]
uniformly over compact sets $K$ contained in a fixed bounded domain, where $\Cap_g$ is the capacity associated with a radial kernel $g$. The criteria consist of one- and two-point estimates for small balls and a lower bound on the joint hitting probability of any two closed subsets of a small ball.

We apply these criteria to Brownian loop soups in dimensions two and three, where $X$ is the closure of the union of the clusters that intersect a fixed circle or sphere. In dimension two, at intensity $\alpha\in(0,1/2]$, the kernel is $g(r)=|\log r|^{1-\alpha}$. In dimension three, at intensities for which the one-arm probability tends to zero, the kernel is $g(r)=r^{-\xi}$, where $\xi$ is the one-arm exponent. We also apply the criteria to chordal SLE$_\kappa$ for $0<\kappa \le 6$, with kernel $g(r)=r^{\kappa/8-1}$. For $\kappa \in (4,6]$, we assume the convergence of critical FK interfaces to SLE$_\kappa$. The SLE result partly answers a problem of Schramm.
\end{abstract}

\tableofcontents

\section{Introduction}

A basic problem in random geometry is to estimate the probability that a random set intersects a given compact set. For Brownian motion, a compact set that is hit with probability zero (from any starting point outside it) is called a \emph{polar} set. Kakutani's theorem~\cite{Kak44,DEK50} characterizes polar sets precisely as those of zero capacity. More generally, we have the following quantitative result~\cite[Theorem 8.24]{MP10}. For $d \ge 2$, let $B$ be a $d$-dimensional Brownian motion started at the origin, let $\tau$ be its first exit time from the unit ball, and fix a closed cube $Q$ inside the ball at positive distance from the origin. Set $g_d(r)=r^{2-d}$ for $d \ge 3$ and $g_2(r)=\log(1/r)$ for $d=2$. Then, uniformly over compact $K \subset Q$,
\[
    \PP \bigl(B([0,\tau]) \cap K \neq \emptyset \bigr) \asymp \Cap_{g_d}(K).
\]
Here $\Cap_{g_d}(K)$ is the $g_d$-capacity of $K$, that is, the reciprocal of the infimum of the $g_d$-energy over all probability measures on $K$; see~\eqref{eq:capacity} for a precise definition.

A central motivation for this work is Schramm's question~\cite[Problem 7.2]{Sch07} about which compact sets are hit with positive probability by chordal SLE$_\kappa$.
For planar Brownian loop soups, Jego, Lupu, and Qian~\cite{JLQ25} and Enguehard~\cite{Enguehard26} studied the analogous question for cluster closures in terms of capacities associated with logarithmic kernels.

Two random closed sets are said to be \emph{intersection-equivalent} in $Q$ if their probabilities of intersecting a deterministic compact set $K \subset Q$ are comparable with constants uniform in $K$. Peres~\cite{Peres96} showed that the trace of Brownian motion in such a cube is intersection-equivalent to the limit set of dyadic fractal percolation with a suitable choice of retention probabilities. For $d \ge 3$, each child of a surviving cube is retained independently with probability $2^{2-d}$, while for $d=2$ the retention probability depends on the generation; see~\cite[Theorem 9.14]{MP10}.

A related question was considered by Cai, Guo, Li, and Zeng~\cite{CGLZ26} for critical sign clusters of the metric-graph Gaussian free field. They showed that the normalized hitting probabilities of these clusters are comparable to Bessel--Riesz capacities in dimensions $d \ge 3$ with $d \neq 6$.
Intersection equivalence has also been established for some discrete random sets. Asselah, Okada, Schapira, and Sousi~\cite{AOSS25} showed that, for $d \ge 5$, the one-sided range of a critical branching random walk with finite offspring variance, conditioned to survive forever, is intersection-equivalent to the Minkowski sum of the ranges of two independent simple random walks on $\mathbb Z^d$. In dimensions $d>6$, assuming the mean-field estimate for the percolation two-point function, Schapira~\cite{Sch26} proved an analogous comparison between a critical bond percolation cluster and the range of an unconditioned critical branching random walk. See also~\cite{FS89,KS99,DN04,BCP25} for related results.

The aim of this paper is to establish an analogous capacity comparison for general random closed sets in a unified framework. Let $X$ be a random closed subset of $\R^d$, $d \ge 1$. For a compact set $A \subset \R^d$, write
\[
    H_A=\{X \cap A \neq \emptyset\}, \qquad p(A)=\PP(H_A).
\]
Suppose the probability that $X$ intersects a ball of radius $r$ (i.e., the one-arm probability) is of order $1/g(r)$ for small $r$. Then a natural candidate for comparison with $p(A)$ is the $g$-capacity $\Cap_g(A)$. In this paper, we give a general criterion in terms of local hitting probabilities, under which
\[
    p(A) \asymp \Cap_g(A)
\]
uniformly over compact sets $A$ contained in a fixed bounded domain.

\subsection{Kernels and capacity}\label{sec:kernels}

In general, a kernel is a measurable function $G:\R^d \times \R^d \to (0,\infty]$. For typical applications in potential theory, it has the radial form $G(x,y)=g(|x-y|)$ for some nonincreasing function $g$. We refer to $g$ itself as the kernel and impose an additional doubling condition~\eqref{eq:doubling}, which holds for many standard kernels.

\begin{definition}[Kernel]\label{def:kernel}
A \emph{kernel} is a continuous nonincreasing function $g:(0,\infty) \to (0,\infty)$ such that $g(r) \to \infty$ as $r \downarrow 0$ and, for some $C_g<\infty$,
\begin{equation}\label{eq:doubling}
    g(r/2) \le C_g\, g(r) \qquad \text{for every } r>0.
\end{equation}
We set $g(0)=\infty$.
\end{definition}

For a fixed bounded domain $D$, two kernels that are comparable near zero are comparable on $(0,\diam D]$ by positivity and continuity. It follows from the definitions below that they give comparable energies for measures supported in $D$ and comparable capacities for compact sets $K \subset D$, with constants independent of the measure and of $K$. Therefore, in practice, it is often convenient to specify the kernel $g$ only near $0$ and extend it by a constant beyond some value. Such a truncation also preserves the doubling condition~\eqref{eq:doubling} for all $r>0$.

\begin{example}\label{ex:kernels}
\begin{enumerate}[label=(\alph*)]
    \item $g(r)=(r \wedge 1)^{-s}$ with $s>0$ is a kernel with $C_g=2^s$.
    \item $g(r)=|\log(r\wedge\frac{1}{2})|^\beta$ with $\beta>0$ is a kernel with $C_g=2^\beta$.
\end{enumerate}
\end{example}

For a nonzero finite positive Borel measure $\mu$, its \emph{$g$-energy} is
\begin{equation}\label{eq:energy}
    I_g(\mu)=\iint g(|x-y|)\,\mu(dx)\,\mu(dy) \in (0,\infty].
\end{equation}
Since $g(0)=\infty$, every measure with an atom has infinite energy. For a Borel set $A\subseteq\mathbb{R}^d$, we define its \emph{$g$-capacity} by
\begin{equation}\label{eq:capacity}
    \Cap_g(A)=\Bigl[\inf_{\mu \in \cP(A)} I_g(\mu) \Bigr]^{-1},
\end{equation}
where $\mathcal{P}(A)$ denotes the set of probability measures $\mu$ on $A$. We use the conventions $1/\infty=0$ and set $\Cap_g(\emptyset)=0$. If $A\subseteq B$ are Borel sets, then $\mathcal{P}(A)\subseteq\mathcal{P}(B)$ and hence $\Cap_g(A)\le\Cap_g(B)$.

\subsection{Capacity criteria}\label{sec:criterion-setup}

Let $X$ be a random closed subset of $\R^d$, $d \ge 1$, and let $g$ be a kernel as in Definition~\ref{def:kernel}. Fix a bounded domain $D \subset \R^d$ and a radius $\eps_0>0$. For a deterministic compact set $A \subset \R^d$, recall that $H_A=\{X \cap A \neq \emptyset\}$ and $p(A)=\PP(H_A)$. We write $\overline{B(x,r)}$ for the closed Euclidean ball of radius $r$ centered at $x$.

\begin{assumption}[One-point lower bound]\label{ass:P1}
There exists $c_1>0$ such that for every $x \in D$ and $0<\eps \le \eps_0$,
\[
    \PP\bigl(H_{\overline{B(x,\eps)}}\bigr) \ge \frac{c_1}{g(\eps)}. \tag{P1} \label{eq:P1}
\]
\end{assumption}

\begin{assumption}[Two-point upper bound]\label{ass:P2}
There exists $C_1<\infty$ such that for all $x,y\in D$ and $0<\eps \le \eps_0$,
\[
    \PP\bigl(H_{\overline{B(x,\eps)}} \cap H_{\overline{B(y,\eps)}}\bigr) \le C_1\,\frac{g(|x-y| \vee \eps)}{g(\eps)^2}. \tag{P2} \label{eq:P2}
\]
\end{assumption}

\begin{assumption}[Joint hitting lower bound]\label{ass:J}
There exists $c_2>0$ such that for every $z \in D$, every $0<r \le \eps_0$, and any two closed subsets $A,B$ of $\overline{B(z,r)}$,
\[
    \PP(H_A \cap H_B) \ge c_2\,g(r)\,p(A)\,p(B). \tag{J} \label{eq:J}
\]
\end{assumption}

We now state our main result.

\begin{theorem}\label{thm:main}
Let $X$ be a random closed subset of $\R^d$ and let $g$ be a kernel. Fix a bounded domain $D \subset \R^d$ and $\eps_0>0$.
\begin{enumerate}[label=(\roman*)]
    \item\label{it:lower} If~\eqref{eq:P1} and~\eqref{eq:P2} hold, then for every compact $K\subset D$,
    \[
        \PP(X \cap K \neq \emptyset) \ge \frac{c_1^2}{C_1}\,\Cap_g(K).
    \]
    \item\label{it:upper} If~\eqref{eq:J} holds, then there exists $C<\infty$, depending only on $d,c_2,\eps_0,C_g$ and $D$, such that for every compact $K \subset D$,
    \[
        \PP(X \cap K \neq \emptyset) \le C\,\Cap_g(K).
    \]
\end{enumerate}
In particular, under~\eqref{eq:P1},~\eqref{eq:P2}, and~\eqref{eq:J}, we have $\PP(X \cap K \neq \emptyset) \asymp \Cap_g(K)$ uniformly over compact sets $K \subset D$.
\end{theorem}

Upper bounds on hitting probabilities are often difficult to obtain when the strong Markov property at hitting times cannot be exploited as directly as in the case of Brownian motion or simple random walks. Assumption~\eqref{eq:J} provides a particularly strong lower bound on joint hitting probabilities, in that the same constant applies to any pair of closed sets $A,B$ contained in a common ball of sufficiently small radius, regardless of their relative geometry (the sets may, for instance, overlap or have substantially different diameters). We briefly discuss the role and interpretation of~\eqref{eq:J}.

\begin{remark}\label{rem:JimpliesP1}
Assumption~\eqref{eq:J} implies the one-point upper bound corresponding to~\eqref{eq:P1}. Indeed, taking $A=B$ in~\eqref{eq:J} gives $p(A) \ge c_2 g(r)p(A)^2$, so
\begin{equation}\label{eq:JP1}
    p(A) \le \frac{1}{c_2\,g(r)} \qquad \text{for every closed } A \subseteq \overline{B(z,r)},\ z \in D,\ 0<r \le \eps_0.
\end{equation}
With $A=\overline{B(z,r)}$, this is the upper bound $p(\overline{B(z,r)}) \le 1/(c_2\,g(r))$ corresponding to~\eqref{eq:P1}. The bound~\eqref{eq:JP1} is used in the proof of part~\ref{it:upper}.
\end{remark}

\begin{remark}\label{rem:interp}
Assumption~\eqref{eq:J} can be understood as a \emph{conditional} positive correlation of hitting events, up to constants. Fix $z \in D$ and $0<r \le \eps_0$, and write $H=H_{\overline{B(z,r)}}$. By~\eqref{eq:P1} and~\eqref{eq:P2} with $x=y=z$, we have $\PP(H) \asymp 1/g(r)$. Since $H_A,H_B \subset H$, under these two assumptions~\eqref{eq:J} is equivalent to
\[
    \PP(H_A \cap H_B \mid H) \gtrsim \PP(H_A \mid H)\,\PP(H_B \mid H).
\]
The FKG inequality, when applicable, gives only $\PP(H_A\cap H_B) \ge p(A)p(B)$, without the factor $g(r)$.
\end{remark}

\subsection{Applications to Brownian loop soups and SLE}\label{sec:applications}

We apply Theorem~\ref{thm:main} to four random closed sets. The kernel $g$ is logarithmic in case (a) and agrees near zero with a power kernel in cases (b)--(d), as in Example~\ref{ex:kernels}. We verify the required estimates in Sections~\ref{sec:bls}--\ref{sec:nonsimple}. For $s>0$, we write $\Cap_s$ for the capacity with kernel $g(r)=r^{-s}$.

\begin{enumerate}[label=(\alph*)]
    \item \emph{Planar Brownian loop soup.} Consider the Brownian loop soup in the unit disk $\mathbb D$ at intensity $\alpha\in(0,1/2]$. Let $X=\overline{F_\alpha}$, where $F_\alpha$ is the union of the clusters intersecting $\partial B(0,1/2)$. Let $D=B(0,1/4)$ and take $g(r)=|\log(r\wedge\frac{1}{2})|^{1-\alpha}$.
    \item \emph{Three-dimensional Brownian loop soup.} Consider the Brownian loop soup in $\R^3$ at intensity $\alpha$ in the one-arm decay regime $\mathrm{I}_0$, with one-arm exponent $\xi=\xi(\alpha)$; see~\eqref{eq:one-arm-decay-regime}. Let $X=\overline{F_\alpha}$, where $F_\alpha$ is the union of the clusters intersecting $\partial B(0,1)$. Let $g(r)=r^{-\xi}$ and $D=B(w,1)$, where $|w|=3$.
    \item \emph{Simple SLE.} Let $0<\kappa\le4$ and $s=1-\kappa/8$. Let $X$ be the trace of chordal SLE$_\kappa$ in $\mathbb D$ from $-1$ to $1$, including its endpoints. Let $g(r)=(r\wedge1)^{-s}$, and let $D$ be a domain with $\overline D\subset\mathbb D$.
    \item \emph{Non-simple SLE.} The same as (c), with $4<\kappa\le6$.
\end{enumerate}

\begin{theorem}\label{thm:applications}
In each of the above four cases, there exists $\eps_0>0$ such that $X$ satisfies~\eqref{eq:P1},~\eqref{eq:P2}, and~\eqref{eq:J}. Consequently, uniformly over compact $K\subset D$,
\[
    \PP(X \cap K \neq \emptyset) \asymp \Cap_g(K).
\]
For case (d), $\kappa \in (4,6]$, we assume the convergence of FK interfaces stated in~\cite{OAI26}.
\end{theorem}

In all four cases, the estimate extends to every Borel set $A\subset D$ in place of $K$ with the same constants, since both $p(A)$ and $\Cap_g(A)$ can be obtained by taking suprema over compact subsets of $A$.

\begin{remark}[Planar Brownian loop soup]\label{rem:planar-bls}
In case (a), Jego, Lupu, and Qian~\cite[Theorem 1.2]{JLQ25} first identified $1-\alpha$ as the one-arm exponent as follows
\[
    \mathbb P\bigl(F_\alpha\cap B(0,r)\neq\emptyset\bigr)= |\log r|^{-(1-\alpha)+o(1)} \qquad \text{as } r \downarrow 0.
\]
This estimate was recently improved to an up-to-constants bound independently in~\cite[Theorem 1.1]{Enguehard26} and~\cite[Theorem 1.5]{CaiGao26disk}; see~\eqref{eq:planar-arm}. The work~\cite{JLQ25} also initiated the study of polar sets for planar loop soup clusters, i.e., sets that are almost surely disjoint from the closure of every cluster. For the kernel $|\log r|^\beta$, the authors showed that zero capacity is necessary for polarity when $\beta>1-\alpha$ and sufficient when $0<\beta<1-\alpha$. In the case $\beta=1-\alpha$, it was proved in~\cite[Corollary 1.7]{Enguehard26} that $\Cap_g(K)=0$ whenever $K$ is polar. Now, Theorem~\ref{thm:applications}(a) implies the converse, which had remained open.
\end{remark}

\begin{remark}[Actual union of loops $F_\alpha$]\label{rem:actual}
Theorem~\ref{thm:applications}(b) concerns hitting by the closure $\overline{F_\alpha}$. For $F_\alpha$ itself, Proposition~\ref{prop:actual-hitting} gives, uniformly over compact sets $K\subset D$,
\begin{equation}\label{eq:actual-union-hitting}
    \mathbb P\bigl(F_\alpha\cap K\neq\emptyset\bigr)\asymp\Cap_{\xi;1}(K),
\end{equation}
where $\Cap_{\xi;1}(K)$ is the Riesz--Newtonian hybrid capacity obtained by restricting the infimum in the definition~\eqref{eq:capacity} of $\Cap_{r^{-\xi}}(K)$ to probability measures on $K$ with finite $r^{-1}$-energy (see~\eqref{eq:hybrid-capacity}). Since $0<\xi<1$, it follows that $F_\alpha$ hits $K$ with positive probability if and only if $\Cap_1(K)>0$. In particular, $F_\alpha$ and $\overline{F_\alpha}$ have different polar sets. For example, $F_\alpha$ almost surely avoids any fixed nondegenerate line segment in $D$, whereas $\overline{F_\alpha}$ hits it with positive probability. See Section~\ref{sec:bls-three} for further discussion of this distinction. The characterization in~\eqref{eq:actual-union-hitting} was inspired by the work of Pemantle and Peres~\cite{PemantlePeres07} on the double points of planar Brownian motion. They introduced the notion of hybrid capacity, which combines two gauge functions (see Remark~\ref{rem:hybrid-two-gauge} for details). We expect an analogous characterization to hold for planar Brownian loop soups.
\end{remark}

Schramm~\cite[Problem 7.2]{Sch07} asked for necessary or sufficient conditions for a deterministic compact set in $\overline{\mathbb H}$ to be hit with positive probability by a chordal SLE$_\kappa$ path from $0$ to $\infty$, where $0<\kappa<8$. Theorem~\ref{thm:applications} resolves Schramm's question for interior compact sets when $0<\kappa\le6$. Since a conformal map between the half-plane and the disk is bi-Lipschitz on interior compact sets, the hitting estimate in the disk carries over to the half-plane by conformal invariance. In particular, for $0<\kappa \le 4$, Theorem~\ref{thm:applications} shows that an interior compact set $K\subset\mathbb H$ is hit with positive probability if and only if $\Cap_s(K)>0$. The proof gives the same criterion for $\kappa\in(4,6]$ using convergence of FK interfaces as stated in~\cite{OAI26} (the case $\kappa=16/3$ was proved in~\cite{CDHKS14}). We expect that the case $\kappa\in(6,8)$ can also be deduced from convergence of FK interfaces as stated in~\cite{OAI26b}.

Theorem~\ref{thm:applications} also gives an affirmative answer to~\cite[Problem 8.12]{LZ26}, which asked whether the limit set of a fractal percolation process can be intersection-equivalent to SLE. For $0<\kappa\le6$, fix a closed square $Q \subset \mathbb H$. Starting with $Q$, subdivide each surviving square into four dyadic children and retain each child independently with probability $p=2^{-s}=2^{\kappa/8-1}$. Let $Y$ be the limit set and $\gamma$ the chordal SLE$_\kappa$ trace. By the hitting estimate for fractal percolation~\cite[Theorem 9.18]{MP10} and Theorem~\ref{thm:applications},
\[
    \PP(Y \cap K \neq \emptyset) \asymp \Cap_s(K) \asymp \PP(\gamma \cap K \neq \emptyset) \qquad \text{for every compact } K \subset Q.
\]
The constants are uniform in $K$, so $Y$ and $\gamma$ are intersection-equivalent in $Q$.

\subsection{Proof strategy}\label{sec:proof-strategy}

The lower bound in Theorem~\ref{thm:main} follows from the standard second-moment method. For the upper bound, we may assume that $K$ lies in a small cube, and it suffices to find $\mu\in\cP(K)$ with $I_g(\mu)\lesssim 1/p(K)$. We construct $\mu$ by merging probability measures along the tree of dyadic subcubes that meet $K$, from the leaves to the root. When we merge measures on two subsets $A,B$ of $K$, we give them weights proportional to $p(A)$ and $p(B)$. By~\eqref{eq:J}, the cross term in the energy is at most a constant times $1/p(A\cup B)-1/(p(A)+p(B))$, so an energy bound of the form $C/p(\cdot)$ is preserved at each step. Letting the depth of the tree tend to infinity, we obtain $\mu$ as a weak subsequential limit.

For Theorem~\ref{thm:applications}, the bounds~\eqref{eq:P1} and~\eqref{eq:P2} follow readily from known estimates, and the main difficulty is to obtain the factor $g(r)$ in~\eqref{eq:J}. In all four cases, we bound $\PP(H_A \cap H_B)$ from below, up to a constant, by
\[
    g(r)^{-1} \cdot g(r)p(A) \cdot g(r)p(B).
\]
The first factor is the probability that $X$ comes within distance of order $r$ of $A\cup B$. The other two bound the probabilities of hitting $A$ and $B$ from there.

For the \emph{planar Brownian loop soup}, we first use the BK inequality and the loop-splitting technique to decouple the hitting probability and obtain that $p(A)\lesssim g(r)^{-1} \mathbb P(A\leftrightarrow\partial B(z,2r))$. We then apply the FKG inequality, using a non-contractible loop in $B(z,2r)\setminus\overline{B(z,r)}$ to weld the crossings from $A$ and $B$ to a common crossing from $\partial B_{1/2}$.

For the \emph{three-dimensional Brownian loop soup}, we obtain a similar decoupling estimate and adapt the recursive argument of~\cite{Gao26} to bound local crossing probabilities in terms of expected Newtonian capacity. Together with a capacity lower bound of order $r$ for a segment of the crossing from $\partial B_1$, these estimates allow us to weld the three crossings using additional loops at a constant cost.

For SLE, a covering argument reduces~\eqref{eq:J} to sets $A,B$ which are well separated relative to their diameters (Lemma~\ref{lem:concentration}). For \emph{simple SLE}, we explore the curve from both ends towards a disk containing both sets, with radius comparable to their separation $r$. With probability $\gtrsim r^s$, the sets $A$ and $B$ then lie near opposite endpoints of the remaining curve in conformal coordinates, and they are hit independently up to a constant. We use Green's functions to compare hitting probabilities across domains, which gives a factor $r^{-s}$ for each set.

For \emph{non-simple SLE}, we use FK percolation. The interface hits a small set if there are two arms of opposite colors from this set to the boundary. We extend the two arms from each of $A$ and $B$ to prescribed locations at distance of order $r$, and join both pairs to a common pair of arms reaching the boundary. The same interface then hits both sets. The convergence of interfaces transfers the bound to SLE.

The rest of the paper is organized as follows. In Section~\ref{sec:criterion}, we prove Theorem~\ref{thm:main}. We then prove Theorem~\ref{thm:applications} for Brownian loop soups, simple SLE, and non-simple SLE in Sections~\ref{sec:bls}--\ref{sec:nonsimple}, respectively. Appendices~\ref{app:hybrid-capacity}--\ref{app:strong-separation} contain the proofs of a formula for the hybrid capacity, some conformal estimates, and the separation of arms in FK percolation.

\medskip
\noindent \textbf{Notation}. In this paper, we write $B(x,r)$ for the open Euclidean ball of radius $r$ centered at $x$, $\overline{B(x,r)}$ for its closure, and $B_r=B(0,r)$. We denote the unit disk and the upper half-plane by $\mathbb D$ and $\mathbb H$, respectively. For two sets $A,B \subset \mathbb R^d$, let $\dist(A,B)=\inf\{|x-y|:x\in A,y\in B\}$ and $\diam(A)=\sup\{|x-y|:x,y\in A\}$, where $|\cdot|$ denotes the Euclidean norm. We also write $\dist(x,A)=\dist(\{x\},A)$. For real numbers $a,b$, we write $a \wedge b=\min\{a,b\}$ and $a \vee b=\max\{a,b\}$.

Constants denoted by $c,c',C,C'$ may change from line to line. Constants with subscripts remain fixed within the argument in which they are introduced. For nonnegative quantities $a,b$ depending on certain variables, we write $a \lesssim b$ if $a \le Cb$ and $a \gtrsim b$ if $a \ge cb$, where the constants $c,C>0$ are independent of these variables but may depend on fixed parameters, which will be clear from the context. We write $a \asymp b$ if both $a \lesssim b$ and $a \gtrsim b$ hold.

\medskip
\noindent \textbf{Acknowledgement}. H.L.\ is partially supported by National Key R\&D Program of China (No.\ 2023YFA1010700). Z.Z.\ is funded by the ERC SPRaPaF and the Swiss FNS.

\medskip
\noindent \textbf{Statement on the use of AI}.
We began working on Schramm's question~\cite[Problem 7.2]{Sch07} for SLE in June 2025. By early 2026, we had resolved the boundary case, but progress on the bulk case remained elusive. We then turned to the Brownian loop soup, whose Poissonian structure appeared to make the analogous problem more tractable. Our first breakthrough came in late October 2026 in the setting of the three-dimensional Brownian loop soup, through extensive interactions with AI. We subsequently distilled a general framework from this argument and refined it to address the original question for SLE. We also used AI for drafting, drawing figures, and proofreading. We take full responsibility for the content of this paper.

\section{Proof of Theorem~\ref{thm:main}}\label{sec:criterion}

\subsection{Proof of the lower bound}

We first prove the lower bound for hitting probabilities under~\eqref{eq:P1} and~\eqref{eq:P2}. The argument uses the classical second-moment method (see, e.g.,~\cite{MP10}).

\begin{proof}[Proof of Theorem~\ref{thm:main}\ref{it:lower}]
Let $D$ and $\eps_0$ be as in Theorem~\ref{thm:main}, and fix a compact set $K \subset D$. If $\Cap_g(K)=0$, there is nothing to prove. Otherwise, fix a measure $\mu \in \cP(K)$ with $I_g(\mu)<\infty$. For $0<\eps \le \eps_0$, set
\[
    Z_\eps=g(\eps) \int_K \1_{H_{\overline{B(x,\eps)}}}\,\mu(dx).
\]
By~\eqref{eq:P1},
\[
    \EE Z_\eps=g(\eps) \int_K \PP\bigl(H_{\overline{B(x,\eps)}}\bigr) \,\mu(dx) \ge c_1.
\]
By~\eqref{eq:P2} and $g(t\vee\eps)\le g(t)$,
\[
    \EE[Z_\eps^2]=g(\eps)^2 \iint \PP\bigl(H_{\overline{B(x,\eps)}} \cap H_{\overline{B(y,\eps)}} \bigr)\,\mu(dx)\,\mu(dy) \le C_1 \iint g(|x-y|\vee\eps)\,\mu(dx)\,\mu(dy) \le C_1 I_g(\mu).
\]
The Paley--Zygmund inequality yields
\[
    \PP(Z_\eps>0) \ge \frac{(\EE Z_\eps)^2}{\EE[Z_\eps^2]} \ge \frac{c_1^2}{C_1 I_g(\mu)}.
\]
On the event $\{Z_\eps>0\}$, we have $\dist(X,K) \le \eps$. Since $X$ is closed and $K$ is compact, the events $\{\dist(X,K) \le \eps\}$ decrease to $H_K$ as $\eps \downarrow 0$. It follows that $p(K) \ge c_1^2/(C_1 I_g(\mu))$. Taking the supremum of the right-hand side over all such $\mu$ completes the proof.
\end{proof}

\subsection{Energy estimates on trees and dyadic cubes}

For the upper bound in Theorem~\ref{thm:main}, we start with a cube containing the compact set $K$ and subdivide it dyadically to a fixed depth. The cubes that intersect $K$ form a finite rooted tree, and the event of hitting $K$ within any nonleaf cube is the union of the corresponding events for its children. We first prove two deterministic lemmas. Lemma~\ref{lem:merge} uses a tree version of~\eqref{eq:J} to construct a probability measure on the leaves with controlled tree energy. Lemma~\ref{lem:dyadic} then transfers this bound to the (ordinary) energy of a measure on $K$ with respect to a truncated kernel.

Let $\mathcal T$ be a finite rooted tree with leaf set $\Lambda$. For a vertex $u$, let $\Lambda_u$ be the set of leaves of the subtree rooted at $u$, so that $\Lambda_i=\{i\}$ for each leaf $i$. For leaves $i,j \in \Lambda$, let $i \wedge j$ be their lowest common ancestor, with $i \wedge i=i$. Give each vertex $v \in \mathcal T$ a weight $L_v \ge 0$. For a finite measure $\nu$ on $\Lambda$, write $\nu_i=\nu(\{i\})$ for $i \in \Lambda$. We define its \emph{tree energy} by
\[
    \mathcal E_{\mathcal T}(\nu)=\sum_{i,j \in \Lambda} L_{i \wedge j}\,\nu_i\nu_j.
\]

Let $(E_i)_{i \in \Lambda}$ be a family of events on a common probability space, not necessarily pairwise disjoint. For $S \subseteq \Lambda$, write $E_S=\bigcup_{i \in S} E_i$ and $p(S)=\PP(E_S)$.

\begin{lemma}[Energy bound on finite trees]\label{lem:merge}
Suppose there are constants $C,C'>0$ such that
\begin{enumerate}[label=(T\arabic*)]
    \item\label{T1} For every leaf $i$, we have $L_i\,p(\{i\})\le C$;
    \item\label{T2} For every vertex $v$ that is not a leaf and any two disjoint nonempty sets $U_1,U_2$ of children of $v$, the leaf sets $S_\ell=\bigcup_{u \in U_\ell} \Lambda_u$, $\ell=1,2$, satisfy
    \[
        \PP(E_{S_1} \cap E_{S_2})\ge C'\,L_v\,p(S_1)\,p(S_2).
    \]
\end{enumerate}
Set $C_*=\max\{C,\,2/C'\}$. Then, for every vertex $u$ with $p(\Lambda_u)>0$, there exists a probability measure $\nu$ on $\Lambda_u$ such that
\[
    \mathcal E_{\mathcal T}(\nu) \le \frac{C_*}{p(\Lambda_u)}.
\]
\end{lemma}

\begin{proof}
We argue by induction on the height of the subtree rooted at $u$. If $u=i$ is a leaf with $p(\{i\})>0$, take $\nu=\delta_i$. By~\ref{T1}, we have $\mathcal E_{\mathcal T}(\delta_i)=L_i\le C/p(\{i\})\le C_*/p(\{i\})$.

Now suppose that $u$ is a nonleaf vertex with $p(\Lambda_u)>0$. Order its children as $u_1,\dots,u_m$ so that $p(\Lambda_{u_\ell})>0$ if and only if $\ell \le m'$. Since $E_{\Lambda_u}$ is the union of the events $E_{\Lambda_{u_\ell}}$, we have $m' \ge 1$. Let
\[
    G_t=\bigcup_{1 \le \ell \le t} \Lambda_{u_\ell}, \qquad 1 \le t \le m'.
\]
Since the events $E_{\Lambda_{u_\ell}}$ with $m'<\ell \le m$ have probability zero, we have $p(G_{m'})=p(\Lambda_u)$.

For $1 \le \ell \le m'$, the induction hypothesis gives a probability measure $\nu^{(\ell)}$ on $\Lambda_{u_\ell}$ with $\mathcal E_{\mathcal T}(\nu^{(\ell)}) \le C_*/p(\Lambda_{u_\ell})$. Starting with $\nu_1=\nu^{(1)}$, we construct probability measures $\nu_t$ on each $G_t$ such that $\mathcal E_{\mathcal T}(\nu_t)\le C_*/p(G_t)$ for $t=1,\dots,m'$.

Given such a measure $\nu_t$ for some $t<m'$, we perform the following merge step. Set
\[
    x=p(G_t)>0,\qquad y=p(\Lambda_{u_{t+1}})>0,\qquad \nu_{t+1}=\frac{x\,\nu_t+y\,\nu^{(t+1)}}{x+y}.
\]
Then $\nu_{t+1}$ is a probability measure on $G_{t+1}$. For $i \in G_t$ and $j \in \Lambda_{u_{t+1}}$, the leaves $i,j$ lie below different children of $u$, so $i \wedge j=u$. Expanding the energy and using the bounds on the two measures gives
\begin{equation}\label{eq:mixture}
\begin{aligned}
    \mathcal E_{\mathcal T}(\nu_{t+1})&=\frac{x^2\mathcal E_{\mathcal T}(\nu_t)+y^2\mathcal E_{\mathcal T}(\nu^{(t+1)})+2xyL_u}{(x+y)^2} \\
    &\le\frac{x^2\cdot C_*/x+y^2\cdot C_*/y}{(x+y)^2}+\frac{2L_uxy}{(x+y)^2}=\frac{C_*}{x+y}+\frac{2L_uxy}{(x+y)^2}.
\end{aligned}
\end{equation}
Let $q=p(G_{t+1})$. By inclusion--exclusion and~\ref{T2} with $U_1=\{u_1,\dots,u_t\}$ and $U_2=\{u_{t+1}\}$,
\[
    q=x+y-\PP\bigl(E_{G_t} \cap E_{\Lambda_{u_{t+1}}}\bigr) \le x+y-C'L_u\,xy.
\]
Since $0<q \le x+y$, it follows that
\[
    \frac{1}{q}-\frac{1}{x+y}=\frac{x+y-q}{q(x+y)}\ge\frac{C'L_u\,xy}{(x+y)^2}.
\]
Because $C'\,C_*\ge2$, the last term in~\eqref{eq:mixture} is at most $C_*(1/q-1/(x+y))$, and therefore
\[
    \mathcal E_{\mathcal T}(\nu_{t+1}) \le \frac{C_*}{x+y}+C_*\Bigl(\frac{1}{q}-\frac{1}{x+y}\Bigr)=\frac{C_*}{p(G_{t+1})}.
\]
Thus, after $(m'-1)$ merge steps, $\nu=\nu_{m'}$ has the required property, since $p(G_{m'})=p(\Lambda_u)$.
\end{proof}

\begin{remark}\label{rem:merge}
Lyons~\cite{Lyons92} also used induction on the height of the tree to obtain a capacity bound for Bernoulli percolation. In our proof, the bound in~\ref{T2} controls the cross term in~\eqref{eq:mixture}, so the induction step requires neither independence nor the Markov property.
\end{remark}

We now specialize to trees of dyadic cubes. Fix $a \in \R^d$, $\ell>0$, and an integer $n \ge 0$, and let $Q_0=a+\ell[0,1]^d$. For $0 \le k \le n$, set $\ell_k=2^{-k} \ell$. The closed dyadic subcubes of $Q_0$ of depth $k$ are
\[
    a+\ell_k\,(\mathbf j+[0,1]^d),\qquad \mathbf j\in\{0,\dots,2^k-1\}^d.
\]
Let $\mathcal T$ be a tree of such cubes rooted at $Q_0$, whose leaves all have depth $n$. For $0 \le k \le n$, write $\mathcal T_k$ for its cubes of depth $k$. Thus the leaf set of $\mathcal T$ is $\Lambda=\mathcal T_n$. For $v \in \mathcal T_k$, denote its cube by $Q_v=a+\ell_k(\mathbf j_v+[0,1]^d)$.

Let $g$ be a kernel as in Definition~\ref{def:kernel}. We assign the weights
\begin{equation}\label{eq:weights}
    L_v=f_k:=g(\ell_k) \qquad \text{for every } v \in \mathcal T_k,\ 0 \le k \le n.
\end{equation}
Since $g$ is nonincreasing, we have $f_0 \le f_1 \le \cdots \le f_n$.

For $\eta>0$, define the truncated kernel $g_\eta(t)=g(t \vee \eta)$ for $t \ge 0$. The following lemma shows that the tree energy controls the $g_{\ell_n}$-energy of the measure obtained by placing the mass of each leaf at a point in its corresponding cube. Comparisons of this type are standard; see, e.g.,~\cite{BP92,PP95,Peres96}. The reverse inequality also holds up to a constant depending only on $d$. For our purpose, however, only the upper bound is needed, which we prove by adapting the argument of~\cite[Lemma 9.20]{MP10} to finite depth.

\begin{lemma}\label{lem:dyadic}
Let $\nu$ be a finite measure on $\Lambda$.
\begin{enumerate}[label=(\alph*)]
    \item\label{dy:a} Its tree energy is $\mathcal E_{\mathcal T}(\nu)=f_0\,\nu(\Lambda)^2+\sum_{k=1}^n (f_k-f_{k-1}) \sum_{v\in\mathcal T_k}\nu(\Lambda_v)^2$.
    \item\label{dy:b} Choose $z_i \in Q_i$ for each leaf $i \in \Lambda$, and let $\mu=\sum_i \nu_i \delta_{z_i}$ be a measure on $\R^d$. Then $I_{g_{\ell_n}}(\mu) \le 5^d\,\mathcal E_{\mathcal T}(\nu)$.
\end{enumerate}
\end{lemma}

\begin{proof}
\ref{dy:a} If $i\wedge j$ has depth $q$, then $L_{i \wedge j}=f_q=f_0+\sum_{k=1}^q (f_k-f_{k-1})$. For $1 \le k \le n$, the leaves $i$ and $j$ have the same ancestor at depth $k$ if and only if $k \le q$. Multiplying by $\nu_i \nu_j$ and summing over $i,j \in \Lambda$ proves~\ref{dy:a}.

\ref{dy:b} First observe that for every $t \ge 0$,
\begin{equation}\label{eq:layer}
    g(t \vee \ell_n)\le f_0+\sum_{k=1}^n (f_k-f_{k-1})\,\1\{t<\ell_{k-1}\}.
\end{equation}
Indeed, if $t \vee \ell_n \ge \ell$, the left-hand side is at most $f_0$. Otherwise, there is a unique $k \in \{1,\dots,n\}$ such that $\ell_k \le t \vee \ell_n<\ell_{k-1}$. The left-hand side is then at most $f_k$, while the right-hand side is at least $f_0+\sum_{j=1}^k (f_j-f_{j-1})=f_k$ since $t<\ell_{k-1} \le \ell_{j-1}$ for every $1 \le j \le k$.

Fix $1 \le k \le n$. For $v,w \in \mathcal T_k$, write $v \sim w$ if $\|\mathbf j_v-\mathbf j_w\|_\infty \le 2$. For each $v$ there are at most $5^d$ such $w$ (including $v$ itself). Suppose $|z_i-z_j|<\ell_{k-1}=2\ell_k$, and let $v,w$ be the ancestors of $i$ and $j$ at depth $k$, respectively. Since $z_i \in a+\ell_k(\mathbf j_v+[0,1]^d)$ and $z_j \in a+\ell_k(\mathbf j_w+[0,1]^d)$, every coordinate of $\mathbf j_v-\mathbf j_w$ has absolute value $<3$, so $\|\mathbf j_v-\mathbf j_w\|_\infty \le 2$ and hence $v \sim w$. Summing over ordered pairs and using $2xy \le x^2+y^2$, we obtain
\[
    \sum_{i,j \in \Lambda} \nu_i\nu_j\1\{|z_i-z_j|<\ell_{k-1}\} \le \sum_{\substack{v,w \in \mathcal T_k\\ v \sim w}} \nu(\Lambda_v)\,\nu(\Lambda_w) \le 5^d \sum_{v \in \mathcal T_k} \nu(\Lambda_v)^2.
\]

Finally, we integrate~\eqref{eq:layer} with $t=|x-y|$ against $\mu(dx)\,\mu(dy)$. Since $\mu(\R^d)=\nu(\Lambda)$, applying the preceding estimate for each $1 \le k \le n$ and using~\ref{dy:a} gives $I_{g_{\ell_n}}(\mu) \le 5^d\,\mathcal E_{\mathcal T}(\nu)$.
\end{proof}

\subsection{Proof of the upper bound}\label{subsec:upper}

Assume~\eqref{eq:J}, with $D$ and $\eps_0$ as in Theorem~\ref{thm:main}. We first prove the upper bound for compact sets contained in a single small cube (Proposition~\ref{prop:local}). The general case then follows from a finite cover of $D$ by such cubes.

Put $m_d=\lceil \log_2\sqrt{d} \, \rceil$ and $c_d=C_g^{-m_d}$. By monotonicity and repeated use of~\eqref{eq:doubling},
\begin{equation}\label{eq:cd}
    g(\sqrt{d}\,\ell) \ge g(2^{m_d}\ell) \ge c_d\,g(\ell) \qquad \text{for every } \ell>0.
\end{equation}
Set $\ell_0=\eps_0/\sqrt{d}$. Among the closed cubes $\ell_0(\mathbf j+[0,1]^d)$, $\mathbf j \in \mathbb Z^d$, let $Q^1,\dots,Q^N$ be those that meet $\overline D$. These cubes cover $\overline D$, and $N$ is finite since $D$ is bounded.

\begin{lemma}\label{lem:cube}
Let $Q$ be a closed cube of side length $0<\ell \le \ell_0$ that meets $D$. Then for any two closed sets $A,B \subseteq Q$,
\begin{equation}\label{eq:Jcube}
    \PP(H_A \cap H_B) \ge c_2c_d\,g(\ell)\,p(A)\,p(B),\qquad p(A) \le \frac{1}{c_2c_d\,g(\ell)}.
\end{equation}
\end{lemma}

\begin{proof}
Choose $z \in Q \cap D$. Since $Q$ has diameter $\sqrt{d}\,\ell$, it lies in $\overline{B(z,\sqrt{d}\,\ell)}$. As $\sqrt{d}\,\ell \le \eps_0$, both bounds follow from~\eqref{eq:J} and~\eqref{eq:JP1} together with~\eqref{eq:cd}.
\end{proof}

\begin{proposition}\label{prop:local}
For every $1 \le j \le N$ and every compact set $K \subset D \cap Q^j$,
\[
    p(K)\le C_2\Cap_g(K),\qquad \text{where } C_2=\frac{2 \cdot 5^d}{c_2c_d}.
\]
\end{proposition}

\begin{proof}
We may assume $p(K)>0$. Fix $j$ and write $Q_0=Q^j$.

Fix an integer $n \ge 0$. Let $\mathcal T$ be the tree of dyadic subcubes of $Q_0$ of depth at most $n$ that meet $K$. Every cube in $\mathcal T$ of depth less than $n$ has a child that meets $K$, so the leaf set is $\Lambda=\mathcal T_n$. For each leaf $i \in \Lambda$, set $K_i=K \cap Q_i$. In applying Lemma~\ref{lem:merge}, we take $E_i$ to be the hitting event $H_{K_i}$. For $S \subseteq \Lambda$, write $K_S=\bigcup_{i \in S} K_i$. Then $E_S=H_{K_S}$, so the probability $p(S)$ in that lemma equals the hitting probability $p(K_S)$. In particular, $E_\Lambda=H_K$ and $p(\Lambda)=p(K)$.

Assign $\mathcal T$ the weights in~\eqref{eq:weights}, with $\ell_k=2^{-k} \ell_0$. Every cube in $\mathcal T$ meets $K \subset D$, so Lemma~\ref{lem:cube} applies to each of them. For a leaf $i$, the second inequality in~\eqref{eq:Jcube} gives $L_i\,p(\{i\})=f_n\,p(K_i) \le 1/(c_2c_d)$, so~\ref{T1} holds with $C=1/(c_2c_d)$. For $v\in\mathcal T_k$ with $k<n$, take two disjoint nonempty sets of children of $v$ and let $S_1,S_2$ be the corresponding unions of their leaf sets, as in~\ref{T2}. Both $K_{S_1}$ and $K_{S_2}$ are closed subsets of $Q_v$, so the first inequality in~\eqref{eq:Jcube} gives
\[
    \PP(E_{S_1} \cap E_{S_2}) \ge c_2c_d\,f_k\,p(K_{S_1})\,p(K_{S_2}).
\]
Hence~\ref{T2} holds with $C'=c_2c_d$.

Applying Lemma~\ref{lem:merge} at the root with $C_*=2/(c_2c_d)$ gives a probability measure $\nu^{(n)}$ on $\Lambda$ such that $\mathcal E_{\mathcal T}(\nu^{(n)})\le C_*/p(K)$. For each $i \in \Lambda$, choose $z_i^{(n)} \in K_i$ and set $\mu_n=\sum_i \nu^{(n)}_i \delta_{z_i^{(n)}}$. Then $\mu_n \in \cP(K)$, and Lemma~\ref{lem:dyadic}\ref{dy:b} gives
\begin{equation}\label{eq:mun}
    I_{g_{\ell_n}}(\mu_n) \le \frac{C_2}{p(K)}.
\end{equation}

By compactness of $K$, we may pass to a subsequence along which $\mu_n$ converges weakly to some $\mu \in \cP(K)$. Fix $\eta>0$. For all sufficiently large $n$, we have $\ell_n \le \eta$ and hence $g_\eta \le g_{\ell_n}$. It follows from~\eqref{eq:mun} that $I_{g_\eta}(\mu_n) \le C_2/p(K)$. Since $(x,y) \mapsto g_\eta(|x-y|)$ is bounded and continuous on $K \times K$, we get $I_{g_\eta}(\mu)\le C_2/p(K)$. Letting $\eta \downarrow 0$ and applying monotone convergence, we obtain $I_g(\mu)\le C_2/p(K)$. The claim follows from the definition of $\Cap_g(K)$.
\end{proof}

\begin{proof}[Proof of Theorem~\ref{thm:main}\ref{it:upper}]
Let $K\subset D$ be compact and write $K_j=K \cap Q^j$ for $1 \le j \le N$. Since $K=\bigcup_{j=1}^N K_j$, the union bound, Proposition~\ref{prop:local}, and monotonicity of capacity give
\[
    p(K) \le \sum_{j=1}^N p(K_j) \le C_2 \sum_{j=1}^N \Cap_g(K_j) \le NC_2\,\Cap_g(K).
\]
This proves the upper bound with $C=NC_2$.
\end{proof}

\section{Brownian loop soups}\label{sec:bls}

In this section, we give the proof of Theorem~\ref{thm:applications}(a) and~(b). We first introduce the rigorous definition of Brownian loop soups in dimension $d$. For $d\in\{2,3\}$, let
\[
    p_t(x,y)=\frac{1}{(2\pi t)^{d/2}} \exp\Bigl(-\frac{|x-y|^2}{2t}\Bigr),\qquad t>0,
\]
be the transition density of standard Brownian motion on $\mathbb R^d$, and let $\mathbb P_t^{x,x}$ denote the law of a Brownian bridge from $x$ to $x$ of duration $t$. For a domain $U\subseteq\mathbb R^d$, the Brownian loop measure in $U$ is given by
\begin{equation}\label{eq:brownian-loop-measure}
    \mu_U^{\mathrm{loop}}(d\ell)=\int_0^\infty\frac{dt}{t}\int_U p_t(x,x)\,\mathbb P_t^{x,x}(d\ell;\ell\subset U)\,dx,
\end{equation}
where loops are taken modulo circular time shift. In dimension two, we use the normalization of Lawler and Werner~\cite[Section 4.1]{LW04}. For $\alpha>0$, the Brownian loop soup $\mathcal L_U^\alpha$ is a Poisson point process with intensity measure $\alpha\mu_U^{\mathrm{loop}}$.

\begin{definition}[Clusters and closures]
Let $\mathcal L$ be a collection of loops in $\mathbb R^d$. Write $\ell\sim\ell'$ if there is a finite chain $\ell=\ell_1,\ldots,\ell_n=\ell'$ of loops in $\mathcal L$ with $\ell_i\cap\ell_{i+1}\neq\emptyset$ for $1\le i<n$. For each equivalence class $\mathcal E\in\mathcal L/{\sim}$, we define its cluster by $\mathcal C_{\mathcal E}=\bigcup_{\ell\in\mathcal E}\ell$. The collection of clusters together with their closures (taken in $\mathbb R^d$) in $\mathcal L$ are given by
\[
    \mathfrak C(\mathcal L)=\{\mathcal C_{\mathcal E}: \mathcal E\in\mathcal L/{\sim}\},\qquad \overline{\mathfrak C}(\mathcal L)=\{\overline{\mathcal C}: \mathcal C\in\mathfrak C(\mathcal L)\}.
\]
\end{definition}

Two sets $A,B\subset\mathbb R^d$ are connected in $\mathcal L$, written $A\xleftrightarrow{\;\mathcal L\;}B$, if some $\mathcal C\in\mathfrak C(\mathcal L)$ intersects both $A$ and $B$. When $\mathcal L$ is clear from the context, we write $A\leftrightarrow B$, $\mathfrak C$ and $\overline{\mathfrak C}$ for $A\xleftrightarrow{\;\mathcal L\;}B$, $\mathfrak C(\mathcal L)$ and $\overline{\mathfrak C}(\mathcal L)$, respectively.

For $\mathcal L=\mathcal L_U^\alpha$ and a fixed sphere $S\subset U$, let
\begin{equation}\label{eq:definition-F}
    F_\alpha=\bigcup\{\mathcal C\in\mathfrak C: \mathcal C\cap S\neq\emptyset\}.
\end{equation}
For a deterministic Borel set $A\subset\mathbb R^d$, we write
\[
    H_A=\{A\leftrightarrow S\}=\{F_\alpha\cap A\neq\emptyset\},\qquad \overline H_A=\{\overline{F_\alpha}\cap A\neq\emptyset\},
\]
with probabilities $p(A)$ and $\overline p(A)$, respectively. Note that $H_A=\overline H_A$ whenever $A$ is open.

\subsection{Planar Brownian loop soup}\label{sec:planar-bls}

We first prove Theorem~\ref{thm:applications}(a), which deals with the planar loop soup. In this subsection, we take $U=\mathbb D$ and $\mathcal L=\mathcal L_\mathbb D^\alpha$ with $0<\alpha\le 1/2$. Let $F_\alpha$ be defined as in~\eqref{eq:definition-F} with $S=\partial B_{1/2}$. Recall that for $t>0$ we have $g(t)=|\log(t\wedge\tfrac{1}{2})|^{1-\alpha}$ in case (a). We allow the implicit constants to depend on $\alpha$ below.

As mentioned in Remark~\ref{rem:planar-bls}, for all sufficiently small $t>0$ and uniformly in $z\in B_{1/4}$,
\begin{equation}\label{eq:planar-arm}
    p(B(z,t)) =\mathbb P(H_{B(z,t)}) = \mathbb P(F_\alpha\cap B(z,t)\neq\emptyset) \asymp g(t)^{-1},
\end{equation}
which already implies the one-point bound~\eqref{eq:P1} in Theorem~\ref{thm:applications}(a). Moreover, one can deduce~\eqref{eq:P2} directly from~\cite[Proposition B.1, (77)]{Enguehard26}. Hence, it remains to prove the joint hitting lower bound~\eqref{eq:J} to complete the proof.

\begin{proof}[Proof of Theorem~\ref{thm:applications}(a)]
For~\eqref{eq:J}, fix $z\in B_{1/4}$ and let $A,B$ be closed subsets of $\overline{B(z,r)}$. We first prove the decoupling inequality
\begin{equation}\label{eq:planar-splitting-comparison}
    p(A)\lesssim \mathbb P(A\leftrightarrow\partial B(z,2r)) \, \mathbb P(\partial B(z,4r)\leftrightarrow \partial B_{1/2}) \lesssim g(r)^{-1} \, \mathbb P(A\leftrightarrow\partial B(z,2r)).
\end{equation}
Here the second inequality follows from~\eqref{eq:planar-arm}, and the same estimate holds for $B$. We use the same proof strategy as in~\cite[Theorem 3.4]{Gao26}, which is a combination of the BK inequality and the loop-splitting technique; see also~\cite{GNQ24,GNQ25}. Note that by the BK inequality, we only need to upper bound the probability that $H_A$ occurs while $A\leftrightarrow\partial B(z,2r)$ and $\partial B(z,4r)\leftrightarrow \partial B_{1/2}$ do not occur disjointly. This event indicates that there is a loop crossing the annulus $B(z,4r)\setminus\overline{B(z,2r)}$ that intersects both $K_1$ and $K_2$, where $K_1$ is the union of the clusters in $\mathcal L_{B(z,2r)}^\alpha$ that intersect $A$, and $K_2$ is the union of the clusters in $\mathcal L_{B(z,4r)^c}^\alpha$ that intersect $\partial B_{1/2}$. It is not hard to show that the measure of such loops is bounded above by the product of the measure of loops connecting $K_1$ to $\partial B(z,3r)$ and the measure of loops connecting $\partial B(z,3r)$ to $K_2$. This implies the first inequality in~\eqref{eq:planar-splitting-comparison} immediately.

Now, adding a non-contractible loop in $B(z,2r)\setminus\overline{B(z,r)}$ (the measure of such loops is uniformly positive), and applying the FKG inequality,~\eqref{eq:planar-arm} and~\eqref{eq:planar-splitting-comparison}, we obtain
\[
    \mathbb P(H_A\cap H_B)\gtrsim \mathbb P(\partial B(z,r)\leftrightarrow \partial B_{1/2}) \, \mathbb P(A\leftrightarrow\partial B(z,2r)) \, \mathbb P(B\leftrightarrow\partial B(z,2r)) \gtrsim g(r)\,p(A)\,p(B).
\]
Apply this estimate at scale $2r$ to the closed $\delta$-neighborhoods of $A,B$, with $0<\delta<r$. By compactness, the hitting events decrease to $\overline H_A,\overline H_B$ as $\delta\downarrow0$. Since $g(2r)\asymp g(r)$, this gives~\eqref{eq:J} for $\overline{F_\alpha}$. We hence complete the proof of Theorem~\ref{thm:applications}(a).
\end{proof}

\subsection{Main results in three dimensions}\label{sec:bls-three}

We collect the main results obtained in three dimensions in this subsection, including results for both $F_\alpha$ and $\overline{F_\alpha}$, where $F_\alpha$ is the union of the clusters in $\mathcal L_{\mathbb R^3}^\alpha$ that intersect $\partial B_1$. The remaining subsections are devoted to their proofs. For the rest of this section, we take $U=\mathbb R^3$ and $S=\partial B_1$ in~\eqref{eq:definition-F}. For $0<s<3$, we write $I_s$ and $\Cap_s$ for the energy and capacity defined in~\eqref{eq:energy} and~\eqref{eq:capacity}, respectively, with $g(t)=t^{-s}$.

\begin{figure}[htbp]
\centering
\includegraphics[width=0.82\textwidth]{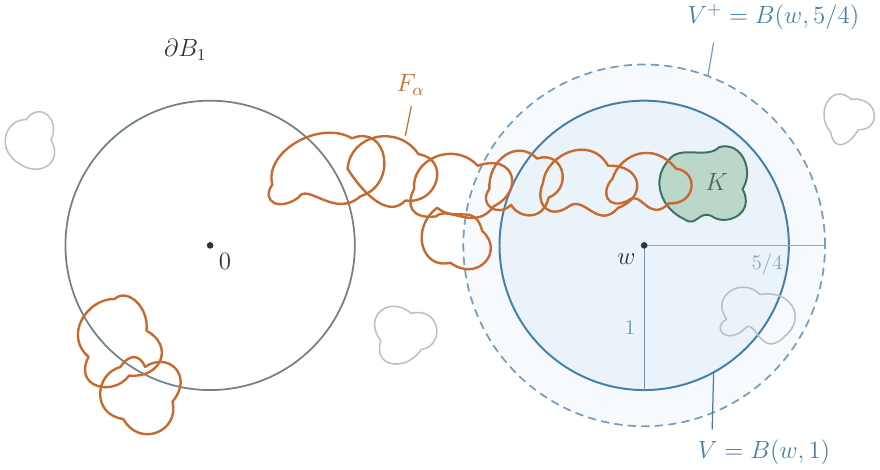}
\caption{Orange loops depict the clusters intersecting $\partial B_1$ that contribute to $F_\alpha$. The green set is a compact set $K\subset V$, shown in a configuration with $F_\alpha\cap K\neq\emptyset$.}
\label{fig:bls-geometry}
\end{figure}

Define the one-arm probability and the one-arm decay regime by
\begin{equation}\label{eq:one-arm-decay-regime}
    q_\alpha(R)=\mathbb{P} \bigl(\partial B_1 \xleftrightarrow{\;\mathcal L_{\mathbb R^3}^\alpha\;} \partial B_R\bigr), \qquad \mathrm{I}_0=\{\alpha>0:\lim_{R\to\infty}q_\alpha(R)=0\}.
\end{equation}
For $\alpha\in \mathrm{I}_0$, the one-arm exponent $\xi=\xi(\alpha)\in(0,1)$ exists by~\cite{CaiDing25,JegoLupu26}. By~\cite[Theorem 1.2]{Gao26}, we have the following up-to-constants estimate for the one-arm probability:
\[
    cR^{-\xi}\le q_\alpha(R)\le CR^{-\xi} \qquad \text{for every } R \ge 2,
\]
where $c,C>0$ depend only on $\alpha$.

We now fix $\alpha\in \mathrm{I}_0$. We also fix a point $w\in\mathbb R^3$ with $|w|=3$, and set $V=B(w,1)$ and $V^+=B(w,5/4)$. See Figure~\ref{fig:bls-geometry} for an illustration of the geometric setup. Unless otherwise stated, all constants in the remainder of this section may depend on these fixed parameters.

The next proposition gives Theorem~\ref{thm:applications}(b) and extends the capacity estimate to Borel sets.

\begin{proposition}[Closure hitting]\label{prop:closure-capacity}
The random closed set $X=\overline{F_\alpha}$ satisfies~\eqref{eq:P1},~\eqref{eq:P2} and~\eqref{eq:J} with $D=V$ and $g(t)=t^{-\xi}$. Moreover, there exist $c,C>0$, depending only on $\alpha$, such that for every Borel set $K\subset V$,
\begin{equation}\label{eq:closure-capacity}
    c\Cap_\xi(K) \le \overline{p}(K) \le C\Cap_\xi(K).
\end{equation}
\end{proposition}

For the actual union $F_\alpha$, the relevant capacity involves two kernels, as in the work of Pemantle and Peres~\cite{PemantlePeres07} on Brownian double points. For $0<s<1$ and compact $K\subset\R^3$, define the Riesz--Newtonian hybrid capacity by
\begin{equation}\label{eq:hybrid-capacity}
    \Cap_{s;1}(K)=\left[\inf_{\nu\in \mathcal P(K),\ I_1(\nu)<\infty} I_s(\nu)\right]^{-1}.
\end{equation}

The following lemma characterizes this capacity by removal of a Newtonian-polar set.

\begin{lemma}\label{lem:hybrid-removal}
For every compact $K\subset\mathbb R^3$ and $0<s<1$,
\begin{equation}\label{eq:hybrid-removal}
    \Cap_{s;1}(K) =\min_{\substack{N\subset K \ \mathrm{Borel}\\ \Cap_1(N)=0}} \Cap_s(K\setminus N),
\end{equation}
where a minimizing set is $N=K$ if $\Cap_1(K)=0$ and is given by~\eqref{eq:hybrid-polar-set} otherwise.
\end{lemma}

We use Lemma~\ref{lem:hybrid-removal} to prove the upper bound in Proposition~\ref{prop:actual-hitting}. We postponed the proof of the lemma to Appendix~\ref{app:hybrid-capacity}.

\begin{remark}[Two-gauge characterization and double points]\label{rem:hybrid-two-gauge}
To relate~\eqref{eq:hybrid-capacity} to the two-gauge construction of~\cite{PemantlePeres07}, for $0<s<1$ and $\varepsilon>0$ set
\[
    h_\varepsilon(r)=\begin{cases}
        r^{-s}, & r\ge\varepsilon, \\
        \varepsilon^{1-s}r^{-1}, & 0<r<\varepsilon,
    \end{cases} \qquad h_\varepsilon(0)=+\infty.
\]
For every compact $K\subset\mathbb R^3$,
\[
    \Cap_{h_\varepsilon}(K)\uparrow\Cap_{s;1}(K) \qquad \text{as } \varepsilon \downarrow 0.
\]
Hence, the capacity $\Cap_{s;1}$ is precisely $\Cap_{f\to g}$ in the two-gauge construction of~\cite[Proposition 2.1]{PemantlePeres07}, with $f(r)=r^{-s}$ and $g(r)=r^{-1}$.

Pemantle and Peres introduced this construction to study planar Brownian double points. For a planar Brownian motion started at $(1,0)$ and stopped upon leaving $B_3$, let $\mathcal D$ denote its set of double points. For every compact $K\subset B_{1/3}$, they proved in~\cite[Theorem 2.3]{PemantlePeres07} that
\begin{equation}\label{eq:pp-double-point-capacity}
    \mathbb P(\mathcal D\cap K\neq\emptyset) \asymp\Cap_{f\to g}(K), \qquad f(r)=|\log r|,\quad g(r)=(\log r)^2.
\end{equation}
\end{remark}

Analogous to~\eqref{eq:pp-double-point-capacity}, we next show that the actual hitting probability of $F_\alpha$ is comparable to the hybrid capacity.

\begin{proposition}[Actual hitting]\label{prop:actual-hitting}
There exist $c,C>0$, depending only on $\alpha$, such that every compact $K\subset V$ satisfies
\begin{equation}\label{eq:actual-capacity}
    c\Cap_{\xi;1}(K) \le p(K) \le C\Cap_{\xi;1}(K).
\end{equation}
\end{proposition}

Combining Proposition~\ref{prop:actual-hitting} with the definition~\eqref{eq:hybrid-capacity} and the inequality $t^{-\xi}\le1+t^{-1}$ for $t>0$, we obtain that
\[
    p(K)>0 \quad\Longleftrightarrow\quad\Cap_{\xi;1}(K)>0 \quad\Longleftrightarrow\quad\Cap_1(K)>0.
\]
Thus $F_\alpha$ and three-dimensional Brownian motion started at the origin have the same deterministic compact polar sets in $V$: a fixed compact $K\subset V$ is hit with positive probability by one if and only if it is hit with positive probability by the other. In particular, this class of polar sets is independent of $\alpha\in \mathrm{I}_0$. However, this agreement is only qualitative, and they are not intersection equivalent in the sense of~\cite[Definition 1]{Peres96}, since for a closed ball of radius $r$ in $V$ the hybrid capacity scales as $r^\xi$, whereas its Newtonian capacity is $r$.

In the following example, we show that a line can be hit by $\overline{F_\alpha}$ while it is avoided by $F_\alpha$ almost surely. However, for a sphere, the two hitting events by $\overline{F_\alpha}$ and $F_\alpha$ agree almost surely. This illustrates that the introduction of hybrid capacity is essential for $F_\alpha$.

\begin{example}[A line segment and a sphere]
Let $L\subset V$ be a nondegenerate closed line segment. Then $\Cap_1(L)=0$ and $\Cap_\xi(L)>0$, since $0<\xi<1$. Thus almost surely every Brownian loop, and hence the actual union $F_\alpha$, avoids $L$. On the other hand, by Proposition~\ref{prop:closure-capacity}, we have $\mathbb{P}(\overline{F_\alpha}\cap L\neq\emptyset) \ge c\Cap_\xi(L)>0$. This distinguishes actual contact by loops from contact with the closure.

As for a sphere, the two hitting events agree almost surely. More precisely, let $r>0$ and suppose that $\overline{B(x,r)}\subset V$. Then
\begin{equation}\label{eq:sphere-hitting-equivalence}
    \{F_\alpha\cap\partial B(x,r)\neq\emptyset\} =\{\overline{F_\alpha}\cap\partial B(x,r)\neq\emptyset\} \qquad\text{almost surely},
\end{equation}
and hence $p(\partial B(x,r))=\overline p(\partial B(x,r))$.\footnote{By Lemma~\ref{lem:cluster-local-finiteness}, if $\overline{F_\alpha}$ meets $\partial B(x,r)$, then so does the closure of some cluster $\mathcal C$ meeting $\partial B_1$. If $F_\alpha$ avoids $\partial B(x,r)$, then $\mathcal C$ lies outside $\overline{B(x,r)}$ and hence $\dist(x,\mathcal C)=r$. To see that this event has probability zero, fix $x$ and consider the random set $D_x=\{\dist(x,\mathcal C):\mathcal C\in\mathfrak C\} \cap(0,\infty)$. The preceding argument gives, almost surely,
\[
    \{\overline{F_\alpha}\cap\partial B(x,r)\neq\emptyset, \ F_\alpha\cap\partial B(x,r)=\emptyset\} \subseteq \{\dist(x,\mathcal C)=r \text{ for some } \mathcal C\in\mathfrak C\} =\{r\in D_x\}.
\]
The set $D_x$ is almost surely countable because there are only countably many clusters. By scale invariance, we have $D_x\overset{\mathrm d}=\lambda D_x$ and $\mathbb P(t\in D_x)=\mathbb P(1\in D_x)$ for every $t>0$. Therefore,
\[
    0=\mathbb E\bigl[\operatorname{Leb}(D_x\cap[1,2])\bigr] =\int_1^2\mathbb P(t\in D_x)\,dt=\mathbb P(1\in D_x).
\]
Hence $\mathbb P(r\in D_x)=0$ for the fixed radius $r$, proving~\eqref{eq:sphere-hitting-equivalence}.}
\end{example}

Before going further, we discuss the effect of exchanging the order of taking closure and union in the definition of $\overline{F_\alpha}$. Similar to~\eqref{eq:definition-F}, we can define
\[
    \widehat F_\alpha =\bigcup\{\overline{\mathcal C}: \mathcal C\in\mathfrak C,\ \overline{\mathcal C} \cap \partial B_1\neq\emptyset\}.
\]
Almost surely,
\[
    \overline{F_\alpha}=\widehat F_\alpha\cup \partial B_1, \qquad \overline{F_\alpha}\setminus \partial B_1=\widehat F_\alpha\setminus \partial B_1.\,\mbox{\footnotemark}
\]
\footnotetext{This property can be deduced following a similar argument as~\eqref{eq:sphere-hitting-equivalence} and the local finiteness of clusters in Lemma~\ref{lem:cluster-local-finiteness}.}%
In particular, $\overline{F_\alpha}\cap V=\widehat F_\alpha\cap V$ almost surely. Thus~\eqref{eq:closure-capacity} also holds with $\overline{F_\alpha}$ replaced by $\widehat F_\alpha$.

We next ask whether the closure of some cluster intersects a fixed compact set $K \subset \mathbb R^3$, without requiring the cluster to intersect $\partial B_1$. The answer depends on whether $\Cap_\xi(K)$ vanishes.

\begin{corollary}\label{cor:capacity-zero-one}
Let $\alpha\in \mathrm{I}_0$ and $\xi=\xi(\alpha)$. For every fixed deterministic compact $K\subset\mathbb R^3$,
\begin{equation}\label{eq:closure-zero-one}
    \mathbb{P}\bigl(\exists\overline{\mathcal C}\in \overline{\mathfrak C}: \overline{\mathcal C} \cap K\neq\emptyset\bigr) =\begin{cases}
        0, & \Cap_\xi(K)=0, \\
        1, & \Cap_\xi(K)>0.
    \end{cases}
\end{equation}
\end{corollary}

Note that the probability in~\eqref{eq:closure-zero-one} is not uniformly comparable to $\Cap_\xi(K)$ as in~\eqref{eq:closure-capacity}. Indeed, by scaling and Corollary~\ref{cor:capacity-zero-one}, as $r\downarrow0$,
\[
    \Cap_\xi(\overline{B_r}) =r^\xi\Cap_\xi\bigl(\overline{B_1}\bigr) \downarrow0, \qquad \mathbb{P}\bigl(\exists\overline{\mathcal C}\in \overline{\mathfrak C}: \overline{\mathcal C} \cap \overline{B_r}\neq\emptyset\bigr)=1.
\]

As for clusters without taking closure, the behavior is totally different. A cluster in $\mathfrak C$ intersects $K$ if and only if some Brownian loop does. Hence, for every $\alpha>0$ and every fixed deterministic compact $K\subset\mathbb R^3$,
\[
    \mathbb{P}\bigl(\exists\mathcal C\in\mathfrak C: \mathcal C\cap K\neq\emptyset\bigr) = \begin{cases}
        0, & \Cap_1(K)=0, \\
        1, & \Cap_1(K)>0.
    \end{cases}
\]

We conclude with a question about the polar decomposition. In the planar setting of~\eqref{eq:pp-double-point-capacity}, Pemantle and Peres~\cite[Theorem 2.4]{PemantlePeres07} provide the polar decomposition for the double points. More precisely, let $\mathcal R$ denote the range of this stopped Brownian motion in Remark~\ref{rem:hybrid-two-gauge}. For every compact $K\subset B_{1/3}$, there is a deterministic partition $K=K_1\sqcup K_2$, with $\Cap_{(\log r)^2}(K_1)=0$, such that
\[
    \{\mathcal D\cap K\neq\emptyset\} =\{\mathcal D\cap K_2\neq\emptyset\} =\{\mathcal R\cap K_2\neq\emptyset\} \qquad\text{almost surely}.
\]
In fact, once the Brownian motion hits $K_2$, it almost surely has a double point in $K_2$ arbitrarily soon afterwards. Inspired by this result, we propose the following question for loop clusters.

\begin{question}
Let $\alpha\in \mathrm{I}_0$ and $\xi=\xi(\alpha)$. For every fixed deterministic compact $A\subset V$, Lemma~\ref{lem:hybrid-removal} gives a deterministic Borel partition satisfying
\[
    A=A_1\sqcup A_2,\qquad \Cap_1(A_1)=0,\qquad \Cap_{\xi}(A_2)=\Cap_{\xi;1}(A).
\]
It follows from Propositions~\ref{prop:closure-capacity} and~\ref{prop:actual-hitting} that $p(A)=p(A_2)\asymp\overline p(A_2)$. Furthermore, can such a partition be chosen so that
\[
    \{F_\alpha\cap A\neq\emptyset\} =\{\overline{F_\alpha}\cap A_2\neq\emptyset\} \qquad\text{almost surely}?
\]
\end{question}

\subsection{Preliminary estimates}

In this subsection, we collect some preliminary estimates on the loop measure and hitting probabilities, some of which are borrowed from~\cite{Gao26}.

We first record the one- and two-point hitting estimates for $F_\alpha$ and $\overline{F_\alpha}$.

\begin{lemma}\label{lem:closure-one-two-point}
There exist $\varepsilon_0\in(0,1/2)$ and $c,C>0$, depending only on $\alpha$, such that, for every $x,y\in V^+$ and $0<r\le \varepsilon_0$,
\begin{align*}
    cr^\xi\le p(B(x,r)) \le\overline{p}(\overline{B(x,r)}) &\le Cr^\xi, \\
    \mathbb{P}(H_{B(x,r)}\cap H_{B(y,r)}) \le\mathbb{P}(\overline{H}_{\overline{B(x,r)}} \cap \overline{H}_{\overline{B(y,r)}}) &\le Cr^{2\xi}(|x-y|\vee r)^{-\xi}.
\end{align*}
Consequently, $\overline{F_\alpha}$ satisfies~\eqref{eq:P1} and~\eqref{eq:P2} on $V$ with exponent $\xi$.
\end{lemma}

\begin{proof}
For the upper bounds, observe that $\overline H_{\overline{B(x,r)}} \subset H_{B(x,2r)}$, and similarly for $y$. The desired estimates then follow from~\cite[Lemma 5.1]{Gao26} with $K=\partial B_1$ and $U=V^+$. The lower bound follows from~\cite[Lemma 5.15]{Gao26}. Restricting these estimates to $x,y\in V$ yields~\eqref{eq:P1} and~\eqref{eq:P2}.
\end{proof}

We also recall the following bound on loop mass from~\cite[Lemma 3.2]{Gao26}, which will be used in the sequel.

\begin{lemma}\label{lem:loop-measure-upper}
There exists an absolute constant $C>0$ such that, for every $x\in\mathbb R^3$, $r>0$, and compact $A\subset B(x,r)$,
\[
    \mu_{\mathbb R^3}^{\mathrm{loop}} \{\ell:\ell\cap A\neq\emptyset, \ \ell\cap \partial B(x,3r)\neq\emptyset\} \le Cr^{-1}\Cap_1(A).
\]
\end{lemma}

Then, we estimate the measure of loops with a fixed range of duration that intersect some given sets in terms of their capacities. These estimates generalize those in~\cite[Lemma 3.2]{Gao26} and will be used in various places.

\begin{lemma}\label{lem:fixed-duration}
Fix $0<\sigma<1$, and write $t_\ell$ for the duration of a loop. For every $0<a<b<\infty$, there exists $C=C(\sigma,a,b)>0$ such that, for every $x\in\mathbb R^3$, $r>0$, and compact $A\subset\overline{B(x,\sigma r)}$,
\begin{equation}\label{eq:fixed-duration-upper}
    \mu_{B(x,r)}^{\mathrm{loop}} \{ar^2\le t_\ell \le br^2,\ \ell\cap A\neq\emptyset\} \le \frac{C}{r}\Cap_1(A).
\end{equation}
There also exist $L=L(\sigma)>0$ and $c=c(\sigma)>0$ such that, for every $x\in\mathbb R^3$, $r>0$, and compact $A,J\subset\overline{B(x,\sigma r)}$,
\begin{equation}\label{eq:fixed-duration-lower}
    \mu_{B(x,r)}^{\mathrm{loop}} \{Lr^2\le t_\ell\le(L +1)r^2,\ \ell\cap A\neq\emptyset, \ \ell\cap J \neq\emptyset\} \ge \frac{c}{r^2}\Cap_1(A)\Cap_1(J).
\end{equation}
\end{lemma}

\begin{proof}
By translation and Brownian scaling, it suffices to prove the bounds for $x=0$ and $r=1$. We first prove~\eqref{eq:fixed-duration-upper}. Let $X$ be standard Brownian motion started at $z$, with law $\mathbb P_z$ and expectation $\mathbb E_z$. For a closed set $E\subset\mathbb R^3$, define the first hitting time
\[
    T_E=\inf\{s\ge0:X_s\in E\}.
\]
Write $p_t^{B_1}$ for its killed heat kernel in $B_1$. Time reversal and a union bound allow us to restrict to rooted loops of duration $t\in[a,b]$ that hit $A$ before time $t/2$, at a cost of at most a factor of two. On $\{T_A\le t/2\}$, we have $t-T_A\ge t/2\ge a/2$, and the return density $p_{t-T_A}^{B_1}(X_{T_A},z)$ is at most $(\pi a)^{-3/2}$. By the representation of loop measure~\eqref{eq:brownian-loop-measure} and the strong Markov property of the Brownian bridge, we obtain that
\begin{equation}\label{eq:integrated-hitting-upper}
\begin{aligned}
    &\quad \mu_{B_1}^{\mathrm{loop}} \{a\le t_\ell\le b,\ \ell\cap A\neq\emptyset\} \\
    &\le 2\int_a^b\frac{dt}{t}\int_{B_1} \mathbb E_z \Bigl[ \mathbf 1_{\{T_A\le t/2,\ T_A<T_{\partial B_1}\}} p_{t-T_A}^{B_1}(X_{T_A},z) \Bigr] \, dz \\
    &\le C(a)\int_a^b\frac{dt}{t}\int_{B_1} \mathbb P_z(T_A<\infty)\,dz \\
    &= C(a)\log(b/a)\int_A\!\left(\int_{B_1}|z-y|^{-1} \,dz\right) e_A(dy) \\
    &\le C(a,b)\Cap_1(A),
\end{aligned}
\end{equation}
where $e_A$ is the equilibrium measure of $A$ (see~\cite[Equation (2.3)]{Gao26}). This proves~\eqref{eq:fixed-duration-upper}.

Now we turn to~\eqref{eq:fixed-duration-lower}. By~\cite[Equation (3.10)]{Gao26}, we have
\begin{equation}\label{eq:killed-hitting-lower}
    \inf_{z\in B_{\sigma/2}}\mathbb{P}_z(T_A<T_{\partial B_1}) \ge c\Cap_1(A).
\end{equation}
For $T\ge1$, the long-time estimate in~\cite[Corollary 1]{MaleckiSerafin20} implies
\[
    \sup_{z,y\in B_1}p_T^{B_1}(z,y)\le Ce^{-cT}.
\]
Using the Markov property at time $T$ and the spatial integral estimate in~\eqref{eq:integrated-hitting-upper}, we obtain, uniformly in $z\in B_1$,
\begin{equation}\label{eq:late-hitting-upper}
    \mathbb P_z(T<T_A<T_{\partial B_1}) \le\int_{B_1}p_T^{B_1}(z,y) \, \mathbb P_y(T_A<\infty)\,dy \le Ce^{-cT}\Cap_1(A).
\end{equation}
For $T=T(\sigma)\ge1$ sufficiently large,~\eqref{eq:killed-hitting-lower} and~\eqref{eq:late-hitting-upper} yield, uniformly in $A$,
\begin{equation}\label{eq:finite-time-hitting-lower}
    \inf_{z\in B_{\sigma/2}} \mathbb P_z(T_A\le T,\ T_A<T_{\partial B_1}) \ge c\Cap_1(A).
\end{equation}
Moreover, for some $c=c(\sigma,T)>0$,
\begin{equation}\label{eq:compact-killed-kernel-lower}
    \inf_{\substack{T\le s\le2T+1\\ u,v\in\overline{B_\sigma}}} p_s^{B_1}(u,v)\ge c.
\end{equation}
For $H\in\{A,J\}$ and $z,u\in B_{\sigma/2}$, let $q_H(z,u)$ be the density at $u$ at time $2T$ of paths started at $z$, staying in $B_1$ up to time $2T$, and hitting $H$ by time $T$. Since $2T-T_H\in[T,2T]$ on the event $\{T_H\le T\}$, the strong Markov property at the first hitting time $T_H$, together with~\eqref{eq:finite-time-hitting-lower} and~\eqref{eq:compact-killed-kernel-lower}, yields
\begin{equation}\label{eq:hit-and-return-density-lower}
    q_H(z,u) =\mathbb E_z \Bigl[ \mathbf 1_{\{T_H\le T,\ T_H<T_{\partial B_1}\}} p_{2T-T_H}^{B_1}(X_{T_H},u) \Bigr] \ge c\Cap_1(H).
\end{equation}

For $z,u,v\in B_{\sigma/2}$ and $t\in[5T,5T+1]$, we restrict to paths in $B_1$ that start at $z$, pass through $u,v,z$ at times $2T,4T,t$, respectively, and hit $A$ during $[0,T]$ and $J$ during $[2T,3T]$. Since $t-4T\in[T,T+1]$, the density of the final segment is bounded below by~\eqref{eq:compact-killed-kernel-lower}. Thus, by the loop-measure representation~\eqref{eq:brownian-loop-measure}, the Markov property, and~\eqref{eq:hit-and-return-density-lower}, we have
\begin{align*}
    &\quad \mu_{B_1}^{\mathrm{loop}} \{5T \le t_\ell\le5T+1,\ \ell \cap A\neq\emptyset,\ \ell\cap J\neq\emptyset\} \\
    &\ge\int_{5T}^{5T+1}\frac{dt}{t} \int_{B_{\sigma/2}^3} q_A(z,u) \, q_J(u,v) \, p_{t-4T}^{B_1}(v,z)\,dz\,du\,dv \\
    &\ge c\Cap_1(A)\Cap_1(J).
\end{align*}
Since $T=T(\sigma)$ has been fixed, the positive constants depend only on $\sigma$, proving~\eqref{eq:fixed-duration-lower} at $r=1$ with $L=5T$.
\end{proof}

For a compact set $K$ and a domain $D_0$, define the union of $K$ and all loops connected to it in $\mathcal L_{D_0}^\alpha$ by
\[
    A_K^{D_0}=A_K^{D_0}(\mathcal L_{D_0}^\alpha) :=K\cup\bigcup\{\ell\in\mathcal L_{D_0}^\alpha: \ell\xleftrightarrow{\;\mathcal L_{D_0}^\alpha\;}K\}.
\]
This is a countable union of compact sets. The loop-measure bounds above extend to such countable unions of compact sets by increasing compact exhaustion and continuity from below of Newtonian capacity. We now relate capacity to connection probabilities.

\begin{lemma}\label{lem:capacity-connection}
Fix $0<\sigma<1$ and $\kappa_0>0$. There exists $C=C(\alpha,\sigma,\kappa_0)>0$ such that, for every $x\in\mathbb R^3$, $r>0$, and compact sets $K,J\subset\overline{B(x,\sigma r)}$ satisfying $\Cap_1(J)\ge\kappa_0r$,
\begin{equation}\label{eq:capacity-connection}
    \frac{1}{r} \, \mathbb{E} \Bigl[\Cap_1 \bigl(A_K^{B(x,r)} \cap\overline{B(x,\sigma r)}\bigr) \Bigr] \le C \, \mathbb{P}(K \xleftrightarrow{\;\mathcal L_{B(x,r)}^\alpha\;}J).
\end{equation}
\end{lemma}

\begin{proof}
By translation and Brownian scaling, it suffices to take $x=0$ and $r=1$. Let $L=L(\sigma)$ be supplied by Lemma~\ref{lem:fixed-duration}, and put
\[
    \mathcal T_J=\{\ell\subset B_1:L\le t_\ell\le L+1, \ \ell\cap J\neq\emptyset\}.
\]
By~\eqref{eq:fixed-duration-upper}, this class has finite loop measure. Writing $\eta=\mathcal L_{B_1}^\alpha$ and
\[
    I(\eta)=\mu_{B_1}^{\mathrm{loop}} \bigl\{\ell\in\mathcal T_J: \ell\cap(A_K^{B_1}(\eta)\cap\overline{B_\sigma}) \neq\emptyset\bigr\},
\]
then by~\eqref{eq:fixed-duration-lower}, we have
\begin{equation}\label{eq:insertion-capacity-lower}
    I(\eta) \ge c\kappa_0 \Cap_1(A_K^{B_1}(\eta) \cap\overline{B_\sigma}).
\end{equation}
Set $E=\{K\xleftrightarrow{\;\mathcal L_{B_1}^\alpha\;}J\}$. On the event $E^c$, inserting any loop counted by $I(\eta)$ produces $E$. Therefore, by Palm's formula (see, e.g.,~\cite{LastPenrose17,JegoLupu26,Gao26}), we have
\begin{equation}\label{eq:pivotal-expectation-upper}
    \alpha \,\mathbb E[\mathbf 1_{E^c} \, I(\eta)] \le \alpha\int_{\mathcal T_J} \mathbb P(\eta\notin E,\ \eta+\delta_\ell\in E) \,\mu_{B_1}^{\mathrm{loop}}(d\ell) \le\mathbb P(E).
\end{equation}
For the last inequality, at most one loop of $\mathcal T_J$ can be pivotal: the first such loop on any witnessing chain from $K$ already meets $J$. Combining~\eqref{eq:insertion-capacity-lower} and~\eqref{eq:pivotal-expectation-upper} gives
\[
    \mathbb E \Bigl[\mathbf 1_{E^c}\Cap_1 \bigl(A_K^{B_1} \cap\overline{B_\sigma}\bigr) \Bigr] \le \frac{1}{\alpha c\kappa_0}\mathbb P(E).
\]
On the event $E$, the capacity is at most $\Cap_1(\overline{B_\sigma})=\sigma$. This combined with the above estimate proves~\eqref{eq:capacity-connection} at $r=1$, with $C=\sigma+(\alpha c\kappa_0)^{-1}$.
\end{proof}

We show that the crossing probability by small loops decays exponentially fast in the ratio of the distance to the truncated diameter.

\begin{lemma}\label{lem:small-loop-crossing}
Let $\mathcal L_{D_0}^{\alpha,<\eta}$ denote the restriction of $\mathcal L_{D_0}^\alpha$ to loops of diameter less than $\eta$. Fix $b>0$. There exist $c,C>0$, depending only on $\alpha,b$, such that, for every $x\in\mathbb R^3$, every domain $D_0\subset\mathbb R^3$, $0<\rho\le b$, $d>0$, and $0<\eta<1$,
\begin{equation}\label{eq:small-loop-crossing}
    \mathbb{P}\bigl(\partial B(x,\rho) \xleftrightarrow{\;\mathcal L_{D_0}^{\alpha,<\eta}\;} \partial B(x,\rho+d)\bigr) \le C\eta^{-3}e^{-cd/\eta}.
\end{equation}
\end{lemma}

\begin{proof}
By translation and restriction, it suffices to work with $x=0$ and $D_0=\mathbb R^3$. Using~\cite[Lemma 4.2]{Gao26} and Brownian scaling, we have
\begin{equation}\label{eq:small-loop-decay}
    q_L=\mathbb{P}\bigl(\partial B_L \xleftrightarrow{\; \mathcal L_{\mathbb R^3}^{\alpha,<1}\;} \partial B_{2L}\bigr) \longrightarrow0 \quad\text{as }L\to\infty.
\end{equation}
Let $L\ge1$. For each site $z\in\mathbb Z^3$, define the crossing event around $Lz$ by the unit-truncated loop soup by
\[
    E_z=\bigl\{\partial B(Lz,L) \xleftrightarrow{\; \mathcal L_{\mathbb R^3}^{\alpha,<1}\;}\partial B(Lz,2L)\bigr\}.
\]
We declare $z$ open precisely when $E_z$ occurs. By translation invariance, $\mathbb P(E_z)=q_L$.

The event $E_z$ is determined by loops contained in $B(Lz,2L+1)$. By restriction, $(\mathbf{1}_{E_z})_{z\in\mathbb Z^3}$ is $6$-dependent uniformly in $L$. Equip $\mathbb Z^3$ with $*$-adjacency, joining sites at $\ell^\infty$-distance one. By~\eqref{eq:small-loop-decay}, the Liggett--Schonmann--Stacey domination theorem~\cite{LSS97} allows us to choose $L=L(\alpha)$ so that the site percolation $(\mathbf{1}_{E_z})_{z\in\mathbb Z^3}$ is stochastically dominated by subcritical Bernoulli site percolation on this graph. Therefore, for every $z\in\mathbb Z^3$ and $n>0$,
\begin{equation}\label{eq:block-path-tail}
    \mathbb{P}\bigl(\exists\text{ open } *\text{-path from }z \text{ to some }z'\text{ with }|z'-z| \ge n\bigr) \le Ce^{-cn}.
\end{equation}
We fix such a choice of $L$ and rescale the space by $\eta^{-1}$. It suffices to consider the case $d/\eta\ge6L$. Otherwise, the bound~\eqref{eq:small-loop-crossing} is trivial after enlarging $C$. Associate each cube $Q_z=Lz+[-L/2,L/2]^3$ of side length $L$ with the site $z\in\mathbb Z^3$. The cubes visited by a crossing path in $\mathbb R^3$ up to its first visit to $\partial B_{(\rho+d/2)/\eta}$ yield an open $*$-path in $\mathbb Z^3$. This path starts at a site $z$ whose cube $Q_z$ meets $\partial B_{\rho/\eta}$ and ends at a site $z'$ at Euclidean distance at least $cd/(L\eta)$ from $z$. Since $\rho\le b$, there are at most $C_b\eta^{-3}$ possible starting cubes. Applying~\eqref{eq:block-path-tail} with $n=cd/(L\eta)$ and taking a union bound over these starting cubes proves~\eqref{eq:small-loop-crossing}, after absorbing the fixed factor $L$ into the constants.
\end{proof}

The next estimate gives a converse to Lemma~\ref{lem:capacity-connection}. The estimate for regular $K$ is contained in the proof of~\cite[Theorem 4.1]{Gao26}. Here, we need to deal with arbitrary compact sets $K$, which requires a more careful analysis on the recursion.

\begin{lemma}\label{lem:escape}
Fix $0<h<a<b<19/20$. There exists $C=C(\alpha,h,a,b)>0$ such that, for every $x\in\mathbb R^3$, $r>0$, every domain $D_0\supset B(x,19r/20)$, and every compact $K\subset B(x,hr)$,
\begin{equation}\label{eq:escape}
    \mathbb{P}(K\xleftrightarrow{\;\mathcal L_{D_0}^\alpha\;} \partial B(x,br)) \le \frac{C}{r} \, \mathbb{E} \Bigl[ \Cap_1 \bigl(A_K^{D_0}\cap\overline{B(x,19r/20)}\bigr) \Bigr].
\end{equation}
\end{lemma}

\begin{proof}
By translation and Brownian scaling, it suffices to prove~\eqref{eq:escape} for $x=0$ and $r=1$. Constants in this proof depend only on $\alpha,h,a,b$. For compact $A\subset\overline{B_{19/20}}$ and $0<\eta<1$, it follows from~\cite[Lemma 4.3 and its proof]{Gao26} that
\begin{equation}\label{eq:large-loop-cutoff-bound}
    \mu_{\mathbb R^3}^{\mathrm{loop}} \{\diam(\ell) \ge\eta,\ \ell\cap A\neq\emptyset\} \le C\eta^{-4}\Cap_1(A).
\end{equation}
Now, we put
\[
    P_t=\mathbb{P}(K \xleftrightarrow{\;\mathcal L_{D_0}^\alpha\;} \partial B_t),\qquad M_K=\mathbb{E} \bigl[\Cap_1 (A_K^{D_0} \cap\overline{B_{19/20}}) \bigr].
\]
Similar to~\cite[Proposition 4.5]{Gao26}, for $a\le t-d<t\le b$ and $0<\eta<\min\{1,\frac{d}{8},\frac{a-h}{2}\}$, we have the following recursive formula
\begin{equation}\label{eq:escape-recursion}
    P_t\le C\eta^{-4}M_K+ C\eta^{-3}e^{-cd/\eta}P_{t-d}.
\end{equation}
We explain~\eqref{eq:escape-recursion} briefly. First, we decompose the loop soup into the independent ones according to the diameter cutoff at $\eta$, that is, $\mathcal L_{D_0}^\alpha=\mathcal L_{D_0}^{\alpha,<\eta} \sqcup \mathcal L_{D_0}^{\alpha,\ge\eta}$, where $\mathcal L_{D_0}^{\alpha,\ge\eta} =\{\ell\in \mathcal L_{D_0}^\alpha:\diam(\ell)\ge\eta\}$. Set
\[
    A_K^{<\eta}=K\cup\bigcup \bigl\{\ell\in\mathcal L_{D_0}^{\alpha,<\eta}: K\xleftrightarrow{\;\mathcal L_{D_0}^{\alpha,<\eta}\;} \ell\bigr\}.
\]
On the one hand, if $A_K^{<\eta}\cap \partial B_t=\emptyset$, then $A_K^{<\eta}\subset A_K^{D_0}\cap B_t$. Any connection from $K$ to $\partial B_t$ in $\mathcal L_{D_0}^\alpha$ must then contain a loop of $\mathcal L_{D_0}^{\alpha,\ge\eta}$ intersecting $A_K^{<\eta}$. Conditioning on $\mathcal L_{D_0}^{\alpha,<\eta}$ and applying~\eqref{eq:large-loop-cutoff-bound} to $\mathcal L_{D_0}^{\alpha,\ge\eta}$ yields the first term of~\eqref{eq:escape-recursion}. On the other hand, if $A_K^{<\eta}\cap \partial B_t\neq\emptyset$, the events
\[
    \bigl\{K \xleftrightarrow{\;\mathcal L_{D_0}^\alpha\;} \partial B_{t-d}\bigr\} \quad\text{and}\quad \bigl\{\partial B_{t-d/2} \xleftrightarrow{\;\mathcal L_{D_0}^{\alpha,<\eta}\;} \partial B_t\bigr\}
\]
occur disjointly (witnessed by disjoint sets of loops). Thus, the BK inequality~\cite{vanDenBerg96}, together with Lemma~\ref{lem:small-loop-crossing}, gives the second term of~\eqref{eq:escape-recursion}.

Next, we iterate~\eqref{eq:escape-recursion} with a geometric sequence of radii to deduce~\eqref{eq:escape}. Concretely, we set
\[
    t_n=a+(b-a)2^{-n},\quad d_n=t_n-t_{n+1}=(b-a)2^{-n-1},\quad \eta_n=\lambda d_n^2=\lambda(b-a)^2 \, 2^{-2n-2}.
\]
Fix $\theta=2^{-9}$. Choose $\lambda=\lambda(\alpha,h,a,b)>0$ sufficiently small such that, for every $n\ge0$,
\begin{equation}\label{eq:escape-contraction}
    0<\eta_n<\min\{1,\tfrac{d_n}{8},\tfrac{a-h}{2}\}, \qquad C\eta_n^{-3}e^{-cd_n/\eta_n}\le\theta.
\end{equation}
Iterating~\eqref{eq:escape-recursion} with~\eqref{eq:escape-contraction} yields
\begin{equation}\label{eq:escape-iteration}
    P_b\le C M_K\sum_{n=0}^{N-1}\theta^n\eta_n^{-4} +\theta^N P_{t_N}.
\end{equation}
Since $\eta_n=\eta_0 2^{-2n}$ and $\theta=2^{-9}$, we have $\theta^n\eta_n^{-4}=\eta_0^{-4}2^{-n}$. Thus the sum in~\eqref{eq:escape-iteration} is bounded by $2\eta_0^{-4}$, while $0\le\theta^N P_{t_N}\le\theta^N\to0$. Letting $N\to\infty$ in~\eqref{eq:escape-iteration} proves~\eqref{eq:escape} for $x=0$ and $r=1$. This finishes the proof.
\end{proof}

\begin{figure}[htbp]
\centering
\includegraphics[width=0.85\textwidth]{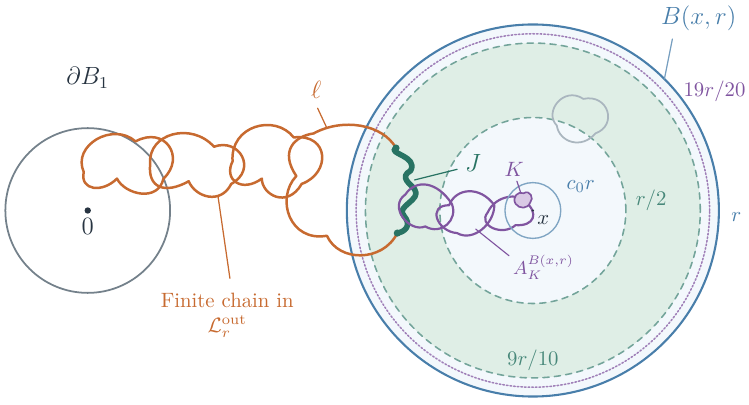}
\caption{Illustration of $G_r(x;\kappa_*)$ and the quantities in Lemma~\ref{lem:local-comparison}, schematic and not to scale. The orange loops form a finite chain in $\mathcal L_r^{\mathrm{out}}$ from $\partial B_1$ to $\ell$. The trace $J$ of a subpath of $\ell$ is shown in green and lies in the shaded annulus. The compact set $K\subset B(x,c_0r)$ is drawn near $x$. The purple curves, together with $K$, illustrate $A_K^{B(x,r)}$ for a realization of $\mathcal L_{B(x,r)}^\alpha$ in which $K$ is connected to $J$. The purple dotted circle is $\partial B(x,19r/20)$.}
\label{fig:bls-exterior-event}
\end{figure}

For $x\in V^+$ and $r>0$, define the collection of loops not contained in $B(x,r)$ by
\[
    \mathcal L_r^{\mathrm{out}} =\{\ell\in\mathcal L_{\mathbb R^3}^\alpha: \ell\not\subset B(x,r)\}.
\]
By restriction, the loop soups $\mathcal L_{B(x,r)}^\alpha$ and $\mathcal L_r^{\mathrm{out}}$ are independent. Moreover, for $\kappa>0$, let $G_r(x;\kappa)$ be the event that some loop $\ell\in\mathcal L_r^{\mathrm{out}}$ is connected to $\partial B_1$ in $\mathcal L_r^{\mathrm{out}}$ and has a subpath whose trace $J$ satisfies
\[
    J\subset\{z \in \mathbb R^3:r/2<|z-x|<9r/10\},\qquad \Cap_1(J)\ge\kappa r.
\]
Note that the event $G_r(x;\kappa)$ depends only on $\mathcal L_r^{\mathrm{out}}$. We write $G_r$ when $x,\kappa$ are fixed. See Figure~\ref{fig:bls-exterior-event} for an illustration of the event. The following estimate, from~\cite[Corollary 5.6 and Lemma 5.7]{Gao26}, bounds its probability from below by a constant multiple of $r^\xi$.

\begin{lemma}\label{lem:exterior-capacity}
There exist $\kappa_*,r_*,c>0$, depending only on $\alpha$, such that, for every $x\in V^+$ and $0<r<r_*$,
\[
    \mathbb{P}\bigl(G_r(x;\kappa_*)\bigr)\ge cr^\xi.
\]
\end{lemma}

\subsection{Joint hitting estimate}

We now prove the joint hitting bound~\eqref{eq:J}. Fix the constants in Lemma~\ref{lem:exterior-capacity}. For a compact set $K$, define
\[
    m_r^x(K)=r^{-1} \, \mathbb{E} \Bigl[ \Cap_1\bigl(A_K^{B(x,r)} \cap\overline{B(x,19r/20)}\bigr) \Bigr],
\]
which is the expected capacity of the set $K$ enlarged by the loop soup $\mathcal L_{B(x,r)}^\alpha$, and normalized by the relevant scale $r$. We refer to Figure~\ref{fig:bls-exterior-event} for an illustration of the following lemma.

\begin{lemma}\label{lem:local-comparison}
There exist $c_0\in(0,1/32]$, $r_0\in(0,r_*)$, and $b_1,b_2,C>0$, depending only on $\alpha$, such that, for every $x\in V^+$, $0<r<r_0$, and compact $K\subset B(x,c_0r)$,
\begin{equation}\label{eq:local-comparison-upper}
    p(K)\le Cr^\xi m_r^x(K).
\end{equation}
Moreover, almost surely on $G_r$,
\begin{equation}\label{eq:local-comparison-conditional}
    \mathbb{P}(H_K\mid\mathcal L_r^{\mathrm{out}}) \ge b_1m_r^x(K) \ge b_2r^{-\xi}p(K).
\end{equation}
\end{lemma}

\begin{proof}
We first prove~\eqref{eq:local-comparison-upper}. Choose $c_0\le1/32$ and $0<r_0<\min\{r_*,\varepsilon_0\}$. Using the BK inequality~\cite{vanDenBerg96}, the splitting and locality arguments in~\cite[proofs of Theorem 3.4 and Lemma 3.5]{Gao26}, and Lemmas~\ref{lem:closure-one-two-point} and~\ref{lem:escape}, we conclude that
\begin{align*}
    p(K) &\le C \, \mathbb{P}\bigl(K \xleftrightarrow{\;\mathcal L_{\mathbb R^3}^\alpha\;} \partial B(x,r/4)\bigr) \, \mathbb{P}\bigl(\partial B(x,r) \xleftrightarrow{\;\mathcal L_{\mathbb R^3}^\alpha\;} \partial B_1\bigr) \\
    &\le Cr^\xi \, \mathbb{P}\bigl(K \xleftrightarrow{\;\mathcal L_{B(x,r)}^\alpha\;} \partial B(x,r/4)\bigr) \le Cr^\xi \, m_r^x(K).
\end{align*}

For the conditional lower bound~\eqref{eq:local-comparison-conditional}, we condition on $\mathcal L_r^{\mathrm{out}}$. On the event $G_r$, we can choose a compact subcurve $J\subset\overline{B(x,19r/20)}$ with $\Cap_1(J)\ge\kappa_*r$, and connected to $\partial B_1$ in $\mathcal L_r^{\mathrm{out}}$. Applying Lemma~\ref{lem:capacity-connection} with $\sigma=19/20$ and $\kappa_0=\kappa_*$ to the independent loop soup $\mathcal L_{B(x,r)}^\alpha$, we obtain
\begin{equation}\label{eq:local-attachment}
    \mathbb{P}(H_K\mid\mathcal L_r^{\mathrm{out}}) \ge\mathbb{P}(K \xleftrightarrow{\;\mathcal L_{B(x,r)}^\alpha\;}J) \ge b_1m_r^x(K).
\end{equation}
Here $b_1>0$ depends only on $\alpha,\kappa_*$. This estimate is uniform in $J$, which is measurable with respect to $\mathcal L_r^{\mathrm{out}}$. Combining~\eqref{eq:local-attachment} with~\eqref{eq:local-comparison-upper}, we obtain~\eqref{eq:local-comparison-conditional} with $b_2=b_1/C$.
\end{proof}

We next combine Lemma~\ref{lem:local-comparison} with the FKG inequality to obtain the desired joint hitting estimate.
\begin{lemma}[Joint hitting]\label{lem:joint-hitting}
Let $c_0,r_0$ be as in Lemma~\ref{lem:local-comparison}. There exists $c>0$, depending only on $\alpha$, such that, for every $x\in V^+$, $0<r<r_0$, and compact $A,B\subset B(x,c_0r)$,
\begin{equation}\label{eq:joint-hitting}
    \mathbb{P}(H_A\cap H_B) \ge cr^{-\xi}\,p(A)\,p(B).
\end{equation}
\end{lemma}

\begin{proof}
Conditional on $\mathcal L_r^{\mathrm{out}}$, $H_A$ and $H_B$ are increasing events of the independent loop soup $\mathcal L_{B(x,r)}^\alpha$. By the FKG inequality~\cite[Theorem 20.4]{LastPenrose17} and~\eqref{eq:local-comparison-conditional}, on the event $G_r$ we have
\begin{equation}\label{eq:conditional-joint-hitting}
    \mathbb{P}(H_A\cap H_B\mid\mathcal L_r^{\mathrm{out}}) \ge \mathbb{P}(H_A\mid\mathcal L_r^{\mathrm{out}}) \, \mathbb{P}(H_B\mid\mathcal L_r^{\mathrm{out}}) \ge cr^{-2\xi}\,p(A)\,p(B).
\end{equation}
Integrating~\eqref{eq:conditional-joint-hitting} over $G_r$ and using Lemma~\ref{lem:exterior-capacity} proves~\eqref{eq:joint-hitting}.
\end{proof}

We can now finish the proof of Proposition~\ref{prop:closure-capacity}.
\begin{proof}[Proof of Proposition~\ref{prop:closure-capacity}]
Both~\eqref{eq:P1} and~\eqref{eq:P2} follow from the one- and two-point estimates in Lemma~\ref{lem:closure-one-two-point}. It remains to prove~\eqref{eq:J} for the random closed set $\overline{F_\alpha}$. With $c_0,r_0$ as in Lemma~\ref{lem:joint-hitting}, fix $z\in V$, $0<s\le c_0r_0/4$, and closed subsets $A,B$ of $\overline{B(z,s)}$. Set $r=2s/c_0<r_0$. For $0<\delta<s$, the closed neighborhoods
\[
    A^\delta=\{u:\dist(u,A)\le\delta\},\qquad B^\delta=\{u:\dist(u,B)\le\delta\}
\]
lie in $B(z,c_0r)$. We may therefore apply Lemma~\ref{lem:joint-hitting} to obtain
\begin{equation}\label{eq:neighborhood-joint-hitting}
    \mathbb{P}(H_{A^\delta}\cap H_{B^\delta}) \ge c(2s/c_0)^{-\xi} p(A^\delta)p(B^\delta).
\end{equation}
For every compact $K$, we have $\bigcap_{n\ge1}\{F_\alpha\cap K^{1/n} \neq\emptyset\} =\{\overline{F_\alpha}\cap K\neq\emptyset\}$. Passing to the limit in~\eqref{eq:neighborhood-joint-hitting} gives
\[
    \mathbb{P}(\overline{H}_A\cap \overline{H}_B) \ge c s^{-\xi}\overline{p}(A)\overline{p}(B).
\]
This proves~\eqref{eq:J} for $\overline{F_\alpha}$. Applying Theorem~\ref{thm:main} with $g(t)=t^{-\xi}$ and $D=V$ gives~\eqref{eq:closure-capacity} for compact $K\subset V$, proving Theorem~\ref{thm:applications}(b).

For every Borel set $A\subset V$, we have
\[
    \Cap_\xi(A) =\sup_{\substack{L\subset A\\ L\ \mathrm{compact}}} \Cap_\xi(L), \qquad \overline p(A) =\sup_{\substack{L\subset A\\ L\ \mathrm{compact}}} \overline p(L),
\]
where the first identity follows from~\cite[Equation (2)]{Fuglede60}, and the second follows from~\cite[Theorem 1.12]{Molchanov05}. Taking suprema in~\eqref{eq:closure-capacity} over compact sets proves the result for all Borel sets with the same constants.
\end{proof}

For the proof of Corollary~\ref{cor:capacity-zero-one}, we need the following localized lower bound.

\begin{corollary}\label{cor:localized-capacity}
Let $F_{\alpha,\mathrm{loc}} =\bigcup\{\mathcal C\in\mathfrak C (\mathcal L_{B_{16}}^\alpha): \mathcal C\cap \partial B_1 \neq\emptyset\}$. There exists $c>0$, depending only on $\alpha$, such that for every compact $K\subset B(w,1/16)$,
\[
    \mathbb{P}\bigl(\overline{F_{\alpha,\mathrm{loc}}} \cap K\neq\emptyset\bigr) \ge c\Cap_\xi(K).
\]
\end{corollary}

\begin{proof}
The lower bound in Lemma~\ref{lem:closure-one-two-point} holds in $B_{16}$ by its proof, and the two-point upper bound follows by restriction. Applying Theorem~\ref{thm:main}\ref{it:lower} proves the claim.
\end{proof}

\subsection{Proof of Proposition~\ref{prop:actual-hitting}}

\begin{proof}[Proof of Proposition~\ref{prop:actual-hitting}]
For the upper bound in~\eqref{eq:actual-capacity}, Lemma~\ref{lem:hybrid-removal} gives a deterministic Borel set $N\subset K$ such that $\Cap_1(N)=0$ and $\Cap_\xi(K\setminus N)=\Cap_{\xi;1}(K)$. By polarity, almost surely every Brownian loop avoids $N$~\cite{MP10}. Proposition~\ref{prop:closure-capacity} therefore gives
\[
    p(K)=p(K\setminus N)\le\overline p(K\setminus N) \le C\Cap_\xi(K\setminus N) =C\Cap_{\xi;1}(K).
\]

For the lower bound, we prove~\eqref{eq:actual-loop-moments} for some absolute $\kappa_1>0$ and $r_1=r_1(\alpha)>0$. For $0<r<r_1$, $x\in V^+$ and compact $A\subset\overline{B(x,r)}$, define the candidate loops by
\[
    \mathcal T_A(x,r):=\bigl\{\ell\subset B(x,4r): \ell\cap A\neq\emptyset, \ \ell\cap \partial B(x,7r/2)\neq\emptyset, \ \Cap_1(\ell)\ge\kappa_1r\bigr\}.
\]
The measure of such loops satisfies
\begin{equation}\label{eq:actual-loop-measure}
    cr^{-1}\Cap_1(A) \le\mu_{\mathbb R^3}^{\mathrm{loop}} (\mathcal T_A(x,r)) \le Cr^{-1}\Cap_1(A).
\end{equation}
The lower bound follows by scaling~\cite[Lemma 4.3]{Gao26} to scale $2r$, and the upper bound follows from Lemma~\ref{lem:loop-measure-upper} at scale $7r/6$. Let $E_A=\{\mathcal L_{\mathbb R^3}^{\alpha}\cap \mathcal T_A(x,r)\neq\emptyset\}$. Since $\mathbb P(E_A) =1-\exp(-\alpha\mu_{\mathbb R^3}^{\mathrm{loop}}( \mathcal T_A(x,r)))$,~\eqref{eq:actual-loop-measure} and $\Cap_1(A)\le r$ imply that
\begin{equation}\label{eq:actual-candidate-probability}
    cr^{-1}\Cap_1(A) \le\mathbb P(E_A)\le Cr^{-1}\Cap_1(A).
\end{equation}
Let $Z_A$ be the indicator that some candidate loop is connected to $\partial B_1$,
\[
    Z_A=\mathbf{1} \Bigl\{ \exists\,\ell\in\mathcal L_{\mathbb R^3}^{\alpha} \cap\mathcal T_A(x,r):\ \ell \xleftrightarrow{\;\mathcal L_{\mathbb R^3}^{\alpha}\;} \partial B_1 \Bigr\}.
\]
Then, we have
\begin{equation}\label{eq:actual-loop-moments}
    cr^{\xi-1}\Cap_1(A) \le \mathbb E[Z_A^2] =\mathbb E Z_A \le Cr^{\xi-1}\Cap_1(A),
\end{equation}
where we used Lemma~\ref{lem:closure-one-two-point} for the upper bound, and the welding argument in~\cite[proof of Theorem 4.7]{Gao26} together with Lemmas~\ref{lem:fixed-duration} and~\ref{lem:exterior-capacity} for the lower bound.

We also need a mixed second moment. Take centers $x_i,x_j\in V^+$ with $|x_i-x_j|\ge32r$, and compact sets $A_i\subset\overline{B(x_i,r)}$. Let $\mathcal L'$ be the set of loops in $\mathcal L_{\mathbb R^3}^\alpha$ that are not contained in $B(x_i,4r)\cup B(x_j,4r)$. Hence, the events $E_{A_i}$, $E_{A_j}$, and $\mathcal L'$ are independent. On $\{Z_{A_i}=Z_{A_j}=1\}$, we distinguish the following two cases, according to connections in $\mathcal L'$.

\emph{Case 1: both balls are connected to $\partial B_1$.} The two connections may belong to the same cluster or to different clusters. By restriction and the two-point bound in Lemma~\ref{lem:closure-one-two-point},
\[
    \mathbb P\bigl(B(x_i,4r)\xleftrightarrow{\;\mathcal L'\;} \partial B_1,\, B(x_j,4r)\xleftrightarrow{\;\mathcal L'\;} \partial B_1\bigr) \le Cr^{2\xi}|x_i-x_j|^{-\xi}.
\]

\emph{Case 2: exactly one ball is connected to $\partial B_1$.} Suppose that only $B(x_j,4r)$ is connected to $\partial B_1$ in $\mathcal L'$; the other case is symmetric. This requires a cluster $\mathcal C_{ij}$ of $\mathcal L'$ joining both balls and a cluster $\mathcal C_{j0}$ joining $B(x_j,4r)$ and $\partial B_1$. These clusters are distinct, since otherwise $B(x_i,4r)$ would also be connected to $\partial B_1$ in $\mathcal L'$; see Figure~\ref{fig:bls-mixed-case}. Combining the BK inequality~\cite{vanDenBerg96}, the one-arm bound of~\cite[Theorem 1.2]{Gao26}, and the one-point bound in Lemma~\ref{lem:closure-one-two-point}, we conclude that
\begin{align*}
    &\mathbb P\bigl( \{B(x_i,4r) \xleftrightarrow{\;\mathcal L'\;}B(x_j,4r)\} \circ\{B(x_j,4r) \xleftrightarrow{\;\mathcal L'\;}\partial B_1\}\bigr) \\
    \le{}& \mathbb P\bigl(B(x_i,4r) \xleftrightarrow{\;\mathcal L'\;}B(x_j,4r)\bigr) \, \mathbb P\bigl(B(x_j,4r) \xleftrightarrow{\;\mathcal L'\;}\partial B_1\bigr) \le C \bigl(\tfrac{r}{|x_i-x_j|} \bigr)^\xi \, r^\xi.
\end{align*}
Here $\circ$ denotes the occurrence by disjoint sets of loops.

Combining the two cases with independence and~\eqref{eq:actual-candidate-probability} yields
\begin{equation}\label{eq:actual-mixed-moment}
    \mathbb{E}[Z_{A_i}Z_{A_j}] \le Cr^{2\xi-2}\Cap_1(A_i)\Cap_1(A_j) |x_i-x_j|^{-\xi}.
\end{equation}

\begin{figure}[htbp]
\centering
\includegraphics[width=0.80\textwidth]{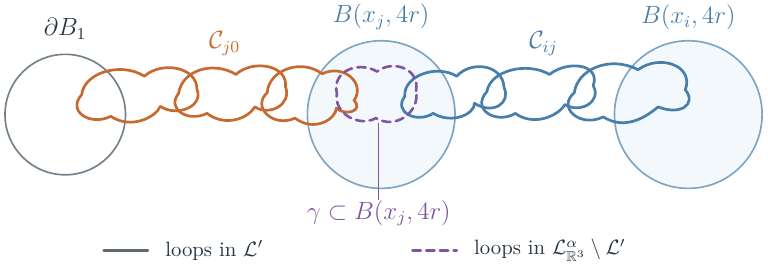}
\caption{Illustration of Case 2 in the proof of Proposition~\ref{prop:actual-hitting}. Two disjoint clusters $\mathcal C_{ij}$ and $\mathcal C_{j0}$ of $\mathcal L'$ both intersect $B(x_j,4r)$, but only $\mathcal C_{j0}$ intersects $\partial B_1$. In the configuration shown, adding the dashed purple loop to $\mathcal L'$ connects them.}
\label{fig:bls-mixed-case}
\end{figure}

Now let $\nu\in\mathcal P(K)$ with $I_1(\nu)<\infty$. Choose disjoint cubes $Q_i$ of side length $h$, with centers $x_i$, such that $\nu(Q_i)>0$, $|x_i-x_j|\ge32\sqrt3h$ for $i\neq j$, and $\sum_i\nu(Q_i)\ge c$. Such a choice is possible by the pigeonhole principle. Set
\[
    r=\sqrt3h,\qquad A_i=K\cap\overline{B(x_i,r)},\qquad Z=\sum_i\frac{r^{1-\xi}\nu(Q_i)Z_{A_i}}{\Cap_1(A_i)}.
\]
For sufficiently small $h$, we have $x_i\in V^+$ for all $i$ and $r<r_1$. The restriction $\nu|_{Q_i}$ is supported on $A_i$ and has positive mass and finite Newtonian energy, thus $\Cap_1(A_i)>0$.

Applying~\eqref{eq:actual-loop-moments} and~\eqref{eq:actual-mixed-moment}, we get
\begin{equation}\label{eq:actual-weighted-moments}
\begin{aligned}
    \mathbb{E}Z \ge c,\qquad \mathbb{E}[Z^2] &\le C \Bigl( \sum_i\frac{\nu(Q_i)^2r^{1-\xi}}{\Cap_1(A_i)} +\sum_{i\neq j}\nu(Q_i)\nu(Q_j)|x_i-x_j|^{-\xi} \Bigr) \\
    &\le C \Bigl( h^{1-\xi}I_1(\nu)+I_\xi(\nu) \Bigr).
\end{aligned}
\end{equation}
Here, for the diagonal terms, we use $\Cap_1(A_i)\ge\nu(Q_i)^2/I_1(\nu|_{Q_i})$ and sum over disjoint cubes; for the other terms, we use the fact that the center distance is comparable to the distance between any two points in the corresponding cubes. Since $Z>0$ implies a connection to $K$ by the actual union of loops, applying the Paley--Zygmund inequality to~\eqref{eq:actual-weighted-moments} yields
\begin{equation}\label{eq:actual-lower-approximation}
    p(K)\ge\mathbb{P}(Z>0) \ge\frac{(\mathbb{E} Z)^2}{\mathbb{E}[Z^2]} \ge\frac{c}{I_\xi(\nu)+h^{1-\xi}I_1(\nu)}.
\end{equation}
Since $\xi<1$ and $I_1(\nu)<\infty$, we have $h^{1-\xi}I_1(\nu)\to0$ as $h\downarrow0$. Letting $h\downarrow0$ in~\eqref{eq:actual-lower-approximation} gives $p(K)\ge c/I_\xi(\nu)$. Optimizing over admissible $\nu$ as in~\eqref{eq:hybrid-capacity} proves the lower bound in~\eqref{eq:actual-capacity}. We complete the proof of Proposition~\ref{prop:actual-hitting}.
\end{proof}

\subsection{Proof of Corollary~\ref{cor:capacity-zero-one}}

We first establish local finiteness of clusters, and then use it to prove Corollary~\ref{cor:capacity-zero-one}.

\begin{lemma}[Local finiteness]\label{lem:cluster-local-finiteness}
Let $\alpha\in \mathrm{I}_0$ and let $D\subset\mathbb R^3$ be a domain. Almost surely, for every compact $K\subset\mathbb R^3$ and every $\varepsilon>0$,
\[
    \#\{\mathcal C\in\mathfrak C(\mathcal L_D^\alpha): \overline{\mathcal C}\cap K\neq\emptyset,\quad \diam(\mathcal C)\ge\varepsilon\}<\infty.
\]
\end{lemma}

\begin{proof}
Since $\alpha\in \mathrm{I}_0$, we have $q_\alpha(R)\to0$ as $R\to\infty$. We adapt the BK argument of~\cite[Lemmas 9.6--9.7]{SheffieldWerner12}. Choose $R>1$ with $q:=q_\alpha(R)<1$, and take $r>0$ such that $2Rr<\varepsilon$. Then, we cover $K$ by $M$ balls $B(x_j,r/2)$. Every cluster counted above enters some $B(x_j,r)$ and leaves $B(x_j,Rr)$. Writing $N$ for the number of these clusters, the BK inequality~\cite{vanDenBerg96} and a union bound yield
\[
    \mathbb P(N\ge n)\le Mq^{\lceil n/M\rceil}\longrightarrow0 \qquad \text{as } n\to\infty.
\]
Taking the countable intersection of these certain events for $K=\overline{B_m}$ and $\varepsilon=1/k$, with $m,k\ge1$ integers, and using monotonicity, we obtain the conclusion for every compact $K$ and every $\varepsilon>0$.
\end{proof}

\begin{proof}[Proof of Corollary~\ref{cor:capacity-zero-one}]
By translation and scaling invariance, it suffices to consider $K\subset V$. First suppose $\Cap_\xi(K)=0$. By Proposition~\ref{prop:closure-capacity}, we have $\overline{p}(K)=0$. Now, suppose on the contrary that with positive probability there exists a cluster $\mathcal C\in\mathfrak C$ such that $\overline{\mathcal C}\cap K\neq\emptyset$. Almost surely every soup loop has positive Newtonian capacity~\cite{MP10}. Choose a loop $\ell\subset\mathcal C$ of this cluster. By Lemma~\ref{lem:fixed-duration} and the Poisson insertion formula~\cite{LastPenrose17}, one can insert a Brownian loop that intersects both $\ell$ and $\partial B_1$ with positive probability, which would make $\overline H_K$ occur. This contradicts $\overline{p}(K)=0$, hence almost surely no cluster in $\overline{\mathfrak C}$ intersects $K$.

Suppose now that $\Cap_\xi(K)>0$. For small $r>0$, cover $K$ by the closed lattice cubes of side length $r/64$ that intersect it. Write $z_i$ for their centers and $K_i$ for their intersections with $K$. There are finitely many such cubes, and $K=\bigcup_i K_i$, with $K_i\subset B(z_i,r/16)$. Fix a unit vector $e$, and set $a_i=z_i-3re$ and $D_i=B(a_i,16r)$. Let $F_{\alpha,i}$ be the union of all clusters of $\mathcal L_{D_i}^\alpha$ intersecting $\partial B(a_i,r)$, and set
\[
    \overline{H}_i=\{\overline{F_{\alpha,i}}\cap K_i\neq\emptyset\}.
\]
By translation and scaling, Corollary~\ref{cor:localized-capacity} gives
\begin{equation}\label{eq:local-closed-hit}
    \mathbb{P}(\overline{H}_i) \ge c r^{-\xi}\Cap_\xi(K_i),
\end{equation}
where $c>0$ is uniform over $K,i$ and $r$. The annulus centered at $a_i$ with radii $3r/2$ and $2r$ separates $\partial B(a_i,r)$ from $K_i$. By Lemma~\ref{lem:cluster-local-finiteness}, only finitely many clusters cross this annulus almost surely. Hence, on the event $\overline{H}_i$, some cluster of $\mathcal L_{D_i}^\alpha$ has closure intersecting $K_i$.

Color the cubes with $N$ colors so that the balls $D_i$ corresponding to cubes of the same color are pairwise disjoint. The number $N$ can be chosen independently of $r$. By subadditivity of Riesz capacity, there exists some color such that its index set $I$ satisfies
\begin{equation}\label{eq:color-class-capacity}
    \sum_{i\in I}\Cap_\xi(K_i) \ge N^{-1}\Cap_\xi(K).
\end{equation}
The events $\overline{H}_i$, $i\in I$, are independent by restriction. Combining this fact with~\eqref{eq:local-closed-hit} and~\eqref{eq:color-class-capacity}, we obtain
\begin{equation}\label{eq:closed-cluster-avoidance}
\begin{aligned}
    \mathbb{P}\bigl(\overline{\mathcal C}\cap K =\emptyset \text{ for all }\overline{\mathcal C}\in \overline{\mathfrak C}\bigr) &\le\prod_{i\in I} \bigl(1-\mathbb{P}(\overline{H}_i)\bigr) \le\exp \Bigl(-c r^{-\xi} \sum_{i\in I}\Cap_\xi(K_i) \Bigr) \\
    &\le\exp \Bigl(-\frac{c}{N}r^{-\xi} \Cap_\xi(K) \Bigr).
\end{aligned}
\end{equation}
Letting $r\downarrow0$ in~\eqref{eq:closed-cluster-avoidance} completes the proof.
\end{proof}

\section{Simple SLE}\label{sec:simple}

In this section, we verify~\eqref{eq:P1},~\eqref{eq:P2}, and~\eqref{eq:J} for chordal SLE$_\kappa$ with $0<\kappa \le 4$, thereby proving Theorem~\ref{thm:applications}(c). The first two estimates follow readily from the one- and two-point estimates of Rezaei--Zhan~\cite{RZ17,RZ18}, so the main task is to establish the joint hitting lower bound~\eqref{eq:J}.

Let us first give an outline of the proof. As mentioned in Remark~\ref{rem:interp},~\eqref{eq:J} can be interpreted as an up-to-constant positive correlation bound, conditional on the curve hitting a common ball. Such a bound is already known for the two-point Green's function; see, e.g.,~\cite[Lemma 1.3]{LZ13}. The difficulty here is to obtain a bound that holds uniformly over arbitrary closed (and possibly overlapping) sets $A,B$, since point estimates do not directly provide this control. Moreover, exploring the curve until it first hits $A$ can substantially distort the remaining domain seen by $B$, particularly when $A$ is allowed to be pathological.

To overcome this difficulty, we first establish a lower bound for sets that are well separated relative to their diameters; see Proposition~\ref{prop:sle-sep}. The proof relies on two main ingredients:

\begin{enumerate}[label=(\roman*)]
    \item \emph{Comparison between domains.} The probability that chordal SLE$_\kappa$ hits a small set $A$ near a point $a$ is comparable to the Green's function at $a$ multiplied by a factor that depends on $A$ but not on the domain; see Proposition~\ref{s:prop:compare}.
    \item \emph{Near-independence around the endpoints.} Up to a multiplicative constant, chordal SLE$_\kappa$ hits two sets near its endpoints independently; see Corollary~\ref{s:cor:product}.
\end{enumerate}

Write $s=1-\kappa/8$. For sets $A$ and $B$ near two separated points $a$ and $b$, respectively, we explore chordal SLE$_\kappa$ in $\mathbb D$ from both endpoints and show that, with probability of order $|a-b|^s$ (consistent with the two-point estimate), the curve comes close to both $a$ and $b$ and satisfies certain regularity conditions; see Lemma~\ref{s:lem:sep-event}. On this event, the remaining curve is chordal SLE$_\kappa$ in the remaining domain, with $A$ and $B$ lying near its two respective endpoints, allowing us to apply (ii). We then use (i) to compare the hitting probabilities in the remaining domain with the original probabilities $p(A)$ and $p(B)$, thereby proving Proposition~\ref{prop:sle-sep}. Finally, we remove the separation assumption through a general argument; see Lemma~\ref{lem:concentration}.

The remainder of this section is organized as follows. Section~\ref{s:sec:green} reviews some basic properties of SLE and its variants, and verifies~\eqref{eq:P1} and~\eqref{eq:P2}. In Section~\ref{s:sec:annular}, we construct an auxiliary law for local comparison between two-sided radial and two-sided whole-plane SLE; under this law, the remaining curves conditionally follow annulus SLE (Theorem~\ref{s:thm:local}). Section~\ref{s:sec:annulus-estimates} then provides a uniform positive lower bound for the probability that annulus SLE stays between two concentric circles (Theorem~\ref{s:thm:annular}). These results are used in Section~\ref{s:sec:compare} to compare hitting probabilities across domains (Proposition~\ref{s:prop:compare}) and obtain a product lower bound near the endpoints (Corollary~\ref{s:cor:product}). Finally, Section~\ref{s:sec:joint} combines these ingredients to prove~\eqref{eq:J}.

\subsection{SLE preliminaries and basic estimates}\label{s:sec:green}

We first review the definition of chordal SLE$_\kappa$ which serves as a common setup for Sections~\ref{sec:simple} and~\ref{sec:nonsimple}. For $\kappa>0$, chordal SLE$_\kappa$ in the upper half-plane $\mathbb H$ from $0$ to $\infty$ is defined as the random curve $\gamma_{\mathbb H}$ generated by the Loewner equation
\[
    \partial_t h_t(z)=\frac{2}{h_t(z)-W_t}, \qquad h_0(z)=z,
\]
where $W_t=\sqrt{\kappa} B_t$ and $(B_t)_{t \ge 0}$ is a standard Brownian motion. For each $t \ge 0$, $h_t$ is the conformal map from the unbounded connected component of $\mathbb H \setminus \gamma_{\mathbb H}([0,t])$ to $\mathbb H$. For any simply connected domain $\Omega \subsetneq \mathbb C$ with two distinct prime ends $u,v$, chordal SLE$_\kappa$ in $\Omega$ from $u$ to $v$ is defined via conformal transform, and we write $\PP^{u,v}_\Omega$ for its law.

For a simply connected domain $\Omega \subsetneq \mathbb C$ and $a \in \Omega$, the \emph{conformal radius} of $\Omega$ seen from $a$ is $\CR(a;\Omega)=|f'(a)|^{-1}$, where $f:\Omega \to \mathbb D$ is a conformal map with $f(a)=0$.

For a nontrivial compact set $K\subset\mathbb C$ such that $\widehat{\mathbb C} \setminus K$ is simply connected, its \emph{logarithmic capacity} $\operatorname{lcap}(K)>0$ is specified by the normalized exterior map
\[
    \Phi_K: \widehat{\mathbb C} \setminus K \longrightarrow \widehat{\mathbb C} \setminus \overline{\mathbb D}, \qquad \Phi_K(w)=\frac{w}{\operatorname{lcap}(K)}+O(1) \quad \text{as } w \to \infty.
\]
The distortion estimates used below are stated in Lemma~\ref{s:lem:koebe} in Appendix~\ref{app:conformal}.

Let $0<\kappa<8$, put $s=1-\kappa/8$, and let $\gamma$ be chordal SLE$_\kappa$ in $\mathbb D$ from $-1$ to $1$. By a slight abuse of notation, we also use $\gamma$ to denote its trace, including the endpoints $\pm 1$. Recall from Section~\ref{sec:applications} the function $g(r)=(r\wedge 1)^{-s}$ and the domain $D$ satisfying $\overline D\subset\mathbb D$. Fix an open set $D'$ such that $\overline D \subset D'$ and $\overline{D'} \subset \mathbb D$. We write $B_r=B(0,r)$.

We first establish~\eqref{eq:P1} and~\eqref{eq:P2} for SLE$_\kappa$ throughout $0<\kappa<8$ using one- and two-point estimates. We note that analogous estimates in terms of conformal radius were already obtained in~\cite{LW13}. For convenience, we instead use the Euclidean-distance estimates of Rezaei--Zhan~\cite{RZ17,RZ18}, invoking only the one- and two-point cases.

\begin{lemma}\label{lem:sle-points}
Let $0<\kappa<8$, $s=1-\kappa/8$, and let $\gamma$ be chordal SLE$_\kappa$ in $\mathbb D$ from $-1$ to $1$. There are $r_0,c,C>0$, depending only on $\kappa$ and $D'$, such that for $z,w\in D'$ and $0<r\le r_0$,
\[
    cr^s\le\PP \bigl(\dist(z,\gamma)\le r \bigr)\le Cr^s, \qquad \PP \bigl(\dist(z,\gamma)\le r,\ \dist(w,\gamma)\le r \bigr) \le Cr^{2s}(|z-w|\vee r)^{-s}.
\]
\end{lemma}

\begin{proof}
Write $\alpha=8/\kappa-1$. For $y>0$, define
\[
    P_y(t)=\begin{cases}
        y^{\alpha-s}t^s, & \text{for } 0<t\le y, \\
        t^\alpha, & \text{for } t \ge y.
    \end{cases}
\]
Let $\gamma_{\mathbb H}$ be chordal SLE$_\kappa$ in $\mathbb H$ from $0$ to $\infty$. For distinct points $z_0=0$ and $z_1,\dots,z_n \in \mathbb H$, write $y_j=\operatorname{Im}(z_j)$ and $l_j=\min_{0 \le i<j} |z_j-z_i|$. By~\cite[Theorem 1.1]{RZ17}, for any $r_j>0$,
\begin{equation}\label{s:eq:RZ17}
    \PP \bigl(\dist(z_j,\gamma_{\mathbb H})\le r_j\text{ for all }j\le n \bigr)\le C(n) \prod_{j=1}^n\frac{P_{y_j}(r_j\wedge l_j)}{P_{y_j}(l_j)}.
\end{equation}
Moreover, the case $n=1$ of~\cite[Theorem 4.3 and (2.3)--(2.5)]{RZ18} implies
\begin{equation}\label{s:eq:RZ18}
    \PP \bigl(\dist(z,\gamma_{\mathbb H})\le r \bigr)\ge c \, \frac{P_{\operatorname{Im}(z)}(r)}{P_{\operatorname{Im}(z)}(|z|)}, \quad \text{for } 0<r<|z|.
\end{equation}

We now transfer these estimates to the unit disk. Let $f(z)=i(1+z)/(1-z)$ be the conformal map from $\mathbb D$ to $\mathbb H$, so that $f(\gamma)$ has the law of $\gamma_{\mathbb H}$. Since $\overline{D'} \subset \mathbb D$, the map $f$ is bi-Lipschitz on a neighbourhood of $\overline{D'}$, and $|f(z)| \asymp \operatorname{Im}(f(z)) \asymp 1$ uniformly for $z \in D'$. Applying Lemma~\ref{s:lem:koebe}(ii) with $\vartheta=1/2$ therefore gives constants $r_0,c',C'>0$ such that, uniformly for $z \in D'$ and $0<r \le r_0$,
\[
    \overline{B(f(z),c'r)} \subset f\bigl(\overline{B(z,r)}\bigr)\subset \overline{B(f(z),C'r)}.
\]
Moreover, $P_{\operatorname{Im}(f(z))}(t) \asymp t^s$ uniformly for $z \in D'$ and $0<t \le M$, for any fixed $M<\infty$.

Applying~\eqref{s:eq:RZ17} with $n=1$ and~\eqref{s:eq:RZ18} at $f(z)$ yields the one-point bounds. For distinct $z,w \in D'$, apply~\eqref{s:eq:RZ17} with $n=2$, $z_1=f(z)$, $z_2=f(w)$ and $r_1=r_2=C'r$. Since $l_1=|f(z)| \asymp 1$ and $l_2=|f(w)| \wedge |f(w)-f(z)| \asymp |z-w|$, the resulting bound is $Cr^s((r\wedge|z-w|)/|z-w|)^s=Cr^{2s}(|z-w| \vee r)^{-s}$, as desired. The case $z=w$ follows from the one-point upper bound. This completes the proof.
\end{proof}

Since $g(r)=r^{-s}$ for $r \le 1$ and $(|z-w|\vee r)^{-s} \le g(|z-w|\vee r)$, Lemma~\ref{lem:sle-points} yields~\eqref{eq:P1} and~\eqref{eq:P2} for $X=\gamma$ on $D$ whenever $\varepsilon_0 \le \min\{r_0,1\}$.

For the remainder of this section, we fix $0<\kappa \le 4$ and focus on proving~\eqref{eq:J}. We first recall the one-point Green's function for chordal SLE$_\kappa$ and introduce several auxiliary SLE laws. Write $\alpha=8/\kappa-1 \ge 1$. Let $\Omega \subsetneq \mathbb C$ be a simply connected domain with two distinct prime ends $u,v$, and let $z \in \Omega$. The one-point Green's function $G_{\Omega}(z;u,v)$ for chordal SLE$_\kappa$ in $\Omega$ from $u$ to $v$ is defined by the limit of $\epsilon^{-s} \PP_\Omega^{u,v} \bigl( \dist(z,\gamma) \le \epsilon \bigr)$ as $\epsilon \downarrow 0$. This limit exists and is finite and positive; moreover, by~\cite[Theorem 2.4]{LR15}, we have
\begin{equation}\label{s:eq:green}
    G_\Omega(z;u,v)=c_\kappa\CR(z;\Omega)^{-s}S_\Omega(z;u,v)^\alpha, \qquad S_\Omega(z;u,v)=\sin(\arg f(z)),
\end{equation}
where $f:\Omega \to \mathbb H$ is a conformal map satisfying $f(u)=0$ and $f(v)=\infty$. The constant $c_\kappa$ is determined by the Minkowski-content normalization of natural measure specified below. The Green's function satisfies the conformal covariance relation, that is, for any conformal map $F$ defined on $\Omega$,
\begin{equation}\label{s:eq:green-covariance}
    G_\Omega(z;u,v)=|F'(z)|^s G_{F(\Omega)}(F(z);F(u),F(v)).
\end{equation}

The law of SLE$_\kappa$ conditioned to pass through $z$ can be constructed using the Green's function. This law is known as two-sided radial SLE$_\kappa$ through $z$ and is denoted by $\PP_\Omega^{u,v;z}$. Before the curve visits $z$, its Radon--Nikodym derivative with respect to chordal SLE$_\kappa$ is $G_{\Omega_t}(z;u_t,v)/G_\Omega(z;u,v)$, where $\Omega_t=\Omega \setminus \gamma([0,t])$ is the remaining domain and $u_t=\gamma(t)$ is the tip; see~\cite[Section 2]{LZ13}. After reaching $z$, the curve continues as chordal SLE$_\kappa$ from $z$ to $v$ in the remaining domain. Two-sided radial SLE$_\kappa$ is reversible and satisfies the domain Markov property; see~\cite[Section 2.2]{Zha21}. In particular, this allows us to explore the curve from both endpoints. Explore the curve first from $u$ and then from $v$, stopping at suitable stopping times before reaching a neighborhood of $z$. Let $V$ denote the remaining domain and let $u'$ and $v'$ denote the corresponding tips. Then the joint law of the two explored segments under $\PP_\Omega^{u,v;z}$ is absolutely continuous with respect to that under $\PP_\Omega^{u,v}$, with Radon--Nikodym derivative
\begin{equation}\label{s:eq:rn-derivative}
    \frac{d\PP^{u,v;z}_\Omega}{d\PP^{u,v}_\Omega}=\frac{G_V(z;u',v')}{G_\Omega(z;u,v)}.
\end{equation}

The segment of two-sided radial SLE$_\kappa$ before its visit to $z$ has the law of radial SLE$_\kappa(2)$ from $u$ to $z$ with force point $v$. To describe this process, consider distinct boundary points $u,v \in \partial\mathbb D$, and let $\eta$ be radial SLE$_\kappa(2)$ in $\mathbb D$ from $u$ to $0$ with force point $v$. Let $D_t$ be the component of $\mathbb D \setminus \eta([0,t])$ containing $0$, and let $h_t:D_t \to \mathbb D$ be the conformal map with $h_t(0)=0$ and $h_t'(0)>0$. Write $e^{iU_t}=h_t(\eta(t))$ and $e^{iV_t}=h_t(v)$ for the tip and the image of the force point, choosing the arguments continuously so that $\Theta_t=(U_t-V_t)/2 \in (0,\pi)$. The process is characterized by the radial Loewner equation
\begin{equation}\label{s:eq:radial-driving}
    \partial_t h_t(w)=h_t(w)\frac{e^{iU_t}+h_t(w)}{e^{iU_t}-h_t(w)}, \qquad dU_t=\sqrt{\kappa} \,dB_t+\cot\Theta_t \,dt, \qquad dV_t=-\cot\Theta_t \,dt,
\end{equation}
where $h_0(w)=w$, $e^{iU_0}=u$, $e^{iV_0}=v$, and $B$ is standard Brownian motion. In particular, the curve is parametrized by log conformal radius (so that $h_t'(0)=e^t$), and the half-angle $\Theta_t$ satisfies
\begin{equation}\label{s:eq:radial-time}
    d\Theta_t=\tfrac{\sqrt{\kappa}}{2} \,dB_t+\cot\Theta_t \,dt.
\end{equation}
Radial SLE$_\kappa(2)$ in a general simply connected domain is then defined by conformal invariance.

Whole-plane SLE$_\kappa(2)$ from $0$ to $\infty$ is defined using the same equations~\eqref{s:eq:radial-driving}, now indexed by $t \in \mathbb R$, with the stationary version of the driving process $(e^{iU_t},e^{iV_t})$. The associated conformal maps $h_t:\widehat{\mathbb C} \setminus K_t \to \widehat{\mathbb C} \setminus \overline{\mathbb D}$, where $K_t=\{0\} \cup \eta((-\infty,t])$, satisfy $\lim_{t \to -\infty} e^t h_t(w)=w$. For distinct $u,v \in \widehat{\mathbb C}$, whole-plane SLE$_\kappa(2)$ from $u$ to $v$ is defined by M\"obius maps~\cite[Section 3]{Zha21}.

We next define two-sided whole-plane SLE$_\kappa$ from $\infty$ to $\infty$ through $z$, whose law is denoted by $\mathbb Q^z$. To construct it, we first sample a whole-plane SLE$_\kappa(2)$ from $\infty$ to $z$, and, conditionally on this arm, append a chordal SLE$_\kappa$ from $z$ to $\infty$ in its complement. Two-sided whole-plane SLE$_\kappa$ is also reversible and satisfies the domain Markov property; see~\cite[Section 2.2]{Zha21}.

Let $d_\kappa=1+\kappa/8=2-s$ be the Hausdorff dimension of SLE$_\kappa$. For a compact set $K \subset \mathbb C$, its $d_\kappa$-dimensional Minkowski content is defined by
\[
    \operatorname{Cont}_{d_\kappa}(K)=\lim_{\epsilon \downarrow 0} \epsilon^{d_\kappa-2} \operatorname{Area}\{w:\dist(w,K)<\epsilon\},
\]
provided the limits exists. For chordal SLE$_\kappa$ $\gamma$ in $\Omega$, the $d_\kappa$-dimensional Minkowski content exists and is nontrivial, and $\operatorname{Cont}_{d_\kappa}(\gamma([0,t]))$ is continuous and increasing in $t$; see~\cite[Theorem 1.1]{LR15}. Hence, $\gamma$ can be parametrized by its $d_\kappa$-dimensional Minkowski content so that $\operatorname{Cont}_{d_\kappa}(\gamma([s,t]))=t-s$ for all $s<t$. This parametrization induces a natural measure $\mu_\gamma$ supported on the trace, such that $\mu_\gamma(A)=\operatorname{Cont}_{d_\kappa}(A \cap \gamma)$ for every compact $A \subset \Omega$. The same local construction and properties extend to two-sided radial SLE$_\kappa$ and two-sided whole-plane SLE$_\kappa$; see~\cite{Zha21}. Moreover, the natural measure satisfies the following transformation rule: for any conformal map $F$ defined on $\Omega$,
\[
    \mu_{F(\gamma)}(F(A))=\int_A |F'(z)|^{d_\kappa} \,\mu_\gamma(dz)
\]
for every compact $A \subset \Omega$; see~\cite[Lemma 2.6]{Zha21}. Under the normalization in~\eqref{s:eq:green}, we have
\[
    \EE^{u,v}_\Omega[\mu_\gamma(A)]=\int_A G_\Omega(z;u,v) \,d^2z
\]
for every compact set $A \subset \Omega$.

We record a comparison of Green's function that is uniform in the boundary points.

\begin{lemma}\label{s:lem:green-cmp}
Suppose $\Omega \subsetneq \mathbb C$ is simply connected, and $B(z_0,r) \subset \Omega$. Uniformly over distinct prime ends $u,v$ and $|z-z_0| \le r/4$, we have
\[
    G_\Omega(z;u,v) \asymp G_\Omega(z_0;u,v),
\]
with constants depending only on $\kappa$.
\end{lemma}

\begin{proof}
Let $f$ be a conformal map from $\Omega$ to $\mathbb D$ with $f(z_0)=0$, and set $\zeta=f(z)$. By conformal covariance and~\eqref{s:eq:green}, we have
\[
    \frac{G_\Omega(z;u,v)}{G_\Omega(z_0;u,v)}=\Bigl|\frac{f'(z)}{f'(z_0)}\Bigr|^s \cdot \frac{G_{\mathbb D}(\zeta;f(u),f(v))}{G_{\mathbb D}(0;f(u),f(v))}=\Bigl|\frac{f'(z)}{f'(z_0)}\Bigr|^s \cdot \frac{(1-|\zeta|^2)^{\alpha-s}}{|f(u)-\zeta|^\alpha\,|f(v)-\zeta|^\alpha}.
\]
Since $B(z_0,r) \subset \Omega$ and $|z-z_0| \le r/4$, the Schwarz lemma gives $|\zeta| \le 1/4$. As $|f(u)|=|f(v)|=1$, the second ratio is bounded above and below by positive constants depending only on $\kappa$. The same holds for the first ratio by applying Lemma~\ref{s:lem:koebe}(ii) to $f$ on $B(z_0,r)$. The result follows.
\end{proof}

There are two equivalent ways to sample chordal SLE$_\kappa$ with a marked point. One may first sample a chordal SLE$_\kappa$ curve $\gamma$ and then mark a point $z$ on its trace according to its natural measure $\mu_\gamma$, or first choose $z$ according to the Green's function reweighted area measure and then sample a two-sided radial SLE$_\kappa$ through $z$. This equivalence is made precise by~\cite[Corollary 4.3]{Zha19}, which gives the following identity of measures on pairs $(\gamma,z)$:
\begin{equation}\label{s:eq:marked}
    \PP_\Omega^{u,v}(d\gamma) \, \mu_\gamma(dz) = G_\Omega(z;u,v) \, d^2z \, \PP_\Omega^{u,v;z}(d\gamma).
\end{equation}

For an open set $A$ with compact closure in $\Omega$, write $M(A)=\mu_\gamma(A)$. Fix a parametrization of $\gamma$. For any stopping time $\tau$, define $M_\tau(A):=\mu_{\gamma([0,\tau))}(A)=\mu_\gamma(A \cap \gamma([0,\tau)))$. Under $\PP_\Omega^{u,v;z}$, let $T_z$ denote the unique time at which $\gamma$ visits $z$. The following hitting probability formulas follow directly from~\eqref{s:eq:marked}.

\begin{lemma}[Hitting probabilities]\label{s:lem:green-decomposition}
For an open set $A$ and a stopping time $\tau$ as above,
\begin{align}
    \PP^{u,v}_\Omega(\gamma \cap A \neq \emptyset) &=\int_AG_\Omega(z;u,v)\,\EE^{u,v;z}_\Omega \bigl[M(A)^{-1}\bigr] \, d^2z, \label{s:eq:green-decomposition} \\
    \PP^{u,v}_\Omega(\gamma([0,\tau)) \cap A \neq \emptyset) &=\int_AG_\Omega(z;u,v)\,\EE^{u,v;z}_\Omega \bigl[\1_{\{T_z<\tau\}}M_\tau(A)^{-1}\bigr] \,d^2z. \label{s:eq:green-decomposition-stop}
\end{align}
\end{lemma}

\subsection{Annulus SLE and local comparison}\label{s:sec:annular}

The main purpose of this subsection is to prove Theorem~\ref{s:thm:local}, which will allow us to compare the probabilities of hitting a small set $A$ in different domains. By~\eqref{s:eq:green-decomposition}, this requires estimating the reciprocal of the mass of $A$ under the natural measure of two-sided radial SLE through a point $z \in A$. We need both a uniform description of the two curve segments adjacent to $z$ and control of the remaining portions, which may make further visits to $A$. We obtain these properties by constructing an auxiliary law $\widehat\PP^{u,v;z}_\Omega$ that is uniformly comparable to $\PP^{u,v;z}_\Omega$.

Heuristically, at scales much smaller than $\dist(z,\partial\Omega)$, the curve near $z$ should resemble two-sided whole-plane SLE$_\kappa$ through $z$, whose law is $\mathbb Q^z$. Under the auxiliary law, the two segments traced from $z$ until their first exits from a small disk centered at $z$ have a joint law uniformly comparable to that under $\mathbb Q^z$. Conditionally on these segments, the remaining pair has the law of (bi-chordal) \emph{annulus SLE}, which we now introduce in terms of partition functions and loop measures, following~\cite{Law09PF,Law11MC}.

Recall that $\alpha=8/\kappa-1$. Denote
\[
    \mathsf a=\frac{2}{\kappa}, \qquad \mathsf b=\frac{6-\kappa}{2\kappa}, \qquad \mathbf c=\frac{(6-\kappa)(3\kappa-8)}{2\kappa}.
\]
Here $\mathsf b$ is the boundary scaling exponent satisfying $\mathsf a+2\mathsf b=\alpha$, and $\mathbf c$ is the central charge.

Write $\mathcal H_\Omega(u,v)$ for the boundary Poisson kernel, normalized as in~\cite[Section 3.1]{Law11MC}, so that $\mathcal H_{\mathbb H}(u,v)=|u-v|^{-2}$ for $u,v \in \mathbb R$ and $u \neq v$. It satisfies the conformal covariance rule
\[
    \mathcal H_\Omega(u,v)=|f'(u)| \, |f'(v)| \, \mathcal H_{f(\Omega)}(f(u),f(v)).
\]
In a simply connected domain $\Omega$, the (unnormalized) chordal SLE measure is $\mu_\Omega(u,v)=\mathcal H_\Omega(u,v)^{\mathsf b}\PP^{u,v}_\Omega$; see~\cite[Section 4.1]{Law11MC}. We define the two-sided radial partition function by
\begin{equation}\label{s:eq:Zrad}
    Z^{\rm rad}_\Omega(u,v;z)=\mathcal H_\Omega(u,v)^{\mathsf b}\,G_\Omega(z;u,v).
\end{equation}
To express the two-sided radial partition function~\eqref{s:eq:Zrad} in disk coordinates, let $f:\Omega \to \mathbb D$ be a conformal map with $f(z)=0$. Then we have $S_\Omega(z;u,v)=|f(u)-f(v)|/2$, so the Green's function formula~\eqref{s:eq:green} becomes $G_\Omega(z;u,v)=2^{-\alpha} c_\kappa \CR(z;\Omega)^{-s} |f(u)-f(v)|^\alpha$. Moreover, conformal covariance of the boundary Poisson kernel gives $\mathcal H_\Omega(u,v)=|f'(u)| \, |f'(v)|/|f(u)-f(v)|^2$. Substituting these expressions into~\eqref{s:eq:Zrad} and using $\alpha-2\mathsf b=\mathsf a$, we obtain
\begin{equation}\label{s:eq:Zrad-disk}
    Z^{\rm rad}_\Omega(u,v;z) = c_\kappa^{\rm rad} |f'(u)f'(v)|^{\mathsf b} \, \CR(z;\Omega)^{-s} \, |f(u)-f(v)|^{\mathsf a},
\end{equation}
where $c_\kappa^{\rm rad}:=2^{-\alpha}c_\kappa$.

We also record the partition function formula for exterior domains. Let $K \subset \mathbb C$ be a nontrivial compact connected set containing $z$ such that $\widehat{\mathbb C} \setminus K$ is connected, and let $x,y$ be distinct prime ends of $\widehat{\mathbb C} \setminus K$. Let
\[
    \Phi_K: \widehat{\mathbb C} \setminus K \longrightarrow \widehat{\mathbb C} \setminus \overline{\mathbb D}, \qquad \Phi_K(w)=\frac{w-z}{\operatorname{lcap}(K)}+O(1) \quad \text{as } w \to \infty
\]
be the normalized exterior conformal map. The Green's function is given by $G_{\widehat{\mathbb C}\setminus K}(\infty;x,y)=2^{-\alpha} c_\kappa \operatorname{lcap}(K)^s |\Phi_K(x)-\Phi_K(y)|^\alpha$. Hence,~\eqref{s:eq:Zrad-disk} yields
\begin{equation}\label{s:eq:Zext}
    Z^{\rm rad}_{\widehat{\mathbb C}\setminus K}(x,y;\infty)=c_\kappa^{\rm rad} |\Phi_K'(x)\Phi_K'(y)|^{\mathsf b} \, \operatorname{lcap}(K)^s \, |\Phi_K(x)-\Phi_K(y)|^{\mathsf a}.
\end{equation}

To compare SLE measures in different domains, we use the planar Brownian loop measure defined in Section~\ref{sec:bls}. For an open set $V \subseteq \widehat{\mathbb C}$ and Borel sets $K,F \subset \widehat{\mathbb C}$, write $\mathsf m(K,F;V)$ for the $\mu_{\mathbb C}^{\mathrm{loop}}$-measure of loops contained in $V$ that intersect both $K$ and $F$.
For disjoint nonpolar closed sets $K,F \subset \widehat{\mathbb C}$, the quantity $\mathsf m(K,F;\widehat{\mathbb C})$ is infinite but can be normalized as follows:
\[
    \mathsf m^*(K,F)=\lim_{T\to\infty} \bigl( \mathsf m(K,F;B_T)-\log\log T \bigr).
\]
By~\cite[Theorem 1.1]{FL13}, the limit exists and is M\"obius invariant. Moreover, if $K \subset K'$ are closed sets with $K'\cap F=\emptyset$, then we have
\begin{equation}\label{s:eq:loop-incr}
    \mathsf m^*(K',F)-\mathsf m^*(K,F)=\mathsf m\bigl(K' \setminus K,F;\widehat{\mathbb C}\setminus K \bigr).
\end{equation}

We now define the SLE measures in doubly connected domains. Let $U$ be a doubly connected domain, with distinct prime ends $x,y$ on one boundary component and distinct prime ends $u,v$ on the other. The measure $\mu_U(x,u)$ of a single curve is obtained by extending the corresponding unnormalized measures in simply connected domains via boundary perturbation; see~\cite[Section 4.1]{Law11MC} or~\cite[Equation (1.4)]{FL13}. More precisely, for any subdomain $V \subset U$ that agrees with $U$ in neighborhoods of $x$ and $u$, it satisfies
\begin{equation}\label{s:eq:chordal-restriction}
    \mu_V(x,u)(d\eta)=\1_{\{\eta\subset V\}} e^{\mathbf c \, \mathsf m(\eta,U\setminus V;U)/2} \mu_U(x,u)(d\eta).
\end{equation}
Following~\cite[Definition 1]{JL18}, we define the bi-chordal measure $\mu_U(x,y;u,v)$ on pairs of curves $(\eta_1,\eta_2)$ joining $x$ to $u$ and $y$ to $v$, respectively, by
\begin{equation}\label{s:eq:def-annulus-sle}
    \mu_U(x,y;u,v)(d\eta_1,d\eta_2)=\1_{\{\eta_1 \cap \eta_2=\emptyset\}} e^{\mathbf c \, \mathsf m(\eta_1,\eta_2;U)/2} \, \mu_U(x,u)(d\eta_1) \, \mu_U(y,v)(d\eta_2).
\end{equation}
Write $Z_U(x,y;u,v) \in (0,\infty)$ for its total mass, and let $\PP_U(x,y;u,v)=\mu_U(x,y;u,v)/Z_U(x,y;u,v)$ be the normalized probability measure, which we call \emph{annulus SLE$_\kappa$}. It follows directly from the definition that the partition function of (bi-chordal) annulus SLE$_\kappa$ also satisfies the conformal covariance rule
\begin{equation}\label{s:eq:Z-covariance}
    Z_U(x,y;u,v)=|f'(x)f'(y)f'(u)f'(v)|^{\mathsf b} \, Z_{f(U)}(f(x),f(y);f(u),f(v)).
\end{equation}

In addition, the measure admits the following decomposition by~\cite[Section 2.3]{JL18}:
\begin{equation}\label{s:eq:condition}
    \mu_U(x,y;u,v)(d\eta_1,d\eta_2)=\mu_U(y,v)(d\eta_2) \, \mu_{U \setminus \eta_2}(x,u)(d\eta_1).
\end{equation}
In other words, under $\PP_U(x,y;u,v)$, the conditional law of $\eta_1$ given $\eta_2$ is that of chordal SLE$_\kappa$ in $U \setminus \eta_2$ from $x$ to $u$. Reversibility and the domain Markov property allow us to explore the two curves successively, starting from either endpoint of either curve; see~\cite[Section 4.1]{Law11MC} and~\cite[Section 2.3]{JL18}.

Let $\mathbb A_m=\{z \in \mathbb C:e^{-m}<|z|<1\}$. By~\cite[Theorem 4]{JL18}, there exists $m_0=m_0(\kappa)>0$ such that, for every $m \ge m_0$,
\begin{equation}\label{s:eq:JL}
    Z_{\mathbb A_m}\bigl(e^{-m+i\phi_1},e^{-m+i\phi_2};e^{i\theta_1},e^{i\theta_2}\bigr) \asymp m^{\mathbf c/2} e^{m(2\mathsf b-s)} \Bigl|\sin\frac{\phi_2-\phi_1}{2}\Bigr|^{\mathsf a} \, \Bigl|\sin\frac{\theta_2-\theta_1}{2}\Bigr|^{\mathsf a},
\end{equation}
with the implicit constant depending only on $\kappa$.

The following lemma compares annular and two-sided radial partition functions.

\begin{lemma}\label{s:lem:W}
Fix $0<\kappa \le 4$. There exist $\varepsilon_2 \in (0,1)$ and $C_{\rm W}\ge1$, depending only on $\kappa$, with the following property. Let $\Omega \subsetneq \mathbb C$ be a simply connected domain with distinct prime ends $u,v$, and let $z \in \Omega$. Let $K \subset \overline{B(z,\varepsilon_2 \dist(z,\partial\Omega))}$ be a nontrivial compact set containing $z$ such that $\widehat{\mathbb C}\setminus K$ is simply connected. Let $x,y$ be distinct prime ends of $\widehat{\mathbb C}\setminus K$, and define
\begin{equation}\label{s:eq:W}
    W_\Omega(K):=e^{\mathbf c\,\mathsf m^*(K,\Omega^c)/2}\,\frac{Z_{\Omega\setminus K}(x,y;u,v)}{Z^{\rm rad}_{\widehat{\mathbb C}\setminus K}(x,y;\infty)},
\end{equation}
where $x,y,u,v$ are omitted from the notation for brevity. Then
\[
    C_{\rm W}^{-1}Z^{\rm rad}_\Omega(u,v;z)\le W_\Omega(K)\le C_{\rm W}\,Z^{\rm rad}_\Omega(u,v;z).
\]
\end{lemma}

\begin{proof}
By translation and scaling, we may assume that $z=0$ and $\dist(0,\partial \Omega)=1$, so $K \subset \overline{B_{\varepsilon_2}}$. Write $\rho_\Omega=\CR(0;\Omega)$ and $t=\operatorname{lcap}(K)$. Lemma~\ref{s:lem:koebe}(i) and (iii) give $1 \le \rho_\Omega \le 4$ and $0<t \le \varepsilon_2$. Let $\Psi:\Omega \setminus K \to \mathbb A_m$ be conformal with $\Psi(\partial \Omega)=\partial \mathbb D$, and let $f:\Omega \to \mathbb D$ be conformal with $f(0)=0$. By~\cite[Lemma 2.9]{FL13}, we have $e^{-m}\asymp t/\rho_\Omega$, and hence $m=\log(\rho_\Omega/t)+O(1)$. Choose $0<\varepsilon_2<\min\{\varepsilon_1,1/8\}$ sufficiently small that $m \ge \max\{m_0,1\}$, where $m_0$ is as in~\eqref{s:eq:JL}.

For the outer boundary, the Schwarz lemma implies $f(K) \subset f(\overline{B_{\varepsilon_2}}) \subset \overline{B_{\varepsilon_2}} \subset B_{\varepsilon_1}$. Since $\Psi \circ f^{-1}:\mathbb D \setminus f(K) \to \mathbb A_m$ is a conformal bijection mapping $\partial \mathbb D$ onto $\partial \mathbb D$, applying Lemma~\ref{s:lem:ann-derivative} gives
\begin{equation}\label{s:eq:outer-boundary}
    |\Psi'(u)\Psi'(v)|^{\mathsf b} \asymp |f'(u)f'(v)|^{\mathsf b}, \qquad |\Psi(u)-\Psi(v)|\asymp|f(u)-f(v)|.
\end{equation}

For the inner boundary, write $I_K=1/\Phi_K:\widehat{\mathbb C} \setminus K \to \mathbb D$. The map $\zeta \mapsto I_K(\varepsilon_2/\zeta)$ extends holomorphically to $\mathbb D$ with value $0$ at the origin, thus the Schwarz lemma gives $|I_K(w)| \le \varepsilon_2/|w|$ for $|w|>\varepsilon_2$. Therefore, $E:=I_K(\widehat{\mathbb C} \setminus \Omega)$ is a nontrivial compact subset of $\overline{B_{\varepsilon_2}} \subset B_{\varepsilon_1}$ containing $0$. The map $\zeta \mapsto e^{-m}/(\Psi \circ I_K^{-1}(\zeta))$ is a conformal bijection from $\mathbb D \setminus E$ onto $\mathbb A_m$ mapping $\partial \mathbb D$ onto $\partial \mathbb D$. Applying Lemma~\ref{s:lem:ann-derivative} yields
\begin{equation}\label{s:eq:inner-boundary}
    |\Psi'(x)\Psi'(y)|^{\mathsf b} \asymp e^{-2\mathsf b m} |\Phi_K'(x)\Phi_K'(y)|^{\mathsf b}, \qquad |\Psi(x)-\Psi(y)| \asymp e^{-m} |\Phi_K(x)-\Phi_K(y)|.
\end{equation}

By conformal covariance~\eqref{s:eq:Z-covariance}, we express $Z_{\Omega \setminus K}(x,y;u,v)$ in terms of $Z_{\mathbb A_m}(\Psi(x),\Psi(y);\Psi(u),\Psi(v))$. We then apply~\eqref{s:eq:JL} to the latter, with the two sine factors given by $e^m|\Psi(x)-\Psi(y)|/2$ and $|\Psi(u)-\Psi(v)|/2$, respectively. Combining this with the comparisons~\eqref{s:eq:outer-boundary}--\eqref{s:eq:inner-boundary}, we obtain
\begin{align*}
    Z_{\Omega \setminus K}(x,y;u,v)&=|\Psi'(x) \Psi'(y)|^{\mathsf b} \, |\Psi'(u) \Psi'(v)|^{\mathsf b} \, Z_{\mathbb A_m}(\Psi(x),\Psi(y);\Psi(u),\Psi(v)) \\
    &\asymp m^{\mathbf c/2}e^{-sm} |f'(u)f'(v)|^{\mathsf b} \, |f(u)-f(v)|^{\mathsf a} \times |\Phi_K'(x)\Phi_K'(y)|^{\mathsf b} \, |\Phi_K(x)-\Phi_K(y)|^{\mathsf a}.
\end{align*}
Dividing by~\eqref{s:eq:Zext} cancels all factors involving $x,y$ and yields
\begin{equation}\label{s:eq:compare-last}
    \frac{Z_{\Omega\setminus K}(x,y;u,v)}{Z^{\rm rad}_{\widehat{\mathbb C}\setminus K}(x,y;\infty)} \asymp m^{\mathbf c/2} e^{-sm} t^{-s} \, |f'(u)f'(v)|^{\mathsf b} \, |f(u)-f(v)|^{\mathsf a} \asymp Z^{\rm rad}_\Omega(u,v;0) \, m^{\mathbf c/2},
\end{equation}
where the last comparison follows from~\eqref{s:eq:Zrad-disk} and $e^{-m}/t \asymp \rho_\Omega^{-1}=\CR(0;\Omega)^{-1}$, and all implicit constants depend only on $\kappa$.

Finally,~\cite[Proposition 3.3]{FL13} implies $|\mathsf m^*(K,\Omega^c)+\log\log(\rho_\Omega/t)| \le Ct$ for an absolute constant $C$. Since $m \asymp \log(\rho_\Omega/t)$, it follows that $e^{\mathbf c\,\mathsf m^*(K,\Omega^c)/2} \asymp m^{-\mathbf c/2}$. Combining this with~\eqref{s:eq:compare-last} completes the proof.
\end{proof}

The following lemma compares partial explorations of annular SLE with two-sided radial SLE in terms of their partition functions.

\begin{lemma}\label{s:lem:rn-comparison}
Fix $0<\kappa \le 4$. Let $V \subset \widehat{\mathbb C}$ be a simply connected domain with distinct boundary prime ends $u,v$, and let $w \in V$. Let $F \subset V$ be a nontrivial compact set containing $w$, such that $\widehat{\mathbb C} \setminus F$ is simply connected, and let $x,y$ be distinct prime ends of $\widehat{\mathbb C} \setminus F$.

Under each of $\PP_{V \setminus F}(u,v;x,y)$ and $\PP^{u,v;w}_V$, explore first from $u$ and then from $v$ using the same stopping rules. Let $J_1,J_2$ be the explored segments and suppose both are disjoint from $F$. Write $J=J_1 \cup J_2$ and $V_J=V \setminus J$, and let $u',v'$ be the respective tips. Then the laws of $J$ under the two measures are mutually absolutely continuous, with Radon--Nikodym derivative
\[
    \frac{d\PP_{V \setminus F}(u,v;x,y)}{d\PP^{u,v;w}_V}(J)=e^{\mathbf c\,\mathsf m(J,F;V)/2} \, \frac{Z_{V_J \setminus F}(u',v';x,y) \, Z^{\rm rad}_V(u,v;w)}{Z_{V \setminus F}(u,v;x,y) \, Z^{\rm rad}_{V_J}(u',v';w)}.
\]
\end{lemma}

\begin{proof}
First consider the segment $J_1$ explored from $u$, whose tip is $u'$, and write $V_1=V \setminus J_1$. We claim that its laws under $\PP_{V \setminus F}(u,v;x,y)$ and $\PP^{u,v;w}_V$ are mutually absolutely continuous, with Radon--Nikodym derivative
\begin{equation}\label{s:eq:rn-partial}
    \frac{d\PP_{V \setminus F}(u,v;x,y)}{d\PP^{u,v;w}_V}(J_1)=e^{\mathbf c\,\mathsf m(J_1,F;V)/2} \, \frac{Z_{V_1 \setminus F}(u',v;x,y)\,Z^{\rm rad}_V(u,v;w)}{Z_{V \setminus F}(u,v;x,y)\,Z^{\rm rad}_{V_1}(u',v;w)}.
\end{equation}

To prove this, we compare both laws with chordal SLE under $\PP_V^{u,v}$. For two-sided radial SLE,~\eqref{s:eq:rn-derivative} and~\eqref{s:eq:Zrad} give
\begin{equation}\label{s:eq:rn-tworadial-chordal}
    \frac{d\PP_V^{u,v;w}}{d\PP_V^{u,v}}(J_1)=\frac{G_{V_1}(w;u',v)}{G_V(w;u,v)}=\frac{Z^{\rm rad}_{V_1}(u',v;w)}{Z^{\rm rad}_V(u,v;w)} \frac{\mathcal H_V(u,v)^{\mathsf b}}{\mathcal H_{V_1}(u',v)^{\mathsf b}}.
\end{equation}

For annular SLE, let $\eta_1,\eta_2$ denote the curves from $u$ to $x$ and from $v$ to $y$, respectively. Fix a realization of $\eta_2$. Then the domain $U:=V \setminus (F \cup \eta_2)$ is simply connected. By~\eqref{s:eq:condition}, the marginal law of $\eta_2$ under $\PP_{V \setminus F}(u,v;x,y)$ is
\[
    \frac{\mathcal H_U(u,x)^{\mathsf b}}{Z_{V \setminus F}(u,v;x,y)} \, \mu_{V \setminus F}(v,y)(d\eta_2),
\]
while the conditional law of $\eta_1$ given $\eta_2$ is $\PP_U^{u,x}$. Applying~\cite[Equation (1.2)]{FL13} and normalizing both measures gives
\begin{equation}\label{s:eq:rn-annulus-chordal-conditional}
    \frac{d\PP_U^{u,x}}{d\PP_V^{u,v}}(J_1)=\1_{\{J_1 \cap(F \cup \eta_2)=\emptyset\}} e^{\mathbf c \, \mathsf m(J_1,F \cup \eta_2;V)/2} \frac{\mathcal H_{U \setminus J_1}(u',x)^{\mathsf b}}{\mathcal H_U(u,x)^{\mathsf b}} \frac{\mathcal H_V(u,v)^{\mathsf b}}{\mathcal H_{V_1}(u',v)^{\mathsf b}}.
\end{equation}
To integrate~\eqref{s:eq:rn-annulus-chordal-conditional} over $\eta_2$, we first decompose the loop mass as $\mathsf m(J_1,F\cup\eta_2;V)=\mathsf m(J_1,F;V)+\mathsf m(J_1,\eta_2;V \setminus F)$. The second term can be absorbed into the measure of $\eta_2$ using~\eqref{s:eq:chordal-restriction}:
\[
    \1_{\{J_1 \cap \eta_2=\emptyset\}} e^{\mathbf c \, \mathsf m(J_1,\eta_2;V \setminus F)/2} \mu_{V \setminus F}(v,y)(d\eta_2)=\mu_{V \setminus (F \cup J_1)}(v,y)(d\eta_2).
\]
Moreover, the factor $\mathcal H_U(u,x)^{\mathsf b}$ cancels when the right-hand side of~\eqref{s:eq:rn-annulus-chordal-conditional} is multiplied by the marginal law of $\eta_2$. Since $J_1 \cap F=\emptyset$ and $U \setminus J_1=V \setminus (F \cup J_1 \cup \eta_2)$, integrating over $\eta_2$ gives
\begin{align}\label{s:eq:rn-annular-chordal}
    &\quad \frac{d\PP_{V \setminus F}(u,v;x,y)}{d\PP_V^{u,v}}(J_1) \nonumber \\
    &=e^{\mathbf c \, \mathsf m(J_1,F;V)/2} \frac{\mathcal H_V(u,v)^{\mathsf b}}{Z_{V \setminus F}(u,v;x,y) \, \mathcal H_{V_1}(u',v)^{\mathsf b}} \int \mathcal H_{V \setminus (F \cup J_1 \cup \eta_2)}(u',x)^{\mathsf b} \, \mu_{V \setminus (F \cup J_1)}(v,y)(d\eta_2) \nonumber \\
    &=e^{\mathbf c \, \mathsf m(J_1,F;V)/2} \frac{Z_{V \setminus (F \cup J_1)}(u',v;x,y)}{Z_{V \setminus F}(u,v;x,y)} \frac{\mathcal H_V(u,v)^{\mathsf b}}{\mathcal H_{V_1}(u',v)^{\mathsf b}}.
\end{align}
The last equality follows by taking total masses in~\eqref{s:eq:condition}. Dividing~\eqref{s:eq:rn-annular-chordal} by~\eqref{s:eq:rn-tworadial-chordal} proves~\eqref{s:eq:rn-partial}. Since the ratio is strictly positive and finite, the two laws are mutually absolutely continuous.

Finally, conditionally on $J_1$, the remaining curves have laws $\PP_{V_1 \setminus F}(u',v;x,y)$ and $\PP_{V_1}^{u',v;w}$, respectively. It follows from the same argument that the conditional Radon--Nikodym derivative for $J_2$ is
\[
    e^{\mathbf c\,\mathsf m(J_2,F;V_1)/2} \frac{Z_{V_J \setminus F}(u',v';x,y)\,Z^{\rm rad}_{V_1}(u',v;w)}{Z_{V_1 \setminus F}(u',v;x,y)\,Z^{\rm rad}_{V_J}(u',v';w)}.
\]
Multiplying this expression by~\eqref{s:eq:rn-partial} and using $\mathsf m(J_1,F;V)+\mathsf m(J_2,F;V_1)=\mathsf m(J_1 \cup J_2,F;V)$ proves the lemma.
\end{proof}

For an oriented simple curve $\gamma$ passing through $z$ and $r>0$ such that $\gamma$ exits $B(z,r)$ in both directions from $z$, let $K_r$ be the union of the two segments traced backward and forward from $z$ until their first exits from $B(z,r)$, with respective tips $x_r,y_r$. Under $\mathbb Q^z$, the domain Markov property implies that, conditionally on $K_r$, the remaining curve has law $\PP^{x_r,y_r;\infty}_{\widehat{\mathbb C} \setminus K_r}$.

We now state the comparison properties of the auxiliary law.

\begin{theorem}\label{s:thm:local}
Fix $0<\kappa \le 4$, and let $\varepsilon_2$ be as in Lemma~\ref{s:lem:W}. There exists $\mathsf C \ge 1$, depending only on $\kappa$, such that for every simply connected domain $\Omega \subsetneq \mathbb C$ with distinct boundary prime ends $u,v$, and every $z \in \Omega$, there is a probability law $\widehat \PP^{u,v;z}_\Omega$ on simple curves in $\Omega$ from $u$ to $v$ through $z$ with the following properties.
\begin{enumerate}[label=(\roman*)]
    \item The laws $\widehat\PP^{u,v;z}_\Omega$ and $\PP^{u,v;z}_\Omega$ are mutually absolutely continuous, with Radon--Nikodym derivatives bounded between $\mathsf C^{-1}$ and $\mathsf C$.
    \item For every $0<r \le \varepsilon_2\dist(z,\partial\Omega)$, the laws of $K_r$ under $\widehat\PP^{u,v;z}_\Omega$ and $\mathbb Q^z$ are mutually absolutely continuous, with Radon--Nikodym derivatives bounded between $\mathsf C^{-1}$ and $\mathsf C$.
    \item For every $r$ as in (ii), under $\widehat\PP^{u,v;z}_\Omega$, the conditional law of the two remaining curves given $K_r$ is $\PP_{\Omega \setminus K_r}(x_r,y_r;u,v)$.
    \item Fix $r,R>0$ such that $r \le \varepsilon_2 R$ and $R<\dist(z,\partial \Omega)$, and fix $K_r$ as above. Under each of $\PP_{\Omega \setminus K_r}(x_r,y_r;u,v)$ and $\PP^{u,v;z}_\Omega$, explore first from $u$ and then from $v$, stopping each segment at its first entrance into $\overline{B(z,R)}$. Then the joint laws of the two explored segments under the two measures are mutually absolutely continuous, with Radon--Nikodym derivatives bounded between $\mathsf C^{-1}$ and $\mathsf C$.
\end{enumerate}
\end{theorem}

\begin{proof}
We begin by constructing $\widehat \PP_\Omega^{u,v;z}$. Fix any $0<r \le r' \le \varepsilon_2 \dist(z,\partial\Omega)$. Under $\mathbb Q^z$, conditionally on $K_r$, the remaining curve has law $\PP_{\widehat{\mathbb C} \setminus K_r}^{x_r,y_r;\infty}$. Apply Lemma~\ref{s:lem:rn-comparison} with $V=\widehat{\mathbb C} \setminus K_r$, $F=\widehat{\mathbb C} \setminus \Omega$, and $w=\infty$, exploring first from $x_r$ and then from $y_r$ until their first exits from $B(z,r')$. Let $J_{r,r'}:=K_{r'} \setminus K_r$ denote the newly explored portions. The Radon--Nikodym derivative of the law of $J_{r,r'}$ under $\PP_{\Omega \setminus K_r}(x_r,y_r;u,v)$ with respect to its law under $\PP_{\widehat{\mathbb C} \setminus K_r}^{x_r,y_r;\infty}$ is
\begin{equation}\label{s:eq:Wratio}
    e^{\mathbf c \, \mathsf m(J_{r,r'},\Omega^c;\widehat{\mathbb C}\setminus K_r)/2} \, \frac{Z_{\Omega \setminus K_{r'}}(x_{r'},y_{r'};u,v) \, Z^{\rm rad}_{\widehat{\mathbb C}\setminus K_r}(x_r,y_r;\infty)}{Z_{\Omega \setminus K_r}(x_r,y_r;u,v) \, Z^{\rm rad}_{\widehat{\mathbb C}\setminus K_{r'}}(x_{r'},y_{r'};\infty)}=\frac{W_\Omega(K_{r'})}{W_\Omega(K_r)},
\end{equation}
where the equality follows from~\eqref{s:eq:W} and~\eqref{s:eq:loop-incr}. By Lemma~\ref{s:lem:W}, $W_\Omega(K_r)$ is positive and integrable for every $r$ in the stated range. Since~\eqref{s:eq:Wratio} is a Radon--Nikodym derivative between conditional probability laws, it follows that $\EE_{\mathbb Q^z}[W_\Omega(K_{r'}) \mid K_r]=W_\Omega(K_r)$. In particular,
\[
    \widetilde W_\Omega:=\EE_{\mathbb Q^z}[W_\Omega(K_r)] \asymp Z^{\rm rad}_\Omega(u,v;z)
\]
does not depend on $r$, and satisfies the same two-sided bounds as $W_\Omega(K_r)$ in Lemma~\ref{s:lem:W}.

For any such $r$, construct a probability law as follows. First sample $K_r$ with a law whose Radon--Nikodym derivative with respect to its law under $\mathbb Q^z$ is $W_\Omega(K_r)/\widetilde W_\Omega$. Given $K_r$, sample two curves according to $\PP_{\Omega \setminus K_r}(x_r,y_r;u,v)$. Concatenating these curves to $K_r$ gives a simple curve from $u$ to $v$ through $z$.

For $r \le r' \le \varepsilon_2 \dist(z,\partial\Omega)$,~\eqref{s:eq:Wratio} implies that the resulting law of $K_{r'}$ has Radon--Nikodym derivative $W_\Omega(K_{r'})/\widetilde W_\Omega$ with respect to its law under $\mathbb Q^z$. By the domain Markov property, conditionally on $K_{r'}$, the remaining curves have law $\PP_{\Omega \setminus K_{r'}}(x_{r'},y_{r'};u,v)$. Thus the construction does not depend on the choice of $r$. We denote the resulting law by $\widehat\PP_\Omega^{u,v;z}$.

Property (iii) follows directly from the construction. Moreover, Lemma~\ref{s:lem:W} implies that $W_\Omega(K_r)/\widetilde W_\Omega$ is bounded between $C_{\rm W}^{-2}$ and $C_{\rm W}^2$, proving (ii) with $\mathsf C=C_{\rm W}^2$.

We next prove (iv). Fix $K_r$ as in the statement. Let $J_R$ be the union of two segments explored from $u$ and $v$ until their first entrances into $\overline{B(z,R)}$, with respective tips $u_R,v_R$, and let $\mathcal S_R$ be the sigma-algebra generated by these segments. The remaining domain $\Omega \setminus J_R$ contains $B(z,R)$. Applying Lemma~\ref{s:lem:rn-comparison} with $V=\Omega$, $F=K_r$, and $w=z$, we obtain the following Radon--Nikodym derivative of the law of $J_R$ under $\PP_{\Omega \setminus K_r}(x_r,y_r;u,v)$ with respect to its law under $\PP^{u,v;z}_\Omega$:
\begin{equation}\label{s:eq:outer-rn-derivative}
    e^{\mathbf c\,\mathsf m(J_R,K_r;\Omega)/2} \, \frac{Z_{\Omega \setminus (J_R \cup K_r)}(x_r,y_r;u_R,v_R) \, Z^{\rm rad}_\Omega(u,v;z)}{Z_{\Omega \setminus K_r}(x_r,y_r;u,v) \, Z^{\rm rad}_{\Omega \setminus J_R}(u_R,v_R;z)}=\frac{W_{\Omega \setminus J_R}(K_r)}{W_\Omega(K_r)} \, \frac{Z^{\rm rad}_\Omega(u,v;z)}{Z^{\rm rad}_{\Omega \setminus J_R}(u_R,v_R;z)}.
\end{equation}
The equality again follows from~\eqref{s:eq:W} and~\eqref{s:eq:loop-incr}. Here $W_{\Omega \setminus J_R}(K_r)$ is evaluated with boundary prime ends $x_r,y_r,u_R,v_R$. Since $\dist(z,\partial(\Omega \setminus J_R)) \ge R$ and $r \le \varepsilon_2 R$, Lemma~\ref{s:lem:W} implies that~\eqref{s:eq:outer-rn-derivative} lies between $C_{\rm W}^{-2}$ and $C_{\rm W}^2$. This proves (iv).

Finally, for each $0<R<\dist(z,\partial\Omega)$, choose $0<r \le \varepsilon_2 R$. By (iii), integrating~\eqref{s:eq:outer-rn-derivative} over the law of $K_r$ under $\widehat\PP_\Omega^{u,v;z}$ proves (i) on $\mathcal S_R$. As $R \downarrow 0$, these sigma-algebras $\mathcal S_R$ increase and determine the complete curve, so bounded martingale convergence proves (i).
\end{proof}

\subsection{Estimates for annulus SLE}\label{s:sec:annulus-estimates}

The main result of this subsection is a uniform positive lower bound on the probability that both annulus SLE curves remain inside a large disk while avoiding a small disk.

\begin{theorem}\label{s:thm:annular}
Fix $0<\kappa \le 4$. For every sufficiently large $L_1>1$, there exist $\varrho \in (0,1)$, $L_2>L_1$ and $\mathsf p>0$, depending only on $\kappa$ and $L_1$, with the following property. Let $R>0$, and let $K \subseteq \overline{B_R}$ be a nontrivial compact set containing $0$ such that $\widehat{\mathbb C} \setminus K$ is simply connected, with two distinct points $x,y \in \partial K \cap \partial B_R$, viewed as the prime ends of $\widehat{\mathbb C} \setminus K$ approached from outside $\overline{B_R}$. Let $\Omega \supseteq B_{L_1 R}$ be a simply connected domain with two distinct points $u,v \in \partial \Omega \cap \partial B_{L_1 R}$, viewed as the prime ends of $\Omega$ approached from inside $B_{L_1R}$. If $(\eta_1,\eta_2)$ is annulus SLE$_\kappa$ in $\Omega \setminus K$, joining $u$ to $x$ and $v$ to $y$, respectively, then
\[
    \PP\bigl(\eta_1 \cup \eta_2 \subset B_{L_2 R}\setminus \overline{B_{\varrho R}}\bigr) \ge \mathsf p.
\]
\end{theorem}

\begin{figure}[htbp]
\centering
\begingroup
\definecolor{anncurveone}{RGB}{28,75,116}
\definecolor{anncurvetwo}{RGB}{156,71,36}

\begin{tikzpicture}[
  x=.9cm,y=.9cm,
  font=\footnotesize,
  line cap=round,line join=round,
  scale circle/.style={
    draw=black!52,line width=.4pt,
    dash pattern=on 3pt off 2.5pt
  },
  boundary/.style={
    draw=black!85,line width=.7pt
  },
  mark label/.style={inner sep=.5pt},
  leader/.style={
    draw=black!60,line width=.35pt
  },
  first curve/.style={
    draw=anncurveone,line width=1.05pt
  },
  second curve/.style={
    draw=anncurvetwo,line width=1.05pt
  }
]
  \def\rsmall{.58}
  \def\rK{1.6}
  \def\rinner{2.65}
  \def\router{3.5}

  \coordinate (O) at (0,0);
  \coordinate (x) at (155:\rK);
  \coordinate (y) at (25:\rK);
  \coordinate (u) at (135:\rinner);
  \coordinate (v) at (45:\rinner);

  \def\OmegaPath{
    (u)
    .. controls (-1.35,2.40) and (-2.20,3.33) .. (-1.38,3.72)
    .. controls (-.70,4.03) and (-.30,3.22) .. (.52,3.30)
    .. controls (1.10,3.36) and (1.38,2.37) .. (v)
    .. controls (2.35,1.39) and (3.25,2.56) .. (3.80,1.72)
    .. controls (4.22,1.08) and (3.42,.48) .. (3.70,-.24)
    .. controls (4.05,-1.03) and (3.26,-1.23) .. (3.16,-1.82)
    .. controls (3.02,-2.61) and (2.12,-2.29) .. (1.65,-2.80)
    .. controls (1.12,-3.37) and (.63,-3.08) .. (.02,-3.52)
    .. controls (-.72,-4.04) and (-1.78,-3.43) .. (-1.98,-2.87)
    .. controls (-2.20,-2.26) and (-3.35,-2.50) .. (-3.54,-1.63)
    .. controls (-3.71,-.85) and (-3.04,-.53) .. (-3.29,.25)
    .. controls (-3.55,1.05) and (-2.46,1.29) .. (u)
    -- cycle
  }

  \begin{scope}
    \clip \OmegaPath;
    \fill[black!4,even odd rule]
      (O) circle (\router)
      (O) circle (\rsmall);
  \end{scope}

  \path[fill=black!23,draw=black!75,line width=.55pt]
    (x)
    .. controls (-1.15,.56) and (-1.00,.37) .. (-.72,.36)
    .. controls (-.45,.35) and (-.34,.48) .. (-.08,.39)
    .. controls (.18,.28) and (.37,.33) .. (.64,.34)
    .. controls (.98,.34) and (1.18,.62) .. (y)
    .. controls (1.28,.28) and (1.02,-.08) .. (.71,-.18)
    .. controls (.39,-.29) and (.20,-.16) .. (-.02,-.19)
    .. controls (-.30,-.24) and (-.53,-.19) .. (-.77,.02)
    .. controls (-1.04,.23) and (-1.26,.39) .. (x)
    -- cycle;

  \fill[pattern=north east lines,pattern color=black!25]
    (O) circle (\rsmall);
  \draw[draw=black!65,line width=.45pt]
    (O) circle (\rsmall);

  \draw[scale circle] (O) circle (\rK);
  \draw[scale circle] (O) circle (\rinner);
  \draw[scale circle,draw=black!75,line width=.55pt]
    (O) circle (\router);
  \draw[boundary] \OmegaPath;

  \draw[first curve]
    (u)
    .. controls (-1.65,1.57) and (-2.06,1.36) .. (-2.31,1.14)
    .. controls (-2.60,.89) and (-3.01,.48) .. (-2.81,.09)
      node[pos=.55,left=1pt,inner sep=.5pt,
           text=anncurveone] {$\eta_1$}
    .. controls (-2.75,-.04) and (-2.62,-.10) .. (-2.49,-.16)
    .. controls (-2.21,-.56) and (-1.43,-.94) .. (-.94,-.71)
    .. controls (-.64,-.57) and (-.89,-.39) .. (-1.16,-.31)
    .. controls (-1.51,-.21) and (-1.64,.31) .. (x);

  \draw[second curve]
    (v)
    .. controls (1.55,1.52) and (2.04,1.35) .. (2.24,1.07)
    .. controls (2.48,.76) and (2.88,.52) .. (2.69,.12)
      node[pos=.75,right=1pt,inner sep=.5pt,
           text=anncurvetwo] {$\eta_2$}
    .. controls (2.53,-.20) and (2.36,-.03) .. (2.18,-.30)
    .. controls (2.01,-.77) and (1.44,-1.05) .. (1.08,-.86)
    .. controls (.77,-.70) and (.91,-.46) .. (1.17,-.32)
    .. controls (1.53,-.12) and (1.71,.34) .. (y);

  \foreach \p in {x,y,u,v}
    \fill (\p) circle (1.4pt);

  \fill (O) circle (.9pt);
  \node[fill=black!23,inner sep=.4pt]
    at (-.25,.05) {$0$};
  \node[inner sep=.3pt]
    at (.78,.13) {$K$};

  \node[mark label,above left=1pt]  at (x) {$x$};
  \node[mark label,above right=1pt] at (y) {$y$};
  \node[mark label,above left=1pt]  at (u) {$u$};
  \node[mark label,above right=1pt] at (v) {$v$};

  \draw[leader] (0,-\rsmall) -- (0,-.83);
  \node[below,inner sep=1pt] at (0,-.83)
    {$\overline{B_{\varrho R}}$};

  \draw[leader] (-80:\rK) -- (.38,-1.87);
  \node[below,inner sep=1pt] at (.38,-1.87)
    {$\partial B_R$};

  \draw[leader] (-41:\rinner) -- (1.84,-2.08);
  \node[right,inner sep=2pt] at (1.84,-2.08)
    {$\partial B_{L_1R}$};

  \draw[leader] (-62:\router) -- (2.17,-3.39);
  \node[right,inner sep=2pt] at (2.17,-3.39)
    {$\partial B_{L_2R}$};

  \draw[leader] (3.80,1.72) -- (4.16,2.02);
  \node[right,inner sep=2pt] at (4.16,2.02)
    {$\partial\Omega$};

\end{tikzpicture}
\endgroup

\caption{The event in Theorem~\ref{s:thm:annular}: the curves $\eta_1$ and $\eta_2$ join $u$ to $x$ and $v$ to $y$, respectively, while staying in $B_{L_2 R} \setminus \overline{B_{\varrho R}}$. The gray region represents $K$. Corollary~\ref{s:cor:annular} extends the lower bound for avoiding $\overline{B_{\varrho R}}$ to arbitrary distinct prime ends $u,v$ of $\Omega$.}
\label{fig:annulus-event}
\end{figure}
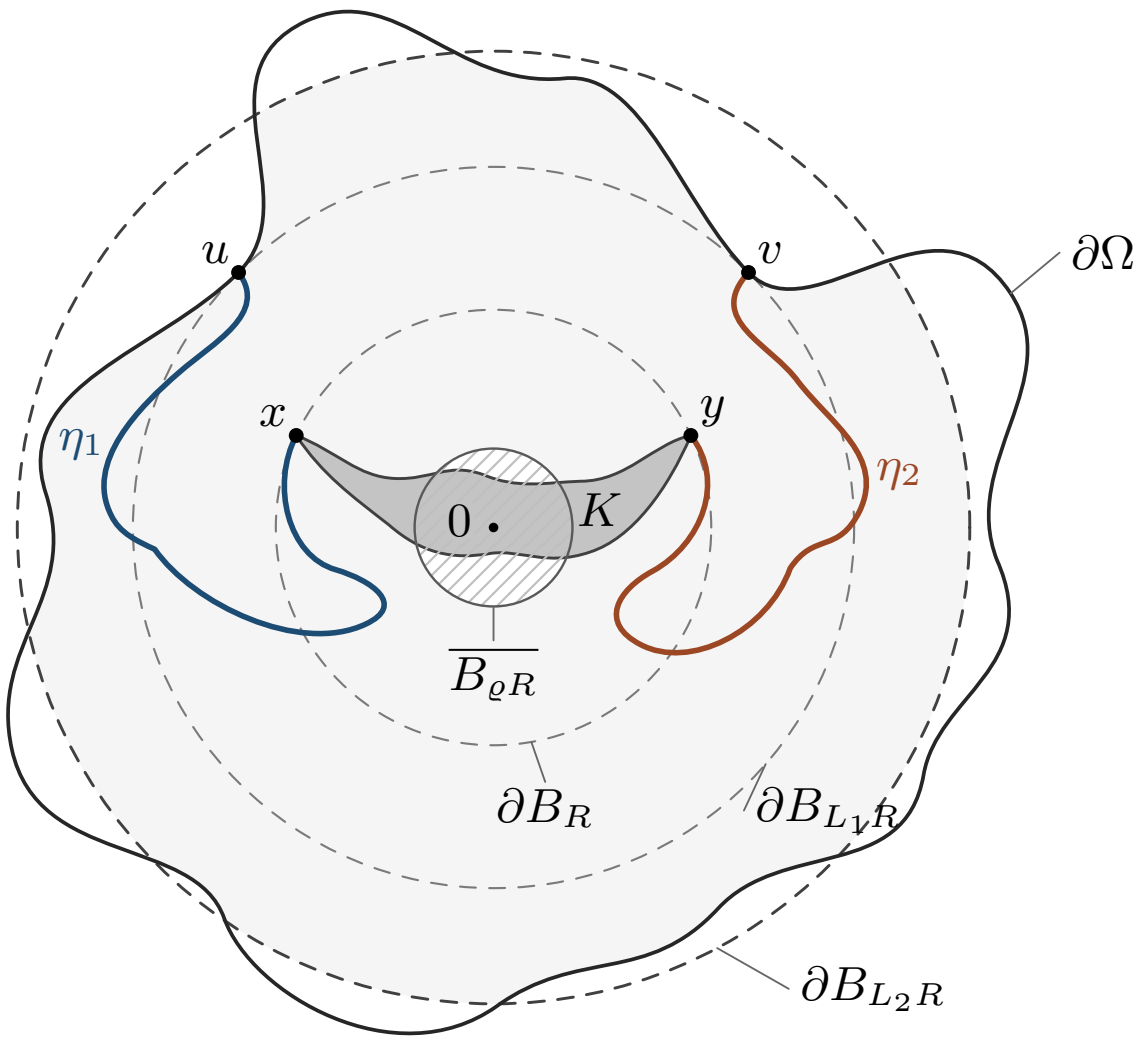

See Figure~\ref{fig:annulus-event} for an illustration. For later applications, we record the following corollary, extending the bound for avoiding the small disk to arbitrary distinct prime ends $u,v$ of $\Omega$.

\begin{corollary}\label{s:cor:annular}
Fix $0<\kappa \le 4$. Let $L_1, \varrho, \mathsf p$ and $K,R,x,y$ be as in Theorem~\ref{s:thm:annular}. Let $\Omega$ be a simply connected domain containing $\overline{B_{L_1 R}}$, and let $u,v$ be any two distinct prime ends of $\Omega$. If $(\eta_1,\eta_2)$ is annulus SLE$_\kappa$ in $\Omega \setminus K$, joining $u$ to $x$ and $v$ to $y$, respectively, then
\[
    \PP\bigl((\eta_1 \cup \eta_2) \cap \overline{B_{\varrho R}}=\emptyset \bigr) \ge \mathsf p.
\]
\end{corollary}

The proof of Theorem~\ref{s:thm:annular} is based on an escape estimate (Proposition~\ref{s:prop:fl}) and an angular separation estimate (Lemma~\ref{s:lem:angle}) for two-sided radial SLE$_\kappa$, as well as a comparison between annulus SLE and independent chordal SLEs (Lemma~\ref{s:lem:corridors}).

A \emph{crosscut} of a domain is a simple curve that lies in the domain except for its two endpoints, which are boundary prime ends. For curves or crosscuts $I,J$ in a simply connected domain $\Omega$, let $\mathcal E_\Omega(I,J)$ be the Brownian excursion measure in $\Omega$ between $I$ and $J$, with killing on the remaining boundary; see~\cite[Section 2]{FL15}. This measure is symmetric in $I$ and $J$ and conformally invariant. We will use the following two estimates.
\begin{itemize}
    \item Let $u,v$ be distinct boundary prime ends of $\Omega$, and let $z \in \Omega$. Suppose that $\gamma$ is two-sided radial SLE$_\kappa$ in $\Omega$ from $u$ to $v$ through $z$, and write $\gamma^-$ for its segment from $u$ to $z$ (which has law of radial SLE$_\kappa(2)$ from $u$ to $z$ with force point $v$). If $I$ is a deterministic simple curve in $\Omega$ from $u$ to $z$, then~\cite[Corollary 5.6]{FL15} gives
    \begin{equation}\label{s:eq:FL-cross}
        \PP\bigl(\gamma^-\cap \ell \neq \emptyset\bigr)\le C\mathcal E_\Omega(I,\ell)^\alpha
    \end{equation}
    for every crosscut $\ell$ of $\Omega$, where $C>0$ depends only on $\kappa$.
    \item Suppose that $T \ge 8R>0$ and $\partial \Omega \cap \overline{B_R} \neq \emptyset$. Let $(\ell_j)_j$ be the components of $\Omega \cap \partial B_T$ that are crosscuts. Then, for an absolute constant $c>0$,
    \begin{equation}\label{s:eq:FL-sum}
        \sum_j \mathcal E_\Omega(\partial B_R,\ell_j) \le 2 \mathcal E_\Omega(\partial B_R,\partial B_T) \le c(R/T)^{1/2}.
    \end{equation}
    The first inequality is~\cite[Lemma 3.3]{FL15}, and the second follows from the Beurling estimate, see~\cite[Equation (2.5)]{FL15}.
\end{itemize}

\begin{proposition}\label{s:prop:fl}
Fix $0<\kappa \le 4$. There exists $C>0$ depending only on $\kappa$ such that the following holds. Let $R>0$, and let $\Omega \subsetneq \mathbb C$ be a simply connected domain containing $B_R$. Let $u,v \in \partial \Omega \cap \partial B_R$ be distinct points, viewed as prime ends approached from inside $B_R$. If $\gamma$ is two-sided radial SLE$_\kappa$ in $\Omega$ from $u$ to $v$ through $0$, then for any $T \ge 8R$,
\[
    \PP(\gamma\not\subset B_T)\le C(R/T)^{\alpha/2}.
\]
\end{proposition}

\begin{proof}
Write $\gamma=\gamma^- \cup \gamma^+$, where $\gamma^-$ and $\gamma^+$ are the segments from $u$ and $v$ to $0$, respectively. Let $I$ be the line segment joining $0$ and $u$. The components $\ell_j$ of $\Omega \cap \partial B_T$ form an at most countable family of crosscuts. Since every Brownian excursion from $\ell_j$ to $I$ must hit $\partial B_R$, applying~\eqref{s:eq:FL-sum} gives
\[
    \sum_j \mathcal E_\Omega(I,\ell_j)\le \sum_j \mathcal E_\Omega(\partial B_R,\ell_j) \le c(R/T)^{1/2}.
\]
Since $\gamma^-$ does not hit $\partial \Omega$ except at $u$, any visit to $\partial B_T$ must hit one of the crosscuts $\ell_j$. By~\eqref{s:eq:FL-cross} and $\alpha \ge 1$,
\[
    \PP\bigl(\gamma^- \not \subset B_T\bigr) \le C \sum_j \mathcal E_\Omega(I,\ell_j)^\alpha \le C\Bigl(\sum_j \mathcal E_\Omega(I,\ell_j)\Bigr)^\alpha \le C c^\alpha (R/T)^{\alpha/2}.
\]
By reversibility of two-sided radial SLE, the same bound holds for $\gamma^+$. The claim follows from a union bound.
\end{proof}

Recall that, for radial SLE$_\kappa(2)$, $\Theta_t \in (0,\pi)$ denotes the half-angle between the images of the tip and the force point under the radial Loewner map. To handle the case where the two endpoints are close to each other, we need a mixing estimate for $\Theta_t$ that is uniform in the initial angle. Such a uniform mixing result is known; see, e.g.,~\cite[Lemma 2.9]{LW13}. For our purposes, however, the following soft estimate suffices.

\begin{lemma}[Angular separation]\label{s:lem:angle}
Fix $0<\kappa \le 4$. For radial SLE$_\kappa(2)$ in $\mathbb D$, write $\Theta_t \in (0,\pi)$ for the half-angle between the tip and the force point. Set $t_*=2\log4/(\kappa+4)$. Then, uniformly over $\Theta_0 \in (0,\pi)$,
\[
    \PP \bigl(\Theta_{t_*} \in [\pi/6,5\pi/6] \bigr)\ge 1/3.
\]
\end{lemma}

\begin{proof}
Since $\Theta_t$ satisfies the SDE~\eqref{s:eq:radial-time}, by It\^o's formula,
\[
    d\cos^2 \Theta_t=-\tfrac{\sqrt\kappa}{2}\sin(2\Theta_t) \,dB_t+\bigl(\tfrac{\kappa}{4}-(2+\tfrac{\kappa}{2})\cos^2\Theta_t\bigr) \, dt.
\]
Taking expectations and solving the resulting ODE, we obtain
\[
    \EE[\cos^2\Theta_{t_*}]=\frac{1}{2+8/\kappa}+\left(\cos^2\Theta_0-\frac{1}{2+8/\kappa}\right) e^{-(2+\kappa/2)t_*} \le \frac{1}{2}.
\]
Since $\Theta_{t_*} \notin [\pi/6,5\pi/6]$ if and only if $\cos^2 \Theta_{t_*}>3/4$, Markov's inequality gives $\PP(\cos^2\Theta_{t_*}>3/4) \le 2/3$, as desired.
\end{proof}

For annulus SLE, when the marked points on each boundary component are well separated and the modulus lies in a fixed compact interval, we can construct two disjoint corridors such that both curves stay in their respective corridors with uniformly positive probability. The following lemma makes this precise.

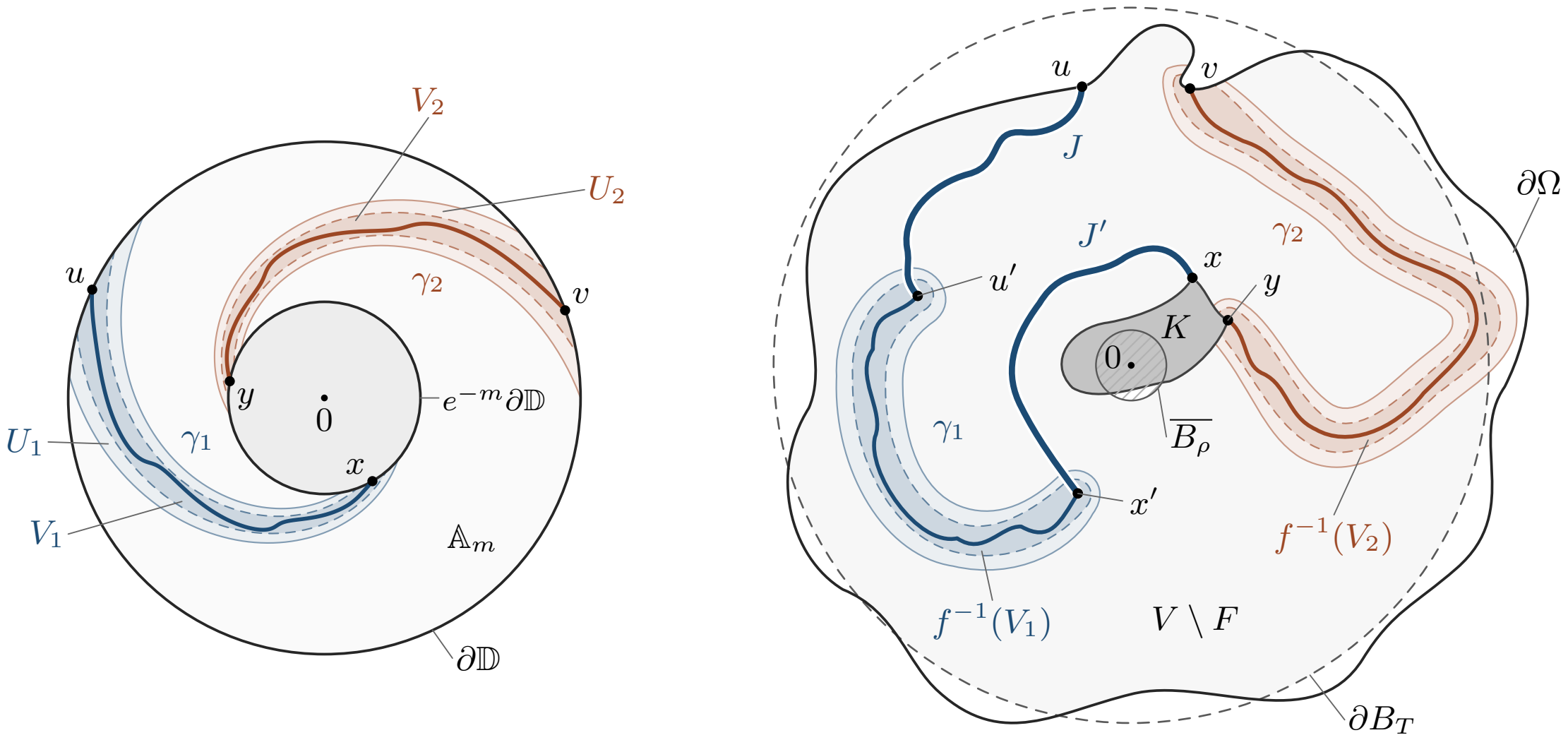
\begin{figure}[htbp]
\centering
\begingroup
\definecolor{anncurveone}{RGB}{28,75,116}
\definecolor{anncurvetwo}{RGB}{156,71,36}
\tikzset{
  ann boundary/.style={draw=black!85,line width=.7pt},
  ann leader/.style={draw=black!60,line width=.35pt},
  ann label/.style={inner sep=.7pt},
  ann scale/.style={draw=black!65,line width=.5pt,
    dash pattern=on 3pt off 2.5pt},
  ann first/.style={draw=anncurveone,line width=1.05pt},
  ann second/.style={draw=anncurvetwo,line width=1.05pt},
  ann explored/.style={draw=anncurveone,line width=1.65pt,
    preaction={draw=white,line width=3pt}}
}

\begin{minipage}[t]{.39\linewidth}
\vspace{0pt}
\begin{minipage}[c][7.4cm][c]{\linewidth}
\centering
\begin{tikzpicture}[
  x=.75cm,y=.75cm,font=\footnotesize,
  line cap=round,line join=round
]
  \def\router{3.2}
  \def\rinner{1.2}
  \def\thetaone{155}
  \def\thetatwo{20}
  \def\phione{300}
  \def\phitwo{170}
  \coordinate (O) at (0,0);
  \coordinate (u) at (\thetaone:\router);
  \coordinate (v) at (\thetatwo:\router);
  \coordinate (x) at (\phione:\rinner);
  \coordinate (y) at (\phitwo:\rinner);

  \def\CorridorPath#1#2#3{
    plot[variable=\t,domain=0:1,samples=70]
      ({\router*pow(\rinner/\router,\t)*
        cos((1-\t)*#1+\t*(#2)+#3)},
       {\router*pow(\rinner/\router,\t)*
        sin((1-\t)*#1+\t*(#2)+#3)})
    arc[start angle={#2+#3},end angle={#2-#3},radius=\rinner]
    -- plot[variable=\t,domain=1:0,samples=70]
      ({\router*pow(\rinner/\router,\t)*
        cos((1-\t)*#1+\t*(#2)-#3)},
       {\router*pow(\rinner/\router,\t)*
        sin((1-\t)*#1+\t*(#2)-#3)})
    arc[start angle={#1-#3},end angle={#1+#3},radius=\router]
    -- cycle
  }
  \fill[black!2] (O) circle (\router);
  \foreach \a/\b/\col in {
    \thetaone/\phione/anncurveone,
    \thetatwo/\phitwo/anncurvetwo}{
    \path[fill=\col!9,draw=\col!55,line width=.4pt]
      \CorridorPath{\a}{\b}{20};
    \path[fill=\col!22,draw=\col!70,line width=.4pt,
      dash pattern=on 2.5pt off 2pt]
      \CorridorPath{\a}{\b}{10};
  }
  \fill[black!7] (O) circle (\rinner);
  \draw[ann boundary] (O) circle (\router);
  \draw[ann boundary] (O) circle (\rinner);

  \def\WiggleOne#1{sin(180*(#1))*
    (6.2*sin(1080*(#1)+200)+.9*sin(540*(#1)+80))}
  \def\WiggleTwo#1{sin(180*(#1))*
    (6.0*sin(990*(#1)+260)+1.0*sin(450*(#1)+15))}
  \draw[ann first]
    plot[variable=\t,domain=0:1,samples=200]
      ({\router*pow(\rinner/\router,\t)*
        cos((1-\t)*\thetaone+\t*\phione+\WiggleOne{\t})},
       {\router*pow(\rinner/\router,\t)*
        sin((1-\t)*\thetaone+\t*\phione+\WiggleOne{\t})});
  \draw[ann second]
    plot[variable=\t,domain=0:1,samples=200]
      ({\router*pow(\rinner/\router,\t)*
        cos((1-\t)*\thetatwo+\t*\phitwo+\WiggleTwo{\t})},
       {\router*pow(\rinner/\router,\t)*
        sin((1-\t)*\thetatwo+\t*\phitwo+\WiggleTwo{\t})});

  \foreach \p in {x,y,u,v} \fill (\p) circle (1.35pt);
  \node[ann label,above left=1pt] at (u) {$u$};
  \node[ann label,above right=1pt] at (v) {$v$};
  \node[ann label,above left=1pt] at (x) {$x$};
  \node[ann label,below right=1pt] at (y) {$y$};
  \node[ann label,text=anncurveone] at (-1.58,-.55) {$\gamma_1$};
  \node[ann label,text=anncurvetwo] at (1.30,1.42) {$\gamma_2$};
  \node at (1.85,-1.75) {$\mathbb A_m$};
  \fill (O) circle (.9pt);
  \node[below=2pt,ann label] at (O) {$0$};

  \draw[ann leader] (192:2.76) -- (-3.45,-.55);
  \node[left,ann label,text=anncurveone] at (-3.45,-.55) {$U_1$};
  \draw[ann leader] (216:2.20) -- (-3.2,-1.7);
  \node[left,ann label,text=anncurveone] at (-3.2,-1.7) {$V_1$};
  \draw[ann leader] (57.5:2.76) -- (3.25,2.6);
  \node[right,ann label,text=anncurvetwo] at (3.25,2.6) {$U_2$};
  \draw[ann leader] (80:2.25) -- (1.3,3.5);
  \node[above,ann label,text=anncurvetwo] at (1.3,3.5) {$V_2$};
  \draw[ann leader] (\rinner,0) -- (1.43,0);
  \node[right,ann label,font=\scriptsize] at (1.43,0)
    {$e^{-m}\partial\mathbb D$};
  \draw[ann leader] (-65:\router) -- (1.6,-3.25);
  \node[right,ann label] at (1.6,-3.25) {$\partial\mathbb D$};
\end{tikzpicture}
\end{minipage}
\end{minipage}\hfill
\begin{minipage}[t]{.59\linewidth}
\vspace{0pt}
\begin{minipage}[c][7.4cm][c]{\linewidth}
\centering
\begin{tikzpicture}[
  x=1cm,y=1cm,font=\footnotesize,
  line cap=round,line join=round
]
  \def\rsmall{.33}
  \def\rlarge{3.35}
  \coordinate (O) at (0,0);
  \coordinate (u) at (100:2.65);
  \coordinate (v) at (78:2.65);
  \coordinate (x) at (55:1);
  \coordinate (y) at (25:1);
  \coordinate (ut) at (-2,.65);
  \coordinate (xt) at (-.5,-1.2);

  \def\OmegaPath{
    (u)
    .. controls (-.204118,2.654889) and (.05,3.35) .. (.43,3.15)
    .. controls (.85,2.90) and (.247740,2.656544) .. (v)
    .. controls (.903099,2.517243) and (1.35,3.18) .. (2.00,2.85)
    .. controls (2.80,2.60) and (2.60,1.95) .. (3.25,1.50)
    .. controls (3.90,1.00) and (3.75,.30) .. (3.50,-.20)
    .. controls (3.15,-.70) and (3.68,-1.35) .. (3.05,-1.90)
    .. controls (2.65,-2.25) and (2.45,-2.30) .. (2.17,-2.75)
    .. controls (1.70,-3.50) and (.70,-2.90) .. (0,-3.08)
    .. controls (-.70,-3.25) and (-1.20,-3.60) .. (-1.80,-3.06)
    .. controls (-2.10,-2.80) and (-2.20,-2.30) .. (-2.70,-2.10)
    .. controls (-3.20,-1.80) and (-3.40,-1.00) .. (-3.02,-.40)
    .. controls (-2.80,.10) and (-3.25,.80) .. (-2.90,1.50)
    .. controls (-2.55,2.30) and (-.903331,2.531599) .. (u)
    -- cycle
  }
  \def\KPath{
    (x)
    .. controls (.46,.61) and (.12,.46) .. (-.22,.40)
    .. controls (-.55,.36) and (-.80,.04) .. (-.55,-.21)
    .. controls (-.30,-.36) and (.12,-.18) .. (.36,-.15)
    .. controls (.61,-.05) and (.85,.23) .. (y)
    .. controls (.75,.50) and (.72,.71) .. (x)
    -- cycle
  }
  \def\OuterSlit{
    (u)
    .. controls (-.48,2.30) and (-.76,2.16) .. (-1.00,2.18)
    .. controls (-1.35,2.22) and (-1.18,1.88) .. (-1.53,1.79)
    .. controls (-1.86,1.70) and (-2.15,1.42) .. (-2.10,1.10)
    .. controls (-2.06,.91) and (-2.16,.84) .. (ut)
  }
  \def\InnerSlit{
    (x)
    .. controls (.43,1.10) and (.22,1.17) .. (-.06,1.01)
    .. controls (-.35,.80) and (-.63,.96) .. (-.86,.58)
    .. controls (-1.13,.22) and (-1.19,-.09) .. (-1.03,-.39)
    .. controls (-.89,-.67) and (-.71,-.92) .. (xt)
  }
  \def\WideOne{
    (-2.06,.91)
    .. controls (-2.40,.90) and (-2.79,.44) .. (-2.76,-.10)
    .. controls (-2.80,-.94) and (-2.34,-1.78) .. (-1.67,-1.88)
    .. controls (-1.08,-2.02) and (-.55,-1.74) .. (-.36,-1.39)
    .. controls (-.16,-1.12) and (-.45,-.88) .. (-.67,-1.03)
    .. controls (-.99,-1.34) and (-1.31,-1.43) .. (-1.60,-1.32)
    .. controls (-1.97,-1.18) and (-2.15,-.69) .. (-2.14,-.12)
    .. controls (-2.13,.11) and (-2.05,.27) .. (-1.85,.41)
    .. controls (-1.60,.60) and (-1.81,.93) .. (-2.06,.91)
    -- cycle
  }
  \def\NarrowOne{
    (-2.03,.80)
    .. controls (-2.32,.77) and (-2.63,.40) .. (-2.61,-.09)
    .. controls (-2.63,-.86) and (-2.24,-1.61) .. (-1.64,-1.75)
    .. controls (-1.22,-1.86) and (-.70,-1.69) .. (-.41,-1.31)
    .. controls (-.30,-1.15) and (-.48,-1.00) .. (-.62,-1.10)
    .. controls (-.97,-1.41) and (-1.35,-1.60) .. (-1.66,-1.46)
    .. controls (-2.06,-1.30) and (-2.33,-.73) .. (-2.30,-.11)
    .. controls (-2.30,.17) and (-2.17,.37) .. (-1.92,.53)
    .. controls (-1.78,.64) and (-1.88,.83) .. (-2.03,.80)
    -- cycle
  }
  \def\WideTwo{
    (.34,2.78)
    .. controls (.74,2.95) and (1.18,2.37) .. (1.53,2.11)
    .. controls (1.83,1.89) and (2.11,1.72) .. (2.37,1.43)
    .. controls (2.73,1.06) and (3.52,1.03) .. (3.60,.55)
    .. controls (3.69,.09) and (3.24,-.15) .. (2.94,-.40)
    .. controls (2.56,-.74) and (2.07,-1.14) .. (1.58,-.86)
    .. controls (1.24,-.65) and (1.12,-.20) .. (.79,.20)
    .. controls (.60,.39) and (.78,.73) .. (1.03,.59)
    .. controls (1.36,.39) and (1.53,-.12) .. (1.87,-.36)
    .. controls (2.10,-.51) and (2.38,-.22) .. (2.60,-.03)
    .. controls (2.88,.21) and (3.03,.28) .. (3.01,.43)
    .. controls (2.99,.61) and (2.30,.76) .. (1.98,1.13)
    .. controls (1.73,1.43) and (1.46,1.53) .. (1.16,1.75)
    .. controls (.84,1.99) and (.48,1.99) .. (.34,2.44)
    .. controls (.30,2.55) and (.27,2.72) .. (.34,2.78)
    -- cycle
  }
  \def\NarrowTwo{
    (.42,2.71)
    .. controls (.75,2.84) and (1.11,2.26) .. (1.43,2.01)
    .. controls (1.74,1.77) and (2.02,1.64) .. (2.27,1.32)
    .. controls (2.62,.94) and (3.40,.93) .. (3.45,.51)
    .. controls (3.52,.15) and (3.14,-.04) .. (2.84,-.29)
    .. controls (2.48,-.63) and (2.07,-.98) .. (1.66,-.73)
    .. controls (1.32,-.52) and (1.16,-.11) .. (.83,.30)
    .. controls (.72,.45) and (.88,.61) .. (1.00,.51)
    .. controls (1.35,.24) and (1.49,-.23) .. (1.82,-.49)
    .. controls (2.10,-.67) and (2.45,-.36) .. (2.69,-.16)
    .. controls (2.98,.10) and (3.20,.23) .. (3.16,.45)
    .. controls (3.13,.72) and (2.40,.84) .. (2.09,1.23)
    .. controls (1.83,1.52) and (1.54,1.66) .. (1.24,1.88)
    .. controls (.89,2.12) and (.60,2.10) .. (.43,2.49)
    .. controls (.39,2.57) and (.38,2.65) .. (.42,2.71)
    -- cycle
  }

  \begin{scope}
    \clip \OmegaPath;
    \fill[black!3,even odd rule]
      (O) circle (\rlarge) (O) circle (\rsmall);
    \path[fill=anncurveone!9,draw=anncurveone!55,line width=.4pt]
      \WideOne;
    \path[fill=anncurvetwo!9,draw=anncurvetwo!55,line width=.4pt]
      \WideTwo;
    \path[fill=anncurveone!22,draw=anncurveone!70,line width=.4pt,
      dash pattern=on 2.5pt off 2pt] \NarrowOne;
    \path[fill=anncurvetwo!22,draw=anncurvetwo!70,line width=.4pt,
      dash pattern=on 2.5pt off 2pt] \NarrowTwo;
  \end{scope}
  \path[fill=black!23,draw=black!75,line width=.6pt] \KPath;
  \fill[pattern=north east lines,pattern color=black!30]
    (O) circle (\rsmall);
  \draw[black!65,line width=.45pt] (O) circle (\rsmall);
  \draw[ann scale] (O) circle (\rlarge);
  \draw[ann boundary] \OmegaPath;

  \draw[ann explored] \OuterSlit;
  \draw[ann explored] \InnerSlit;

  \draw[ann first]
    (ut)
    .. controls (-2.20,.43) and (-2.42,.55) .. (-2.42,.15)
    .. controls (-2.60,-.10) and (-2.30,-.43) .. (-2.40,-.67)
    .. controls (-2.48,-1.00) and (-2.00,-1.70) .. (-1.63,-1.62)
    .. controls (-1.38,-1.79) and (-1.22,-1.50) .. (-1.03,-1.51)
    .. controls (-.76,-1.66) and (-.67,-1.48) .. (xt);
  \draw[ann second]
    (v)
    .. controls (.68,2.27) and (.80,2.22) .. (1.05,2.10)
    .. controls (1.34,2.01) and (1.36,1.84) .. (1.63,1.73)
    .. controls (1.98,1.66) and (2.08,1.34) .. (2.32,1.15)
    .. controls (2.58,.90) and (3.19,.90) .. (3.23,.51)
    .. controls (3.29,.23) and (2.98,-.02) .. (2.74,-.26)
    .. controls (2.46,-.62) and (2.02,-.77) .. (1.73,-.60)
    .. controls (1.46,-.48) and (1.47,-.19) .. (1.24,-.08)
    .. controls (1.04,.00) and (1.10,.29) .. (y);

  \foreach \p in {u,v,x,y,ut,xt} \fill (\p) circle (1.4pt);
  \node[ann label,above left=2pt] at (u) {$u$};
  \node[ann label,above right=2pt] at (v) {$v$};
  \node[ann label,above right=2pt] at (x) {$x$};
  \draw[ann leader] (y) -- (1.17,.75);
  \node[ann label,right=1pt] at (1.17,.75) {$y$};
  \draw[ann leader] (ut) -- (-1.40,.83);
  \node[ann label,right=1pt] at (-1.40,.83) {$u'$};
  \draw[ann leader] (xt) -- (-.08,-1.27);
  \node[ann label,right=1pt] at (-.08,-1.27) {$x'$};
  \fill (O) circle (.9pt);
  \node[ann label,fill=black!23,inner sep=.2pt] at (-.17,.08) {$0$};
  \node[ann label] at (.42,.36) {$K$};

  \node[ann label,text=anncurveone] at (-.55,2.05) {$J$};
  \node[ann label,text=anncurveone] at (-.36,1.24) {$J'$};
  \node[ann label,text=anncurveone] at (-1.70,-.62) {$\gamma_1$};
  \node[ann label,text=anncurvetwo] at (1.48,1.23) {$\gamma_2$};

  \draw[ann leader] (-1.40,-1.74) -- (-1.30,-2.20);
  \node[below,ann label,text=anncurveone]
    at (-1.30,-2.20) {$f^{-1}(V_1)$};
  \draw[ann leader] (2.22,-.70) -- (1.90,-1.40);
  \node[below,ann label,text=anncurvetwo]
    at (1.90,-1.40) {$f^{-1}(V_2)$};
  \node[ann label] at (.60,-2.40) {$V\setminus F$};

  \draw[ann leader] (-40:\rsmall) -- (.33,-.67);
  \node[right,ann label] at (.33,-.67) {$\overline{B_\rho}$};
  \draw[ann leader] (-60:\rlarge) -- (2.00,-3.32);
  \node[right,ann label] at (2.00,-3.32) {$\partial B_T$};
  \draw[ann leader] (3.58,1.06) -- (3.82,1.57);
  \node[above,ann label] at (3.82,1.57) {$\partial\Omega$};
\end{tikzpicture}
\end{minipage}
\end{minipage}
\endgroup

\caption{\textit{Left.} The event $\mathcal A_1 \cap \mathcal A_2$ in Lemma~\ref{s:lem:corridors}, with $U_i$ and $V_i$ shown in light and dark shading. \textit{Right.} In the proof of Theorem~\ref{s:thm:annular}, first explore $J$ from $u$ to $u'$, then $J'$ from $x$ to $x'$. The remaining curves follow the corresponding corridors in $V \setminus F$, where $V=\Omega \setminus J$ and $F=K \cup J'$, and stay in $B_T \setminus \overline{B_\rho}$.}
\label{fig:annular-corridors}
\end{figure}

\begin{lemma}\label{s:lem:corridors}
Fix $0<\kappa\le4$, a compact interval $[m_-,m_+]$ with $m_- \ge m_0$ as in~\eqref{s:eq:JL}, and $\delta>0$. There exist $\mathtt p \in (0,1)$ and $\mathtt c>0$, depending only on $\kappa,m_-,m_+$, and $\delta$, such that the following holds. Let $m \in [m_-,m_+]$, and let $u,v \in \partial \mathbb D$ and $x,y \in e^{-m}\partial \mathbb D$ satisfy $|\arg(u/v)| \ge \delta$ and $|\arg(x/y)| \ge \delta$, where $\arg$ denotes the principal argument. Then

\begin{enumerate}[label=(\alph*)]
    \item There exist disjoint simply connected domains $U_1,U_2 \subset \mathbb A_m$, simply connected subdomains $V_i \subset U_i$, and simple curves $\sigma_i:[0,1] \to \overline{\mathbb A_m}$ joining $u$ to $x$ and $v$ to $y$, respectively. Each $\sigma_i$ is of the form in Lemma~\ref{s:lem:annular-spiral}, satisfies $\sigma_i((0,1)) \subset V_i$, and has neighborhoods of both endpoints in which $U_i$ and $V_i$ agree with $\mathbb A_m$.
    \item Let $(\gamma_1,\gamma_2)$ have joint law $Q=\PP_{U_1}^{x,u} \otimes \PP_{U_2}^{y,v}$. For $i=1,2$, let $\mathcal A_i$ be the event that $\gamma_i$ lies in $V_i$ except at its endpoints, and write $\mathcal A=\mathcal A_1 \cap \mathcal A_2$; see Figure~\ref{fig:annular-corridors} (left). Then
    \begin{equation}\label{s:eq:corridor}
        Q(\mathcal A_i) \ge \mathtt p, \qquad i=1,2.
    \end{equation}
    Moreover, for every measurable event $A \subseteq \mathcal A$,
    \begin{equation}\label{s:eq:compare-annulus-chordal}
        \PP_{\mathbb A_m}(x,y;u,v)(A) \ge \mathtt c \, Q(A).
    \end{equation}
\end{enumerate}
\end{lemma}

\begin{proof}
Choose arguments $\theta_1,\theta_2,\phi_1,\phi_2$ of $u,v,x,y$, respectively, such that $\theta_1, \phi_1 \in [-\pi,\pi]$, and $\theta_2-\theta_1,\phi_2-\phi_1 \in [\delta,2\pi-\delta]$. Then $|\phi_i-\theta_i| \le 4\pi$ for $i=1,2$.

For part (a), set $\alpha_i(t)=(1-t)\theta_i+t\phi_i$ and $\sigma_i(t)=e^{-mt} \, e^{i\alpha_i(t)}$, and define
\[
    T_i(h)=\{e^{-mt} \, e^{i(\alpha_i(t)+s)}: 0<t<1, \ |s|<h \},\qquad U_i=T_i(\delta/4),\quad V_i=T_i(\delta/8).
\]
Since $\alpha_2(t)-\alpha_1(t) \in [\delta,2\pi-\delta]$, the domains $U_1,U_2$ are disjoint, and the remaining conditions in (a) follow directly from the construction. As $m$ and the arguments vary over their compact parameter set, the pairs of Jordan domains $V_i \subset U_i$ form a compact family, with analytic boundary near $x,u$ (or $y,v$). In particular, there exists $d_0>0$, depending only on $m_-,m_+$ and $\delta$, such that $\dist(\overline{V_i}, \partial U_i \setminus \partial \mathbb A_m) \ge d_0$.

For part (b), by boundary perturbation~\cite[Equation (48)]{Law11MC}, we have
\[
    Q(\mathcal A_1)=\PP(\gamma_1 \subset V_1)=\frac{\mathcal H_{V_1}(x,u)^{\mathsf b}}{\mathcal H_{U_1}(x,u)^{\mathsf b}} \, \EE_{V_1}^{x,u} \bigl[e^{-\mathbf c \,\mathsf m(\gamma_1,U_1 \setminus V_1;U_1)/2} \bigr].
\]
To bound the expectation uniformly, choose conformal maps $f:\mathbb D \to V_1$ with $f(-1)=x$ and $f(1)=u$ that vary continuously with the parameters in the uniform topology on $\overline{\mathbb D}$. Couple the curves under $\PP_{V_1}^{x,u}$ as images of a single chordal SLE$_\kappa$ curve $\hat\gamma$ in $\mathbb D$ from $-1$ to $1$. Since $\kappa \le 4$, the trace of $\hat\gamma$ meets $\partial \mathbb D$ only at its endpoints, while the preimage of $\partial V_1 \setminus \partial \mathbb A_m$ stays uniformly away from those endpoints. By continuity and compactness, the distance between each image curve and $\partial V_1 \setminus \partial\mathbb A_m$ has an almost surely positive lower bound that is uniform over the family. Every loop counted by $\mathsf m(\gamma_1,U_1 \setminus V_1;U_1)$ must cross that boundary. Since $U_1 \subset \mathbb D$, this loop mass is bounded uniformly by the almostly sure finite random variable $\mathsf T(\hat\gamma)$, defined as the loop measure in $\mathbb D$ of loops with diameter at least that random lower bound above. Thus the expectation is at least $\EE[e^{-\max(\mathbf c,0)\mathsf T(\hat\gamma)/2}]>0$. The ratio of boundary Poisson kernels is positive and continuous on the compact family, hence uniformly bounded below. This proves~\eqref{s:eq:corridor} for $i=1$; the case $i=2$ is identical.

Finally, write $\Lambda_i=\mathsf m(\gamma_i,\mathbb A_m \setminus U_i;\mathbb A_m)$ and $\Lambda_{12}=\mathsf m(\gamma_1,\gamma_2;\mathbb A_m)$. By boundary perturbation~\cite[Equation (48)]{Law11MC} and the definition of annulus SLE~\eqref{s:eq:def-annulus-sle}, for every measurable $A \subseteq \mathcal A$,
\[
    \PP_{\mathbb A_m}(x,y;u,v)(A)=\frac{\mathcal H_{U_1}(x,u)^{\mathsf b} \, \mathcal H_{U_2}(y,v)^{\mathsf b}}{Z_{\mathbb A_m}(x,y;u,v)} \int_A e^{\mathbf c \, (\Lambda_{12}-\Lambda_1-\Lambda_2)/2} \, dQ.
\]
On the event $\mathcal A$, every loop counted by $L_i$ meets $\overline{V_i}$ and crosses $\partial U_i \setminus \partial \mathbb A_m$, so its diameter is at least $d_0$. The loop measure in $\mathbb D$ of such loops is finite, giving a uniform upper bound for $L_i$. Moreover, disjointness of $U_1,U_2$ gives $0 \le \Lambda_{12} \le \min(\Lambda_1,\Lambda_2)$. Hence the integrand has a uniform positive lower bound on $\mathcal A$. The ratio of the partition functions also has a uniform positive lower bound, by the same compactness argument for the boundary Poisson kernels and the uniform upper bound on $Z_{\mathbb A_m}(x,y;u,v)$ from~\eqref{s:eq:JL} with $m_-\ge m_0$. This completes the proof of~\eqref{s:eq:compare-annulus-chordal}.
\end{proof}

We can now finish the proofs of Theorem~\ref{s:thm:annular} and Corollary~\ref{s:cor:annular}.

\begin{proof}[Proof of Theorem~\ref{s:thm:annular}]
By scaling, we may assume $R=1$. The construction is illustrated in Figure~\ref{fig:annular-corridors} (right). Let $t_*$ be as in Lemma~\ref{s:lem:angle} and set $q_*=e^{-t_*}/4$. Throughtout the proof, we may assume that $L_1 \ge q_*^{-2} \max\{1/\varepsilon_1,1/\varepsilon_2,e^{m_0}\}$, where $\varepsilon_1,\varepsilon_2$ are as in Lemmas~\ref{s:lem:ann-derivative} and~\ref{s:lem:W}, respectively, and $m_0$ is as in~\eqref{s:eq:JL}.

\textbf{Step 1.\ Exploration from outer boundary.} We first explore $\eta_1$ from $u$, parametrized by radial capacity time in $\Omega$ as seen from $0$. In other words, if we write $\Omega_t=\Omega \setminus \eta_1([0,t])$, then $\CR(0;\Omega_t)=e^{-t} \CR(0;\Omega)$. We explore $\eta_1$ for radial time $t_*$, let $J=\eta_1([0,t_*])$ be the explored segment with current tip $u'=\eta_1(t_*)$, and write $V=\Omega \setminus J$. By Lemma~\ref{s:lem:koebe}(i),
\[
    \dist(0,\partial V) \ge \tfrac{1}{4} \CR(0;V)=\tfrac{1}{4} e^{-t_*} \CR(0;\Omega) \ge q_* L_1.
\]
Thus $J \cap B_{q_* L_1}=\emptyset$ and $V \supset B_{q_* L_1}$. In particular, since $q_* L_1>1$ and $K \subset \overline{B_1}$, this exploration does not hit $K$.

For every $0 \le t \le t_*$, we have $\Omega_t \supset V$. Since $K \subseteq \overline{B_1}$ and $\varepsilon_2 q_* L_1>1$, Lemma~\ref{s:lem:W} applies throughout this exploration. The same calculation as in~\eqref{s:eq:outer-rn-derivative}, together with Lemma~\ref{s:lem:W}, shows that the law of $J$ under $\PP_{\Omega \setminus K}(x,y;u,v)$ has Radon--Nikodym derivative between $C_{\rm W}^{-2}$ and $C_{\rm W}^2$ with respect to its law under $\PP_\Omega^{u,v;0}$.

By Lemma~\ref{s:lem:angle}, with $\PP_\Omega^{u,v;0}$-probability at least $1/3$, the images of $u'$ and $v$ under a conformal map $V \to \mathbb D$ sending $0$ to $0$ have half-angle in $[\pi/6,5\pi/6]$. We call such a pair \emph{well-separated}. By Proposition~\ref{s:prop:fl} with $R=L_1$, we may choose $k \ge 8$, depending only on $\kappa$, such that $\PP_\Omega^{u,v;0}(J \not \subset B_{kL_1}) \le 1/6$. Therefore,
\begin{equation}\label{s:eq:exploration-step-1}
\begin{aligned}
    &\text{with } \PP_{\Omega \setminus K}(x,y;u,v) \text{-probability at least } C_{\rm W}^{-2}/6, \\
    &\quad u' \text{ and } v \text{ are well-separated on } \partial V, \text{ and } J \subset B_{kL_1}.
\end{aligned}
\end{equation}
Conditional on $J$, the remaining curves have law $\PP_{V \setminus K}(x,y;u',v)$.

\textbf{Step 2.\ Exploration from inner boundary.} We next explore $\eta_1$ from $x$. Let $\iota(z)=1/z$, $\widetilde \Omega=\iota(\widehat{\mathbb C} \setminus K)$, and $\widetilde K=\iota(\widehat{\mathbb C} \setminus V)$. Then $\widetilde \Omega \supset \mathbb D$, $\widetilde K \subseteq \overline{B_{1/(q_* L_1)}}$, and $\iota(x),\iota(y) \in \partial \widetilde \Omega \cap \partial \mathbb D$.

Explore $\iota(\eta_1)$ from $\iota(x)$ for radial capacity time $t_*$ in $\widetilde \Omega$. Let $J'$ and $x'$ denote the corresponding segment and its tip in the original coordinates. The distortion estimate (Lemma~\ref{s:lem:koebe}) as in Step 1 gives $J' \subseteq \overline{B_{1/q_*}}$. Write $F=K \cup J'$, so that $\widehat{\mathbb C} \setminus F$ is simply connected and $F \subseteq \overline{B_{1/q_*}}$.

Our choice of $L_1$ gives $1/(q_* L_1)<\varepsilon_2 q_*$. Thus the argument of Step 1 applies in $\widetilde \Omega \setminus \widetilde K$, and yields
\begin{equation}\label{s:eq:exploration-step-2}
\begin{aligned}
    &\text{with } \PP_{V \setminus K}(x,y;u',v) \text{-probability at least } C_{\rm W}^{-2}/6, \\
    &\quad x' \text{ and } y \text{ are well-separated on } \partial F, \text{ and } J' \cap \overline{B_{1/k}}=\emptyset.
\end{aligned}
\end{equation}
Here separation is measured under a conformal map $\widehat{\mathbb C} \setminus F \to \mathbb D$ sending $\infty$ to $0$. Conditional on $J$ and $J'$, the remaining curves have law $\PP_{V \setminus F}(x',y;u',v)$.

\textbf{Step 3.\ Controlling the remaining annulus.} We work on the events in~\eqref{s:eq:exploration-step-1} and~\eqref{s:eq:exploration-step-2}. Recall that $V \supset B_{q_* L_1}$ and $F \subset \overline{B_{1/q_*}}$. Let $f:V \setminus F \to \mathbb A_m$ be a conformal bijection mapping $\partial V$ onto $\partial \mathbb D$.

Choose conformal maps $g:V \to \mathbb D$ and $h:\widehat{\mathbb C} \setminus F \to \mathbb D$ with $g(0)=h(\infty)=0$. Then $g(F)$ and $h(\widehat{\mathbb C} \setminus V)$ are both contained in $\overline{B_{1/(q_*^2 L_1)}} \subset B_{\varepsilon_1}$. Applying Lemma~\ref{s:lem:ann-derivative} to $f \circ g^{-1}$ and $e^{-m}/(f \circ h^{-1})$, respectively, transfers the separation of two pairs to $\mathbb A_m$, yielding $|\arg(f(u')/f(v))| \ge \delta$ and $|\arg(f(x')/f(y))| \ge \delta$ for some absolute constant $\delta>0$.

Since $B_{q_*L_1} \setminus \overline{B_{1/q_*}}\subset V \setminus F$, monotonicity of annulus modulus gives $m \ge \log(q_*^2L_1) \ge m_0$. Moreover, monotonicity and Lemma~\ref{s:lem:koebe}(i), (iii) give
\[
    1/4 \le \operatorname{lcap}(K) \le \operatorname{lcap}(F) \le 1/q_*, \qquad q_* L_1 \le \CR(0;V)\le 4L_1.
\]
It follows from~\cite[Lemma 2.9]{FL13} that $m=\log(\CR(0;V)/\operatorname{lcap}(F))+O(1)=\log L_1+O(1)$. Thus $m$ lies in a fixed interval $[m_-,m_+]$, depending only on $\kappa$ and $L_1$, with $m_- \ge m_0$.

Apply Lemma~\ref{s:lem:corridors} in $\mathbb A_m$, with boundary points $f(u'),f(v),f(x'),f(y)$ to obtain curves $\sigma_i$ and domains $V_i \subset U_i$. On the events in~\eqref{s:eq:exploration-step-1} and~\eqref{s:eq:exploration-step-2}, the hypotheses of Lemma~\ref{s:lem:annular-spiral} are satisfied with $r=q_*L_1$, $R=kL_1$, and $R'=1/k$. This implies $f^{-1}(\sigma_i) \subset B_{C'} \setminus \overline{B_{c'}}$, where $C'=CkL_1$ and $c'=1/(Ck)$ with $C>1$ being the absolute constant in that lemma.

\textbf{Step 4.\ Building the corridors.} Let $(\gamma_1,\gamma_2)$ have joint law $Q=\PP_{f^{-1}(U_1)}^{x',u'} \otimes \PP_{f^{-1}(U_2)}^{y,v}$. The chordal escape estimate gives
\begin{equation}\label{s:eq:chordal-escape}
    Q(\gamma_i \not \subset B_T)+Q(\gamma_i \cap B_\rho \neq \emptyset)\le C \bigl((C'/T)^{\alpha/2}+(\rho/c')^{\alpha/2}\bigr),
\end{equation}
for $T \ge 8C'$ and $0<\rho<c'/8$, where $C$ depends only on $\kappa$. Indeed, the proof follows that of Proposition~\ref{s:prop:fl}, with~\eqref{s:eq:FL-cross} replaced by the corresponding estimate for chordal SLE$_\kappa$, see~\cite[Proposition 3.2]{FL15}; we therefore omit the details.

Let $\mathtt p, \mathtt c$ be as in Lemma~\ref{s:lem:corridors}. Choose $T \ge 8C'$ sufficiently large and $0<\rho<c'/8$ sufficiently small so that, for each $i$, the right side of~\eqref{s:eq:chordal-escape} is at most $\mathtt p/2$. For $i=1,2$, let $\mathcal A_i$ be the event that $\gamma_i$ lies in $f^{-1}(V_i)$ except at its endpoints, and let $\mathcal K_i=\{\gamma_i \subset B_T \setminus \overline{B_\rho}\}$. Lemma~\ref{s:lem:corridors}(b) and~\eqref{s:eq:chordal-escape} give $Q(\mathcal A_i \cap \mathcal K_i) \ge \mathtt p/2$, which implies $Q(\mathcal A_1 \cap \mathcal K_1 \cap \mathcal A_2 \cap \mathcal K_2) \ge \mathtt p^2/4$ by independence. Applying~\eqref{s:eq:compare-annulus-chordal} and conformal invariance yields
\begin{equation}\label{s:eq:exploration-step-4}
    \text{with } \PP_{V \setminus F}(x',y;u',v) \text{-probability at least } \mathtt c \mathtt p^2/4, \quad (\eta_1 \setminus (J \cup J')) \cup \eta_2 \subset B_T \setminus \overline{B_\rho}.
\end{equation}

Set $L_2=T$ and $\varrho=\rho$. Our choices give $T>\max\{kL_1,1/q_*\}$ and $\rho<\min\{q_*L_1,1/k,1\}$. Hence, on the events in~\eqref{s:eq:exploration-step-1} and~\eqref{s:eq:exploration-step-2}, the explored segments $J \cup J'$ also lie in $B_T \setminus \overline{B_\rho}$. Combining~\eqref{s:eq:exploration-step-1},~\eqref{s:eq:exploration-step-2}, and~\eqref{s:eq:exploration-step-4} proves the claim with $\mathsf p:=(C_{\rm W}^{-2}/6)^2 \mathtt c \mathtt p^2/4$.
\end{proof}

\begin{proof}[Proof of Corollary~\ref{s:cor:annular}]
Explore $\eta_1$ from $u$ until its first hit of $\partial B_{L_1 R}$, and then do the same for $\eta_2$ from $v$. The remaining domain is simply connected and contains $B_{L_1 R}$, with two tips as distinct boundary prime ends on $\partial B_{L_1 R}$. By the domain Markov property and Theorem~\ref{s:thm:annular}, the remaining curves avoid $\overline{B_{\varrho R}}$ with conditional probability at least $\mathsf p$. Since the explored segments also avoid $\overline{B_{\varrho R}}$, taking expectations proves the claim.
\end{proof}

\subsection{Hitting probability estimates}\label{s:sec:compare}

This subsection is dedicated to proving two hitting probability estimates used in the proof of Proposition~\ref{prop:sle-sep}. We begin with a comparison between different domains.

\begin{proposition}\label{s:prop:compare}
Fix $0<\kappa \le 4$. There exists $\varepsilon_3 \in (0,1)$, depending only on $\kappa$, such that the following holds. Let $a \in \mathbb C$ and $R>0$, and let $\Omega, \Omega' \subsetneq \mathbb C$ be simply connected domains containing $B(a,R)$. Let $u,v$ and $u',v'$ be distinct boundary prime ends of $\Omega$ and $\Omega'$, respectively. Then, for every compact $A \subset B(a,\varepsilon_3 R)$,
\[
    \frac{\PP^{u,v}_\Omega(\gamma\cap A\neq\emptyset)}{G_\Omega(a;u,v)}\asymp\frac{\PP^{u',v'}_{\Omega'}(\gamma\cap A\neq\emptyset)}{G_{\Omega'}(a;u',v')},
\]
where the implicit constant depends only on $\kappa$.
\end{proposition}

\begin{proof}
Let $\varepsilon_2$ be as in Theorem~\ref{s:thm:local}. Fix $L_1>1/\varepsilon_2$ sufficiently large for Corollary~\ref{s:cor:annular}, and let $\varrho,\mathsf p$ be the corresponding constants. Choose $0<\varepsilon_3<\varrho/(16L_1)$, and set $r=R/(2L_1)$.

Recall that $M(A)=\mu_\gamma(A)$ and that, for a curve $\gamma$ through $z$, $K_r$ is the union of its two segments traced from $z$ until their first exits from $B(z,r)$. We write $M_{K_r}(A)=\mu_\gamma(A \cap K_r)$ for the contribution of these segments to $M(A)$, which depends only on $K_r$. Throughout the proof, this notation refers to the curve $\gamma$ sampled under the indicated law.

For an open set $A \subset B(a,\varepsilon_3 R)$, define
\[
    \mathcal F_r(A)=\int_A \EE_{\mathbb Q^z} \bigl[M_{K_r}(A)^{-1} \bigr] \, d^2z,
\]
We first show that
\begin{equation}\label{s:eq:compare}
    \PP^{u,v}_\Omega(\gamma \cap A \neq \emptyset)\asymp G_\Omega(a;u,v)\,\mathcal F_r(A),
\end{equation}
with implicit constants depending only on $\kappa$.

Write $d_a=\dist(a,\partial \Omega) \ge R$. For every $z \in A$, we have $|z-a|<\varepsilon_3 R<d_a/4$ and $L_1 r=R/2 \le d_a/2$, so $\dist(z,\partial \Omega)>3d_a/4>L_1 r>r/\varepsilon_2$. Moreover, $A \subset B(z,2\varepsilon_3 R) \subset B(z,\varrho r)$.

Fix $z \in A$ and work under $\widehat\PP^{u,v;z}_\Omega$. Write $Y=M_{K_r}(A)$. Since $A$ is open and contains $z$, the full support of the natural measure on every nontrivial curve segment implies $Y>0$ almost surely; also, $M(A) \ge Y$. Theorem~\ref{s:thm:local}(iii) identifies the conditional law of the remaining curves given $K_r$ as annulus SLE. The set $K_r$ is a simple curve in $\overline{B(z,r)}$ with distinct tips on $\partial B(z,r)$, and $\overline{B(z,L_1 r)} \subset \Omega$. Thus, by Corollary~\ref{s:cor:annular} (applied after translating $z$ to $0$),
\[
    \widehat\PP_\Omega^{u,v;z}\bigl( (\gamma \setminus K_r) \cap \overline{B(z,\varrho r)}=\emptyset \mid K_r \bigr) \ge \mathsf p.
\]
On this event, the remaining curves avoid $A$, so $M(A)=Y$. Hence $\mathsf p Y^{-1} \le \widehat\EE_\Omega^{u,v;z}[M(A)^{-1} \mid K_r] \le Y^{-1}$. Integrating over $K_r$ and applying Theorem~\ref{s:thm:local}(i) and (ii), we obtain
\[
    \EE_\Omega^{u,v;z}\bigl[M(A)^{-1}\bigr] \asymp \widehat\EE_\Omega^{u,v;z}\bigl[M(A)^{-1}\bigr] \asymp \widehat\EE_\Omega^{u,v;z}\bigl[M_{K_r}(A)^{-1}\bigr] \asymp \EE_{\mathbb Q^z}\bigl[M_{K_r}(A)^{-1}\bigr].
\]
Here the first comparison uses (i), the second follows from the conditional bounds above, and the third uses (ii), since $M_{K_r}(A)$ depends only on $K_r$.

Since $|z-a|<d_a/4$, Lemma~\ref{s:lem:green-cmp} gives $G_\Omega(z;u,v) \asymp G_\Omega(a;u,v)$. Substituting these two comparisons into~\eqref{s:eq:green-decomposition} proves~\eqref{s:eq:compare}. Applying this estimate in both $\Omega$ and $\Omega'$ gives the asserted comparison for open $A \subset B(a,\varepsilon_3 R)$.

Finally, for a compact $A \subset B(a,\varepsilon_3 R)$, apply the comparison to its open $\epsilon$-neighbourhoods for sufficiently small $\epsilon>0$. Since $A$ is compact and the traces are closed inside their respective domains, the hitting probabilities decrease to those of $A$ as $\epsilon \downarrow 0$, proving the claim.
\end{proof}

We next turn to near-independence of hitting events near the endpoints. We first record the following estimate from~\cite{Dub09} for the two curve segments.

\begin{proposition}\label{s:prop:ends}
Fix $0<\kappa \le 4$ and $0<r<1/4$. Let $\gamma$ be chordal SLE$_\kappa$ in $\mathbb D$ from $-1$ to $1$. Let $\eta_-$ and $\eta_+$ be the segments obtained by tracing $\gamma$ from $-1$ and $1$, respectively, until the first hits of $\partial B(-1,r)$ and $\partial B(1,r)$. There exists $C \ge 1$, depending only on $\kappa$ and $r$, such that for all nonnegative Borel functions $\Upsilon_-,\Upsilon_+$,
\[
    C^{-1}\,\EE[\Upsilon_-(\eta_-)] \, \EE[\Upsilon_+(\eta_+)] \le \EE\bigl[\Upsilon_-(\eta_-) \Upsilon_+(\eta_+)\bigr] \le C\,\EE[\Upsilon_-(\eta_-)] \,\EE[\Upsilon_+(\eta_+)].
\]
\end{proposition}

\begin{proof}
Let $x_\pm$ be the tips of $\eta_\pm$. By the domain Markov property and reversibility~\cite{Zha08}, the conditional law of $\eta_+$ given $\eta_-$ is that of chordal SLE$_\kappa$ in $\mathbb D \setminus \eta_-$ from $1$ to $x_-$, stopped upon first hitting $\partial B(1,r)$.

Write $\Omega_{00}=\mathbb D$, $\Omega_{10}=\mathbb D\setminus \eta_-$, $\Omega_{01}=\mathbb D\setminus \eta_+$ and $\Omega_{11}=\mathbb D\setminus(\eta_-\cup \eta_+)$; these domains are simply connected. Let $P_-$ and $P_+$ denote the laws of $\eta_-$ and $\eta_+$, respectively, and let $P_{-,+}$ denote the joint law of $(\eta_-,\eta_+)$. By~\cite[Proposition 3 and Equation (3.3)]{Dub09}\footnote{For the Brownian loop measure normalized in Section~\ref{s:sec:annular}, the coefficient of the loop mass is $\mathbf c/2$; see~\cite[Equation (1.2)]{FL13}.}, $P_{-,+}$ is absolutely continuous with respect to $P_- \otimes P_+$, with Radon--Nikodym derivative
\[
    \frac{dP_{-,+}}{d(P_- \otimes P_+)}(\eta_-,\eta_+)=\Bigl( \frac{\mathcal H_{\Omega_{11}}(x_-,x_+) \, \mathcal H_{\Omega_{00}}(-1,1)}{\mathcal H_{\Omega_{10}}(x_-,1) \, \mathcal H_{\Omega_{01}}(-1,x_+)} \Bigr)^{\mathsf b} \, e^{\mathbf c \, \mathsf m(\eta_-,\eta_+;\mathbb D)/2}.
\]
Since $\eta_-$ and $\eta_+$ are uniformly separated,~\cite[Lemma 14]{Dub09} shows that this derivative is uniformly bounded between $C^{-1}$ and $C$. Integration against $P_- \otimes P_+$ proves the claim.
\end{proof}

To pass from these segments to the entire curve, we must also account for visits occurring after the first exit from the neighbourhood. The next proposition shows that stopping at this exit reduces hitting probabilities by at most a constant factor.

\begin{proposition}\label{s:prop:stopped}
Fix $0<\kappa \le 4$. Let $u,v \in \partial \mathbb D$ be distinct, let $0<r<1/4$, and set $U=\mathbb D \cap B(u,r)$. Assume that $v \notin \overline U$. Let $\gamma$ be chordal SLE$_\kappa$ in $\mathbb D$ from $u$ to $v$, and let $\tau=\inf\{t>0:|\gamma(t)-u|=r\}$. For every compact $E\subset U$, there exists $c_E>0$, depending only on $\kappa,u,v,r$ and $E$, such that for all compact $A \subset E$,
\begin{equation}\label{s:eq:stopped}
    \PP \bigl(\gamma([0,\tau]) \cap A \neq \emptyset \bigr)\ge c_E \, \PP(\gamma \cap A \neq \emptyset).
\end{equation}
\end{proposition}

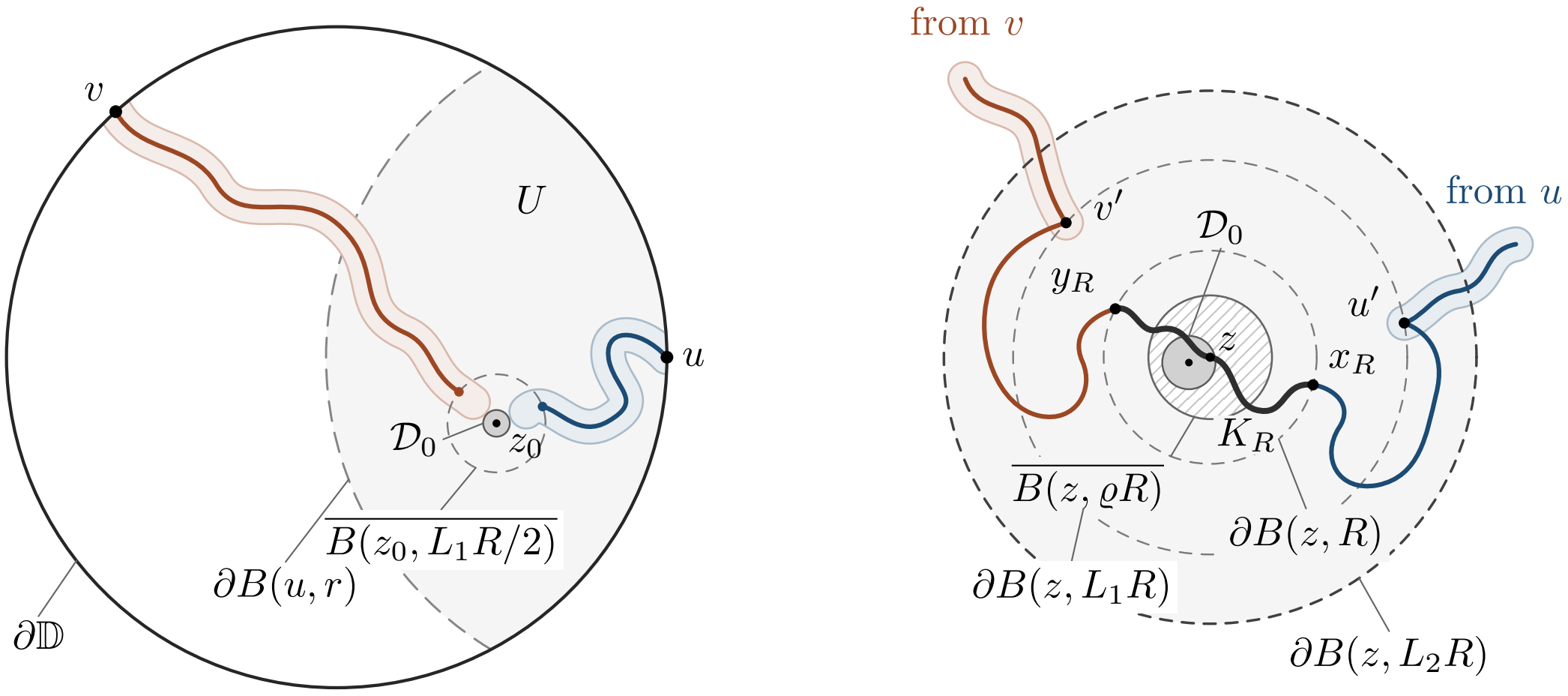
\begin{figure}[htbp]
\centering
\begingroup
\definecolor{anncurveone}{RGB}{28,75,116}
\definecolor{anncurvetwo}{RGB}{156,71,36}

\begin{tikzpicture}[
  x=.94cm,y=.94cm,font=\small,
  line cap=round,line join=round,
  boundary/.style={draw=black!85,line width=.8pt},
  scale circle/.style={
    draw=black!52,line width=.45pt,
    dash pattern=on 3pt off 2.5pt
  },
  point label/.style={inner sep=.6pt},
  leader/.style={draw=black!60,line width=.4pt},
  first curve/.style={draw=anncurveone,line width=1.15pt},
  second curve/.style={draw=anncurvetwo,line width=1.15pt}
]
  \path[use as bounding box] (-3.65,-3.80) rectangle (11.45,3.30);

  \begin{scope}
    \def\diskrad{3.1}
    \def\neighrad{3.2}
    \def\fixedrad{.46}
    \coordinate (o) at (0,0);
    \coordinate (u) at (\diskrad,0);
    \coordinate (v) at (132:\diskrad);
    \coordinate (z0) at (1.50,-.62);
    \coordinate (a0) at ($(z0)+(20:\fixedrad)$);
    \coordinate (b0) at ($(z0)+(140:\fixedrad)$);

    \def\PathU{
      (u)
      .. controls (2.83,.29) and (2.48,.28) .. (2.56,-.05)
      .. controls (2.63,-.31) and (2.88,-.41) .. (2.55,-.60)
      .. controls (2.28,-.76) and (2.10,-.50) .. (a0)
    }
    \def\PathV{
      (v)
      .. controls (-1.85,1.90) and (-1.37,2.02) .. (-1.13,1.62)
      .. controls (-.87,1.19) and (-.37,1.62) .. (.04,1.22)
      .. controls (.45,.83) and (.15,.45) .. (.64,.23)
      .. controls (.91,.11) and (.86,-.14) .. (b0)
    }

    \begin{scope}
      \clip (o) circle (\diskrad);
      \fill[black!4] (u) circle (\neighrad);
      \draw[draw=black!48,line width=.55pt,
            dash pattern=on 5pt off 3pt]
        (u) circle (\neighrad);
      \draw[draw=anncurveone!38,line width=9pt]
        \PathU .. controls (1.86,-.45) and (1.81,-.48) .. (1.78,-.51);
      \draw[draw=anncurveone!10,line width=8pt]
        \PathU .. controls (1.86,-.45) and (1.81,-.48) .. (1.78,-.51);
      \draw[draw=anncurvetwo!38,line width=9pt]
        \PathV .. controls (1.20,-.36) and (1.24,-.39) .. (1.28,-.42);
      \draw[draw=anncurvetwo!10,line width=8pt]
        \PathV .. controls (1.20,-.36) and (1.24,-.39) .. (1.28,-.42);
    \end{scope}

    \filldraw[fill=black!18,draw=black!65,line width=.45pt]
      (z0) circle (.125);
    \draw[scale circle] (z0) circle (\fixedrad);
    \draw[first curve] \PathU;
    \draw[second curve] \PathV;
    \draw[boundary] (o) circle (\diskrad);

    \foreach \p in {u,v}
      \fill (\p) circle (1.6pt);
    \fill[anncurveone] (a0) circle (1.2pt);
    \fill[anncurvetwo] (b0) circle (1.2pt);
    \fill (z0) circle (1.0pt);
    \node[point label,right=3pt] at (u) {$u$};
    \node[point label,above left=2pt] at (v) {$v$};
    \node[point label,below right=2pt] at (z0) {$z_0$};
    \node at (1.83,1.48) {$U$};

    \draw[leader] ($(z0)+(180:.125)$) -- (1.00,-.77);
    \node[left,inner sep=1pt] at (1.00,-.77) {$\mathcal D_0$};
    \draw[leader] ($(z0)+(-115:\fixedrad)$) -- (.98,-1.43);
    \node[below,fill=white,inner sep=1.5pt] at (.98,-1.43)
      {$\overline{B(z_0,L_1R/2)}$};
    \draw[leader] ($(u)+(201:\neighrad)$) -- (-.48,-1.92);
    \node[below,inner sep=1pt] at (-.48,-1.92)
      {$\partial B(u,r)$};
    \draw[leader] (218:\diskrad) -- (-2.80,-2.43);
    \node[below,inner sep=1pt] at (-2.80,-2.43)
      {$\partial\mathbb D$};
  \end{scope}

  \begin{scope}[shift={(8.2,0)}]
    \def\rsmall{.58}
    \def\rK{1.0}
    \def\rinner{1.85}
    \def\router{2.5}
    \coordinate (z) at (0,0);
    \coordinate (zz0) at (-.20,-.05);
    \coordinate (xR) at (-15:\rK);
    \coordinate (yR) at (153:\rK);
    \coordinate (uO) at (10:\rinner);
    \coordinate (vO) at (137:\rinner);

    \fill[black!4,even odd rule]
      (z) circle (\router) (z) circle (\rsmall);
    \def\OuterU{
      (2.87,1.06)
      .. controls (2.54,1.00) and (2.66,.68) .. (2.32,.62)
      .. controls (2.08,.58) and (2.02,.39) .. (uO)
    }
    \def\OuterV{
      (-2.30,2.61)
      .. controls (-2.16,2.23) and (-1.72,2.44) .. (-1.63,2.01)
      .. controls (-1.56,1.72) and (-1.51,1.50) .. (vO)
    }
    \draw[draw=anncurveone!38,line width=9pt] \OuterU;
    \draw[draw=anncurveone!10,line width=8pt] \OuterU;
    \draw[draw=anncurvetwo!38,line width=9pt] \OuterV;
    \draw[draw=anncurvetwo!10,line width=8pt] \OuterV;

    \fill[pattern=north east lines,pattern color=black!22]
      (z) circle (\rsmall);
    \draw[draw=black!60,line width=.5pt] (z) circle (\rsmall);
    \filldraw[fill=black!18,draw=black!65,line width=.45pt]
      (zz0) circle (.25);
    \draw[scale circle] (z) circle (\rK);
    \draw[scale circle] (z) circle (\rinner);
    \draw[scale circle,draw=black!75,line width=.65pt]
      (z) circle (\router);

    \draw[first curve] \OuterU;
    \draw[second curve] \OuterV;
    \draw[first curve]
      (uO)
      .. controls (2.04,.24) and (2.22,.03) .. (2.12,-.35)
      .. controls (2.03,-.73) and (1.97,-1.12) .. (1.57,-1.20)
      .. controls (1.20,-1.27) and (1.03,-.94) .. (1.21,-.66)
      .. controls (1.35,-.45) and (1.16,-.29) .. (xR);
    \draw[second curve]
      (vO)
      .. controls (-1.66,1.17) and (-1.98,.98) .. (-2.08,.61)
      .. controls (-2.22,.11) and (-1.99,-.47) .. (-1.60,-.55)
      .. controls (-1.27,-.62) and (-1.08,-.31) .. (-1.20,-.04)
      .. controls (-1.32,.23) and (-1.09,.40) .. (yR);
    \draw[draw=black!82,line width=1.5pt]
      (xR)
      .. controls (.66,-.22) and (.72,-.58) .. (.42,-.49)
      .. controls (.20,-.42) and (.24,-.04) .. (z)
      .. controls (-.20,.02) and (-.20,.32) .. (-.48,.26)
      .. controls (-.67,.20) and (-.70,.50) .. (yR);

    \foreach \p in {xR,yR,uO,vO}
      \fill (\p) circle (1.4pt);
    \fill (z) circle (1.15pt);
    \fill (zz0) circle (.95pt);
    \node[point label,above right=1pt] at (z) {$z$};
    \node[point label,above right=2pt,xshift=1pt] at (xR) {$x_R$};
    \node[point label,above left=3pt,xshift=-1pt] at (yR) {$y_R$};
    \node[point label,above left=2pt,xshift=-3pt,yshift=-1pt]
      at (uO) {$u'$};
    \node[point label,above right=2pt,xshift=4pt,yshift=-2pt]
      at (vO) {$v'$};
    \node[above,inner sep=1pt,text=anncurveone]
      at (2.76,1.40) {from $u$};
    \node[above,inner sep=1pt,text=anncurvetwo]
      at (-2.28,2.98) {from $v$};
    \node[fill=black!4,inner sep=.7pt] at (.34,-.73) {$K_R$};

    \draw[leader] ($(zz0)+(90:.25)$) -- (.10,1.02);
    \node[above,inner sep=1pt] at (.10,1.02) {$\mathcal D_0$};
    \draw[leader] (-105:\rsmall) -- (-.37,-.93);
    \node[below left,fill=black!4,inner sep=1.5pt] at (-.37,-.93)
      {$\overline{B(z,\varrho R)}$};
    \draw[leader] (-50:\rK) -- (.90,-1.42);
    \node[below,fill=black!4,inner sep=1.5pt] at (.90,-1.42)
      {$\partial B(z,R)$};
    \draw[leader] (-130:\rinner) -- (-1.30,-1.91);
    \node[below,fill=white,inner sep=1.5pt] at (-1.30,-1.91)
      {$\partial B(z,L_1R)$};
    \draw[leader] (-56:\router) -- (1.68,-2.57);
    \node[below,inner sep=1pt] at (1.68,-2.57)
      {$\partial B(z,L_2R)$};
  \end{scope}
\end{tikzpicture}
\endgroup

\caption{Construction of the event in the proof of Proposition~\ref{s:prop:stopped}, schematically and not to scale. \textit{Left.} The segments traced from $u$ and $v$ follow disjoint tubes into $\overline{B(z_0,L_1 R/2)}$, with the tube from $u$ contained in $U$. \textit{Right.} For $z \in \mathcal D_0$, stop the exploration earlier at $\partial B(z,L_1 R)$, with tips $u',v'$. Conditionally on $K_R$ (black), the connecting curves remain in $B(z,L_2 R) \setminus \overline{B(z,\varrho R)}$. Under $\widehat\PP_{\mathbb D}^{u,v;z}$ and given $K_R$, the tube restrictions hold and the connecting annulus SLE stays in the indicated annulus with conditional probability bounded below uniformly in $z \in \mathcal D_0$ and $K_R$. Since $B(z,L_2 R)\subset U$ and $\mathcal D_0 \subset B(z,\varrho R)$, the curve traverses $K_R$ before $\tau$, and its remaining parts avoid $\mathcal D_0$.}
\label{fig:stopped-sle-construction}
\end{figure}

\begin{proof}
We first prove the estimate for $A$ in a small disk, then extend it to $E$ by a finite cover. Let $\varepsilon_2$ be as in Theorem~\ref{s:thm:local}. Fix $L_1>1/\varepsilon_2$ sufficiently large for Theorem~\ref{s:thm:annular}, and let $L_2,\varrho,\mathsf p$ be the corresponding constants.

Fix $z_0 \in U$. The construction below is illustrated in Figure~\ref{fig:stopped-sle-construction}. Choose $R>0$ and a closed disk $\mathcal D_0$ centered at $z_0$ such that $\diam(\mathcal D_0)<\varrho R/4$ and $B(z,L_2 R) \subset U$ for every $z \in \mathcal D_0$. Choose disjoint tubes from $u$ and $v$ into $B(z_0,L_1 R/2)$, with the tube from $u$ contained in $U$.

Under $\PP_{\mathbb D}^{u,v}$, apply the support theorem~\cite[Corollary 1.2]{TY20} first from $u$, and then conditionally from $v$ in the remaining domain, using the domain Markov property and reversibility~\cite{Zha08}. This gives positive probability that both segments stay in their respective tubes until their first entrances into $\overline{B(z_0,L_1 R/2)}$. By~\eqref{s:eq:rn-derivative}, this event also has positive $\PP_{\mathbb D}^{u,v;z_0}$-probability. On this event, the remaining domain contains $B(z_0,L_1 R/2)$, so~\eqref{s:eq:rn-derivative} and Lemma~\ref{s:lem:green-cmp} give a positive lower bound for its $\PP^{u,v;z}_{\mathbb D}$-probability, uniformly over $z \in \mathcal D_0$. Since $\overline{B(z_0,L_1 R/2)} \subset B(z,L_1 R)$, the same lower bound holds for tube restrictions when both segments are stopped earlier, at their first entrances into $\overline{B(z,L_1 R)}$.

We next construct an event of positive probability on which all visits to $\mathcal D_0$ occur before $\tau$. Fix $z \in \mathcal D_0$ and condition on $K_R$ under $\widehat\PP_{\mathbb D}^{u,v;z}$. By Theorem~\ref{s:thm:local}(iii) and (iv), the segments traced from $u$ and $v$ until their first entrances into $\overline{B(z,L_1 R)}$ satisfy the same tube restrictions with uniformly positive conditional probability. The remaining domain contains $B(z,L_1 R)$. By the domain Markov property and Theorem~\ref{s:thm:annular}, the two curves connecting these tips to $K_R$ remain in $B(z,L_2 R) \setminus \overline{B(z,\varrho R)}$ with conditional probability at least $\mathsf p$. Since the tube from $u$ and $B(z,L_2 R)$ lie in $U$, and $\mathcal D_0 \subset B(z,\varrho R)$, we obtain
\[
    \widehat\PP_{\mathbb D}^{u,v;z} \bigl( K_R \subset \gamma([0,\tau]), \ (\gamma \setminus K_R) \cap \mathcal D_0=\emptyset \mid K_R \bigr) \ge \mathsf p',
\]
where $\mathsf p'>0$ is independent of $z \in \mathcal D_0$ and $K_R$.

For an open set $A$ with $\overline A \subset \mathcal D_0$ and $z \in A$, use $M(A)$ and $M_{K_R}(A)$ as in Proposition~\ref{s:prop:compare}, with $K_R$ formed from the curve sampled under the indicated law. Recall that $M_\tau(A)=\mu_{\gamma([0,\tau))}(A)$ and that $T_z$ is the time at which $\gamma$ visits $z$. On the event in the preceding paragraph, $T_z<\tau$ and $M_\tau(A)=M(A)=M_{K_R}(A)$. Using this conditional bound and $M(A) \ge M_{K_R}(A)$, we apply Theorem~\ref{s:thm:local}(i) and (ii), as in the proof of Proposition~\ref{s:prop:compare}, to obtain
\[
    \EE^{u,v;z}_{\mathbb D} \bigl[M(A)^{-1}\bigr] \le C \, \EE_{\mathbb Q^z} \bigl[M_{K_R}(A)^{-1}\bigr], \qquad \EE^{u,v;z}_{\mathbb D} \bigl[\1_{\{T_z<\tau\}} M_\tau(A)^{-1}\bigr] \ge c \, \EE_{\mathbb Q^z} \bigl[M_{K_R}(A)^{-1}\bigr],
\]
with constants independent of $A$ and $z$. Integrating against $G_{\mathbb D}(z;u,v) \, d^2z$ over $A$ and applying~\eqref{s:eq:green-decomposition} and~\eqref{s:eq:green-decomposition-stop} proves~\eqref{s:eq:stopped} for these open sets. The same approximation argument as in Proposition~\ref{s:prop:compare} extends the estimate to compact $A \subset \operatorname{int} \mathcal D_0$.

Finally, cover $E$ by the interiors of finitely many closed disks $\mathcal D_1,\dots,\mathcal D_N$, each contained in the interior of a disk chosen as above. Applying the preceding result to each $A \cap \mathcal D_j$, and taking $C$ to be the largest of the corresponding constants, gives
\begin{align*}
    \PP(\gamma \cap A \neq \emptyset) &\le \sum_{j=1}^N \PP(\gamma \cap (A \cap \mathcal D_j) \neq \emptyset) \le C \sum_{j=1}^N \PP(\gamma([0,\tau]) \cap (A \cap \mathcal D_j) \neq \emptyset) \\
    &\le CN \, \PP(\gamma([0,\tau]) \cap A \neq \emptyset). \qedhere
\end{align*}
\end{proof}

Combining the preceding two propositions gives the desired lower bound for joint hitting probabilities near the endpoints.

\begin{corollary}\label{s:cor:product}
Fix $0<\kappa \le 4$ and $0<r<1/4$, and let $E_\pm \subset \mathbb D \cap B(\pm 1,r)$ be compact. Let $\gamma$ be chordal SLE$_\kappa$ in $\mathbb D$ from $-1$ to $1$. There exists $c>0$, depending only on $\kappa,r,E_-,E_+$, such that for all compact $A\subset E_-$ and $B\subset E_+$,
\[
    \PP(\gamma \cap A \neq \emptyset,\ \gamma \cap B \neq \emptyset) \ge c \, \PP(\gamma \cap A \neq \emptyset) \, \PP(\gamma \cap B \neq \emptyset).
\]
\end{corollary}

\begin{proof}
Let $\eta_\pm$ be as in Proposition~\ref{s:prop:ends}. Applying Proposition~\ref{s:prop:stopped} and reversibility~\cite{Zha08}, we have $\PP(\eta_- \cap A \neq \emptyset) \ge c_{E_-} \PP(\gamma \cap A \neq \emptyset)$ and $\PP(\eta_+ \cap B \neq \emptyset) \ge c_{E_+} \PP(\gamma \cap B \neq \emptyset)$. Since $\eta_\pm \subset \gamma$, Proposition~\ref{s:prop:ends} gives
\begin{align*}
    \PP(\gamma \cap A \neq \emptyset,\ \gamma \cap B \neq \emptyset) & \ge \PP(\eta_- \cap A \neq \emptyset,\ \eta_+ \cap B \neq \emptyset) \\
    &\ge C^{-1} c_{E_-} c_{E_+} \, \PP(\gamma \cap A \neq \emptyset) \, \PP(\gamma \cap B \neq \emptyset). \qedhere
\end{align*}
\end{proof}

\subsection{Joint hitting lower bound}\label{s:sec:joint}

In this subsection, we prove estimate~\eqref{eq:J} and thereby complete the proof of Theorem~\ref{thm:applications}(c). Throughout this subsection, write $\PP=\PP_{\mathbb D}^{-1,1}$. We first prove a joint hitting lower bound under an additional separation condition (Proposition~\ref{prop:sle-sep}), and then remove this condition by an iterative argument for general random closed sets (Lemma~\ref{lem:concentration}).

For the separated estimate, Lemma~\ref{s:lem:sep-event} constructs an event of probability at least $c \, |a-b|^s$ on which the explorations from $-1$ and $1$ approach $a$ and $b$, respectively, along prescribed tubes. On this event, Lemma~\ref{s:lem:conf} provides a conformal map of the remaining domain onto $\mathbb D$ that sends the tips to $-1$ and $1$ and maps $A$ and $B$ into fixed compact subsets near these points, so that Corollary~\ref{s:cor:product} applies.

The next lemma specifies the required tube conditions. Write $a_\pm=\pm 1/2$.

\begin{lemma}\label{s:lem:conf}
There exist absolute constants $\rho \in (1/2,1)$, $L_3>10$, $\delta_2,r_1>0$, and closed disks $E_\pm \subset \mathbb D \cap B(\pm 1,1/8)$ with the following property.

Let $V \subsetneq \mathbb C$ be a simply connected domain containing $\overline{B(0,L_3)}$. Let $\eta^-$ and $\eta^+$ be disjoint simple curves from $\partial V$ to $u,v \in \partial B(0,\rho)$, respectively, lying in $V \setminus \overline{B(0,\rho)}$ except at their endpoints. Assume that every point of $\eta^- \cap \overline{B(0,L_3)}$ is within distance $\delta_2$ of $[-L_3,-\rho]$, and every point of $\eta^+ \cap \overline{B(0,L_3)}$ is within distance $\delta_2$ of $[\rho,L_3]$.

Let $U=V \setminus(\eta^- \cup \eta^+)$. Then there is a conformal map $f_U:U \to \mathbb D$ with $f_U(u)=-1$ and $f_U(v)=1$ such that
\begin{enumerate}[label=(\roman*)]
    \item $f_U(B(a_\pm,r_1)) \subset E_\pm$;
    \item $|f_U'(a_\pm)|$ is bounded above and away from zero, uniformly in $V$, $\eta^-$, and $\eta^+$.
\end{enumerate}
\end{lemma}

\begin{proof}
For $\rho>1/2$, write $U_*=\mathbb C \setminus((-\infty,-\rho] \cup [\rho,\infty))$. By symmetry, there is a conformal map $f_*:U_* \to \mathbb D$ taking $0,-\rho,\rho$ to $0,-1,1$, respectively, with inverse map $f_*^{-1}(w)=2\rho w/(1+w^2)$. Choose $\rho \in (1/2,1)$ sufficiently close to $1/2$ that $f_*(a_\pm) \in \mathbb D \cap B(\pm 1,1/8)$, and choose closed disks $E_\pm$ in these two sets with $f_*(a_\pm) \in \operatorname{int} E_\pm$. By continuity of $f_*$, we may choose $0<r_1<\rho-1/2$ such that $f_*(\overline{B(a_\pm,r_1)}) \subset \operatorname{int} E_\pm$.

Suppose that no choice of $L_3$ and $\delta_2$ guarantees the existence of a map satisfying part (i). Then, for each integer $n>10$, there are $V_n,\eta_n^-,\eta_n^+$ satisfying the hypotheses with $L_3=n$ and $\delta_2=1/n$ such that, writing $u_n,v_n$ for the tips and $U_n=V_n \setminus (\eta_n^- \cup \eta_n^+)$, no conformal map $U_n \to \mathbb D$ taking $u_n,v_n$ to $-1,1$, respectively, satisfies part (i).

Every compact subset of $U_*$ has positive distance from the two removed rays and hence lies in $U_n$ for sufficiently large $n$. Conversely, every point of either ray is approached by one of the curves $\eta_n^\pm$. Hence, $U_n$ converges to $U_*$ in the Carath\'eodory sense. By~\cite[Proposition 3.58]{Law05}, the conformal maps $f_n:U_n \to \mathbb D$ with $f_n(0)=0$ and $f_n'(0)>0$ converge locally uniformly on $U_*$ to $f_*$.

We next show that $f_n(u_n) \to -1$. For $0<t<1/4$, let $I_{n,t}=[(1-t)u_n,u_n]$, and write $w_{n,t}=f_n((1-t)u_n)$ and $\xi_{n,t}=w_{n,t}/|w_{n,t}|$. Since $\eta_n^-$ joins $u_n$ to $\partial B(u_n,\rho/2)$, by the Beurling estimate, the probability that Brownian motion started from $0$ hits $I_{n,t}$ before leaving $U_n$ is at most $C\sqrt t$, for an absolute constant $C$. By conformal invariance, the same bound holds for the probability of hitting $f_n(I_{n,t})$ before leaving $\mathbb D$. Another application of the Beurling estimates shows that the probability of hitting $[w_{n,t},\xi_{n,t}]$ before leaving $\mathbb D$ is at most $C\sqrt{1-|w_{n,t}|}$.

If $f_n(u_n) \neq \xi_{n,t}$, then $f_n(I_{n,t}) \cup [w_{n,t},\xi_{n,t}]$ contains a crosscut of $\mathbb D$ joining these two boundary points. This crosscut separates $0$ from one of the two boundary arcs between its endpoints, so its hitting probability before leaving $\mathbb D$ is at least $1/(2\pi)$ times the length of the shorter arc. Combining this with the preceding estimates gives $|f_n(u_n)-\xi_{n,t}| \le C(\sqrt t+\sqrt{1-|w_{n,t}|})$. Since $u_n \to -\rho$ and $w_{n,t} \to f_*(-(1-t)\rho) \in (-1,0)$ for each fixed $t$, letting first $n \to \infty$ and then $t \downarrow 0$ proves $f_n(u_n) \to -1$. The same argument gives $f_n(v_n) \to 1$.

Therefore, we may postcompose $f_n$ with automorphisms of $\mathbb D$ tending to the identity so that the resulting maps $\tilde f_n:U_n \to \mathbb D$ send $u_n,v_n$ to $-1,1$, respectively, and still converge locally uniformly on $U_*$ to $f_*$. Since $f_*(\overline{B(a_\pm,r_1)})$ is a compact subset of $\operatorname{int} E_\pm$, part (i) holds for $\tilde f_n$ for all sufficiently large $n$, contradicting the choice of $U_n$.

Finally, $B(0,\rho) \subset U$ and $u,v \in \partial U$ imply $\rho-1/2 \le \dist(a_\pm,\partial U) \le \rho+1/2$. Since $|f_U'(a_\pm)|=(1-|f_U(a_\pm)|^2)/\CR(a_\pm;U)$, combining part (i) with Lemma~\ref{s:lem:koebe}(i) yields part (ii), completing the proof.
\end{proof}

Recall the open set $D'$ fixed before Lemma~\ref{lem:sle-points}, with $\overline D \subset D'$ and $\overline{D'} \subset \mathbb D$. Fix $\rho,L_3,\delta_2$ as in Lemma~\ref{s:lem:conf}, and let $\mathcal T^-$ and $\mathcal T^+$ be the closed $\delta_2$-neighborhoods of $[-L_3,-\rho]$ and $[\rho,L_3]$, respectively. For distinct $a,b \in D'$, write $o=(a+b)/2$, and assume that $\overline{B(o,L_3|a-b|)} \subset \mathbb D$. Set $\mathcal T_{a,b}^\pm=o+(b-a)\mathcal T^\pm$. The similarity $z \mapsto o+(b-a)z$ maps $a_-,a_+$ to $a,b$, respectively, and maps $\mathcal T^\pm$ to $\mathcal T_{a,b}^\pm$.

\begin{figure}[htbp]
\centering
\begingroup
\definecolor{anncurveone}{RGB}{28,75,116}
\definecolor{anncurvetwo}{RGB}{156,71,36}

\begin{tikzpicture}[
  x=.91cm,y=.91cm,font=\small,
  line cap=round,line join=round,
  boundary/.style={draw=black!85,line width=.8pt},
  scale circle/.style={draw=black!52,line width=.45pt,
    dash pattern=on 3pt off 2.5pt},
  leader/.style={draw=black!60,line width=.4pt},
  point label/.style={inner sep=.6pt},
  first curve/.style={draw=anncurveone,line width=1.2pt},
  second curve/.style={draw=anncurvetwo,line width=1.2pt},
  local curve/.style={draw=black!85,line width=1.25pt}
]
  \path[use as bounding box] (-3.70,-3.55) rectangle (12.00,3.50);

  \def\LocalPoints{
    \coordinate (o) at (0,0);
    \coordinate (u) at (170:1.1);
    \coordinate (v) at (-7:1.1);
    \coordinate (a) at (-1.00,0);
    \coordinate (b) at (1.00,0);
  }
  \def\MinusPath{
    (-3.45,.10)
    .. controls (-3.00,.30) and (-2.63,-.12) .. (-2.22,.03)
    .. controls (-1.86,.16) and (-1.52,.05) .. (u)
  }
  \def\PlusPath{
    (3.40,-.05)
    .. controls (3.02,-.19) and (2.72,-.13) .. (2.38,-.07)
    .. controls (1.95,.13) and (1.65,.04) .. (v)
  }
  \def\MiddlePath{
    (u)
    .. controls (-.82,.20) and (-.90,.67) .. (-.52,.60)
    .. controls (-.20,.54) and (-.32,.06) .. (o)
    .. controls (.32,-.06) and (.24,-.63) .. (.58,-.52)
    .. controls (.88,-.42) and (.88,-.18) .. (v)
  }

  \begin{scope}
    \coordinate (o) at (0,0);
    \fill[black!3] (o) circle (1.1);

    \begin{scope}[rotate=20]
      \LocalPoints
      \foreach \sgn/\col in {-1/anncurveone,1/anncurvetwo}{
        \begin{scope}[xscale=\sgn]
          \path[fill=\col!10,draw=\col!38,line width=.45pt]
            (1.1,-.23) -- (3,-.23)
            arc[start angle=-90,end angle=90,radius=.23]
            -- (1.1,.23)
            arc[start angle=90,end angle=270,radius=.23] -- cycle;
        \end{scope}
      }
      \draw[draw=black!22,line width=.35pt,densely dotted]
        (-3,0) -- (3,0);
    \end{scope}

    \draw[draw=black!60,line width=.5pt] (o) circle (1.1);
    \draw[scale circle] (o) circle (3);

    \begin{scope}[rotate=20]
      \draw[first curve] \MinusPath;
      \draw[second curve] \PlusPath;
      \draw[local curve] \MiddlePath;
    \end{scope}

    \fill[anncurveone] (u) circle (1.2pt);
    \fill[anncurvetwo] (v) circle (1.2pt);
    \fill (o) circle (.9pt);
    \foreach \pt in {a,b}
      \filldraw[fill=white,draw=black,line width=.45pt]
        (\pt) circle (1.35pt);
    \node[point label] at (.03,-.30) {$o$};
    \draw[leader] (u) -- (-1.23,.20);
    \node[above,point label] at (-1.23,.20) {$u$};
    \draw[leader] (v) -- (1.38,.02);
    \node[below,point label] at (1.38,.02) {$v$};
    \draw[leader] (a) -- (-1.35,-.72);
    \node[below,point label] at (-1.35,-.72) {$a$};
    \draw[leader] (b) -- (1.18,.63);
    \node[above,point label] at (1.18,.63) {$b$};

    \draw[leader] (-1.96,-.46) -- (-2.18,.18);
    \node[above,inner sep=1pt,text=anncurveone] at (-2.18,.18)
      {$\mathcal T_{a,b}^-$};
    \draw[leader] (1.81,.91) -- (1.87,1.45);
    \node[above,inner sep=1pt,text=anncurvetwo] at (1.87,1.45)
      {$\mathcal T_{a,b}^+$};
    \node[point label,text=anncurveone] at (-3.37,-1.43) {$\eta^-$};
    \node[point label,text=anncurvetwo] at (3.45,.89) {$\eta^+$};

    \draw[leader] (0,-1.1) -- (0,-1.43);
    \node[below,inner sep=1pt] at (0,-1.43)
      {$\partial B(o,\rho\mathsf r)$};
    \draw[leader] (-65:3) -- (1.35,-3.08);
    \node[below,inner sep=1pt] at (1.35,-3.08)
      {$\partial B(o,L_3\mathsf r)$};
  \end{scope}

  \begin{scope}[shift={(8.25,0)}]
    \coordinate (o) at (.55,.25);
    \coordinate (minus) at (-3.3,0);
    \coordinate (plus) at (3.3,0);

    \fill[black!3] (o) circle (1);
    \fill[pattern=north east lines,pattern color=black!17]
      (o) circle (1);
    \draw[draw=black!55,line width=.5pt] (o) circle (1);
    \draw[scale circle] (o) circle (2.15);
    \draw[scale circle] (o) circle (1.5);
    \draw[scale circle,draw=black!75] (o) circle (.75);
    \draw[boundary] (0,0) circle (3.3);

    \begin{scope}[shift={(o)},rotate=20,scale=.25]
      \LocalPoints
      \coordinate (x) at (155:6);
      \coordinate (y) at (35:6);
      \draw[local curve]
        (x)
        .. controls (-5.00,1.95) and (-4.75,2.05) .. (-4.45,1.15)
        .. controls (-4.15,.25) and (-3.98,-.12) .. (-3.45,.10);
      \draw[local curve]
        (y)
        .. controls (4.55,3.10) and (4.85,1.80) .. (4.25,1.15)
        .. controls (3.90,.75) and (3.80,-.13) .. (3.40,-.05);
      \draw[local curve] \MinusPath;
      \draw[local curve] \PlusPath;
      \draw[local curve] \MiddlePath;
    \end{scope}

    \draw[first curve]
      (minus)
      .. controls (-2.95,.20) and (-2.90,-1.05) .. (-2.28,-1.25)
      .. controls (-1.66,-1.45) and (-1.05,-1.10) .. (-.80,-1.10)
      .. controls (-.5515,-1.10) and (-.35,-.8985) .. (-.35,-.65)
      .. controls (-.35,-.4015) and (-.5515,-.20) .. (-.80,-.20)
      .. controls (-1.0485,-.20) and (-1.25,.51) .. (x);
    \draw[second curve]
      (plus)
      .. controls (2.85,-.25) and (2.15,-.35) .. (1.86,.10)
      .. controls (1.57,.55) and (1.66,.88) .. (2.02,1.06)
      .. controls (2.38,1.24) and (2.49,1.98) .. (2.07,2.17)
      .. controls (1.65,2.36) and (1.58,1.80) .. (y);

    \foreach \pt in {minus,plus,x,y}
      \fill (\pt) circle (1.5pt);
    \fill (o) circle (1pt);
    \node[point label,left=3pt] at (minus) {$-1$};
    \node[point label,right=3pt] at (plus) {$1$};
    \node[point label,below=3pt] at (o) {$o$};
    \draw[leader] (x) -- (-1.12,.85);
    \node[above,point label] at (-1.12,.85)
      {$x_{T\mathsf r}$};
    \draw[leader] (y) -- (1.60,1.48);
    \node[right,point label] at (1.60,1.48)
      {$y_{T\mathsf r}$};
    \node[inner sep=.8pt,fill=black!3] at (.45,.65)
      {$K_{T\mathsf r}$};

    \draw[leader] (140:3.3) -- (-2.75,2.55);
    \node[above,point label] at (-2.75,2.55) {$\partial\mathbb D$};
    \draw[leader] ($(o)+(70:.75)$) -- (.10,1.82);
    \node[above,inner sep=1pt,fill=white] at (.10,1.82)
      {$\partial B(o,L_3\mathsf r)$};
    \draw[leader] ($(o)+(-40:1)$) -- (1.88,-.80);
    \node[below,inner sep=1pt,fill=white] at (1.88,-.80)
      {$\overline{B(o,\varrho T\mathsf r)}$};
    \draw[leader] ($(o)+(-115:1.5)$) -- (-1.20,-1.70);
    \node[below,inner sep=1pt,fill=white] at (-1.20,-1.70)
      {$\partial B(o,T\mathsf r)$};
    \draw[leader] ($(o)+(-90:2.15)$) -- (.55,-2.35);
    \node[below,inner sep=1pt,fill=white] at (.55,-2.35)
      {$\partial B(o,L_1T\mathsf r)$};
  \end{scope}
\end{tikzpicture}
\endgroup

\caption{The event $\mathcal A_{a,b}$ and its construction in Lemma~\ref{s:lem:sep-event}, schematically and not to scale, with $\mathsf r=|a-b|$. \textit{Left.} On the event $\mathcal A_{a,b}$, the explorations $\eta^-$ and $\eta^+$ reach $\overline{B(o,\rho \mathsf r)}$ at distinct tips $u,v$, with their portions in $\overline{B(o,L_3\mathsf r)}$ contained in $\mathcal T_{a,b}^-$ and $\mathcal T_{a,b}^+$, respectively. The remaining curve (black) is shown for illustration; $\mathcal A_{a,b}$ imposes no further conditions on it. Lemma~\ref{s:lem:conf} provides a conformal map $\mathbb D \setminus(\eta^- \cup \eta^+) \to \mathbb D$ taking $u,v$ to $-1,1$, respectively, under which the images of $a,b$ lie in fixed small neighborhoods of $\pm 1$. \textit{Right.} Under $\widehat\PP_{\mathbb D}^{-1,1;o}$, conditionally on $K_{T\mathsf r}$ (black), the two remaining curves avoid $\overline{B(o,\varrho T\mathsf r)}$ with positive probability. Since $\varrho T \mathsf r>L_3 \mathsf r$, on this event the explorations from $\pm 1$ reach $K_{T\mathsf r}$ before entering $\overline{B(o,L_3\mathsf r)}$. If the event $\mathcal E_{a,b}$ also occurs, continuing along $K_{T\mathsf r}$ until their first entrances into $\overline{B(o,\rho\mathsf r)}$ gives $\mathcal A_{a,b}$.}
\label{fig:separation-event}
\end{figure}
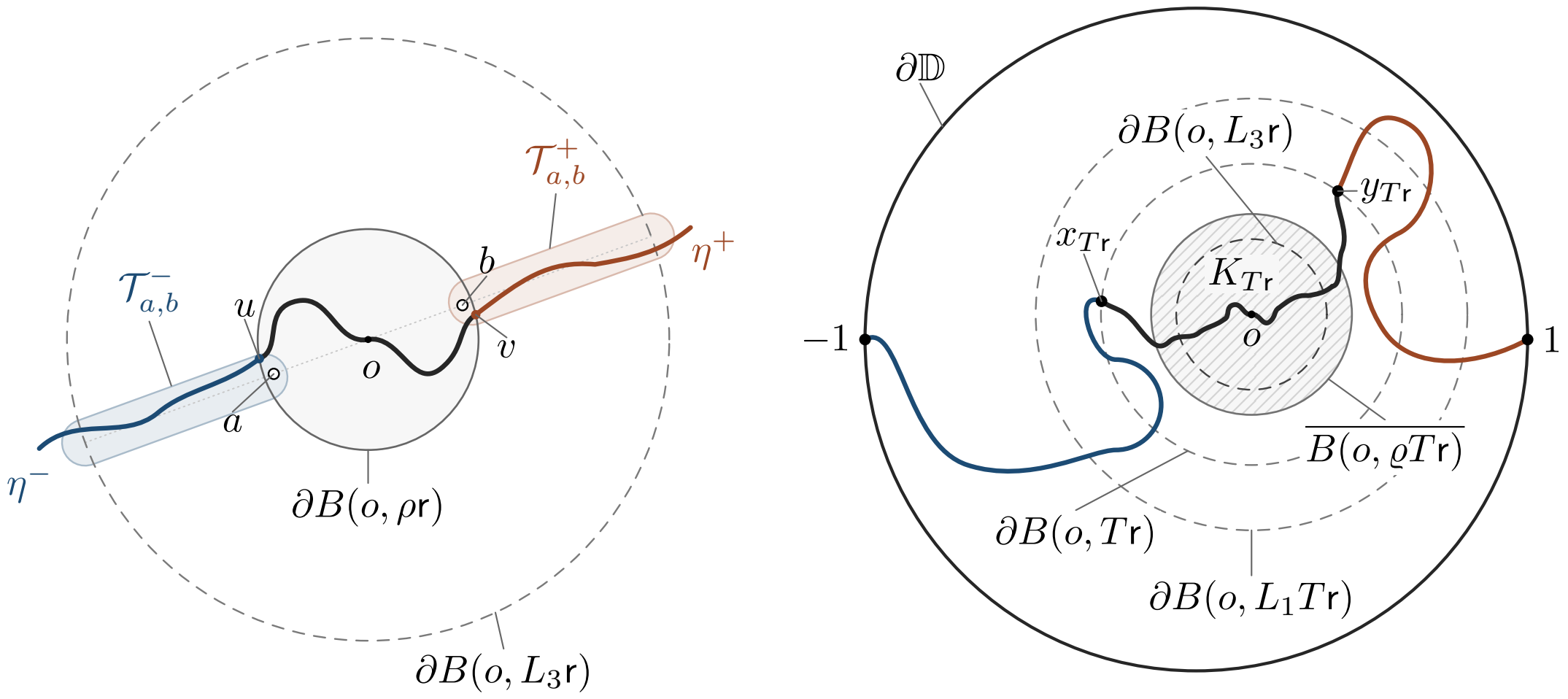

For a random simple curve in $\mathbb D$ from $-1$ to $1$, let $\eta^-$ and $\eta^+$ be the portions traced from $-1$ and $1$, respectively, until their first entrances into $\overline{B(o,\rho|a-b|)}$. Let $\mathcal S$ be the sigma-algebra generated by these explorations. Define $\mathcal A_{a,b} \in \mathcal S$ to be the event that both explorations reach this disk at distinct tips and that $\eta^\pm \cap \overline{B(o,L_3|a-b|)} \subset \mathcal T_{a,b}^\pm$ for both signs; see Figure~\ref{fig:separation-event} (left). On this event, the images of $\mathbb D$, $\eta^-$, and $\eta^+$ under the inverse map of $z \mapsto o+(b-a)z$ satisfy the hypotheses of Lemma~\ref{s:lem:conf}.

\begin{lemma}\label{s:lem:sep-event}
Fix $0<\kappa \le 4$ and write $s=1-\kappa/8$. There exist $d_*,c>0$, depending only on $\kappa$ and $D'$, such that, for all $a,b \in D'$ with $0<|a-b| \le d_*$,
\[
    \PP(\mathcal A_{a,b})\ge c \, |a-b|^s.
\]
\end{lemma}

\begin{proof}
Let $\varepsilon_2$ be as in Theorem~\ref{s:thm:local}. Fix $L_1>1/\varepsilon_2$ sufficiently large for Corollary~\ref{s:cor:annular}, and let $\varrho, \mathsf p$ be the corresponding constants. Choose $T>L_3/\varrho$ depending only on $\kappa$. Then choose $d_*>0$ such that $L_1 T d_*<\dist(D',\partial \mathbb D)/2$.

Fix $a,b$ as in the statement and write $\mathsf r=|a-b|$. For a simple curve through $o$, let $K_{T \mathsf r}^-$ and $K_{T \mathsf r}^+$ be the segments traced backward and forward from $o$ until their first exits from $B(o,T \mathsf r)$, so that $K_{T \mathsf r}=K_{T \mathsf r}^- \cup K_{T \mathsf r}^+$. Let $\mathcal E_{a,b}$ be the event $K_{T \mathsf r}^\pm \cap (\overline{B(o,L_3 \mathsf r)} \setminus B(o,\rho \mathsf r)) \subset \mathcal T_{a,b}^\pm$.

\textbf{Step 1.\ Positive probability under $\mathbb Q^o$.} We first show that $\mathbb Q^o(\mathcal E_{a,b})>0$. By translation, rotation, and scaling invariance, this probability does not depend on $a,b$, so we may assume that $o=0$ and $(a,b)=(a_-,a_+)$. Choose $M>T/\varepsilon_2$ and a sufficiently small $\lambda \in (0,\rho/8)$ to be fixed below.

As in the proof of Proposition~\ref{s:prop:stopped}, under $\PP_{B_M}^{-M,M}$, apply the support theorem~\cite[Corollary 1.2]{TY20} first from $-M$ and then conditionally from $M$, using the domain Markov property and reversibility~\cite{Zha08}. This gives an event $\mathcal F$ of positive probability on which the two explorations follow disjoint tubes along the negative and positive real axes until their first entrances into $\overline{B_\lambda}$, respectively, with their portions in $\overline{B_{L_3}} \setminus B_\rho$ contained in $\mathcal T^-$ and $\mathcal T^+$, respectively. By~\eqref{s:eq:rn-derivative}, $\mathcal F$ also has positive probability under $\PP_{B_M}^{-M,M;0}$.

On the event $\mathcal F$, the remaining domain contains $B_\lambda$, and both tips lie on $\partial B_\lambda$. Under $\PP_{B_M}^{-M,M;0}$, the conditional law of the remaining curve is two-sided radial SLE$_\kappa$ through $0$. By Proposition~\ref{s:prop:fl}, its conditional probability of leaving $B_\rho$ is at most $C(\lambda/\rho)^{\alpha/2}$, which is at most $1/2$ provided $\lambda$ is chosen sufficiently small. If the remaining curve stays in $B_\rho$, then the event $\mathcal E_{a_-,a_+}$ occurs. Thus $\mathcal E_{a_-,a_+}$ has positive probability under $\PP_{B_M}^{-M,M;0}$. Since $T<\varepsilon_2 M$, Theorem~\ref{s:thm:local}(i) and (ii) imply that the same event has positive probability under $\mathbb Q^0$.

\textbf{Step 2.\ A lower bound under $\PP_{\mathbb D}^{-1,1;o}$.} Since $o=(a+b)/2$, we have $\dist(o,\partial \mathbb D) \ge \dist(D',\partial \mathbb D)$. Our choice of $d_*$ therefore ensures that $\overline{B(o,L_1 T \mathsf r)} \subset \mathbb D$ and $T \mathsf r<\varepsilon_2 \dist(o,\partial \mathbb D)$. Since $\mathcal E_{a,b}$ is determined by $K_{T \mathsf r}$, Theorem~\ref{s:thm:local}(ii) and Step 1 give a uniformly positive lower bound for its probability under $\widehat\PP_{\mathbb D}^{-1,1;o}$.

Under $\widehat\PP_{\mathbb D}^{-1,1;o}$, Theorem~\ref{s:thm:local}(iii) identifies the conditional law of the two remaining curves given $K_{T\mathsf r}$ as annulus SLE in $\mathbb D\setminus K_{T\mathsf r}$. By Corollary~\ref{s:cor:annular} (applied with $R=T\mathsf r$),
\[
    \widehat\PP_{\mathbb D}^{-1,1;o} \bigl( (\gamma \setminus K_{T \mathsf r}) \cap \overline{B(o,\varrho T \mathsf r)}=\emptyset \mid K_{T\mathsf r} \bigr) \ge \mathsf p.
\]
When the two remaining curves avoid $\overline{B(o,\varrho T \mathsf r)}$, each exploration from $\pm 1$ reaches the corresponding tip of $K_{T \mathsf r}$ without entering $B(o,L_3 \mathsf r)$, since $\varrho T \mathsf r>L_3 \mathsf r$; see Figure~\ref{fig:separation-event} (right). It then follows $K_{T \mathsf r}^\pm$ towards $o$ until its first entrance into $\overline{B(o,\rho \mathsf r)}$. If the event $\mathcal E_{a,b}$ also occurs, all portions of this exploration inside $\overline{B(o,L_3 \mathsf r)}$ lie in $\mathcal T_{a,b}^\pm$, and hence $\mathcal A_{a,b}$ occurs. Combining Step 1 and the preceding conditional probability bound gives a uniform positive lower bound for $\widehat\PP_{\mathbb D}^{-1,1;o}(\mathcal A_{a,b})$. Applying Theorem~\ref{s:thm:local}(i), we obtain $\PP_{\mathbb D}^{-1,1;o}(\mathcal A_{a,b}) \ge c>0$, where $c$ depends only on $\kappa$.

\textbf{Step 3.\ Completing the proof.} On the event $\mathcal A_{a,b}$, let $U$ be the remaining domain and $u,v$ the two tips. Since $B(o,\rho \mathsf r)\subset U$, Lemma~\ref{s:lem:koebe}(i) gives $\CR(o;U)\ge \rho \mathsf r$. Thus~\eqref{s:eq:green} implies $G_U(o;u,v)\le C\mathsf r^{-s}$. Moreover, all possible midpoints $o$ lie in a fixed compact subset of $\mathbb D$, so $G_{\mathbb D}(o;-1,1) \ge c'$ for some $c'>0$ depending only on $\kappa$ and $D'$. Applying~\eqref{s:eq:rn-derivative} on $\mathcal S$ gives
\[
    c \le \PP_{\mathbb D}^{-1,1;o}(\mathcal A_{a,b})=\EE_{\mathbb D}^{-1,1} \bigl[\1_{\mathcal A_{a,b}}\frac{G_U(o;u,v)}{G_{\mathbb D}(o;-1,1)} \bigr]\le \frac{C}{c'} \mathsf r^{-s} \PP(\mathcal A_{a,b}). \qedhere
\]
\end{proof}

We now establish the joint hitting lower bound for separated sets.

\begin{proposition}[Joint hitting of separated sets]\label{prop:sle-sep}
Fix $0<\kappa \le 4$ and write $s=1-\kappa/8$. Let $d_*$ be as in Lemma~\ref{s:lem:sep-event}. There exist $L \ge 4$ and $c>0$, depending only on $\kappa$ and $D'$, such that, for all $a,b \in D'$ and $t>0$ with $Lt \le |a-b| \le d_*$, and all closed $A \subset \overline{B(a,t)}$ and $B \subset \overline{B(b,t)}$,
\[
    \PP(H_A\cap H_B) \ge c \, |a-b|^{-s}\,p(A)\,p(B).
\]
\end{proposition}

\begin{proof}
Fix $\rho,r_1,E_\pm$ as in Lemma~\ref{s:lem:conf}, and let $\varepsilon_3$ be as in Proposition~\ref{s:prop:compare}. Choose $L>\max\{4,r_1^{-1},(\varepsilon_3 (\rho-1/2))^{-1}\}$, which depends only on $\kappa$. Let $a,b,t,A,B$ be as in the statement, and write $\mathsf r=|a-b|$, $o=(a+b)/2$, and $R=(\rho-1/2) \mathsf r$. Our choice of $L$ ensures that $t<r_1 \mathsf r$ and $t<\varepsilon_3 R<R$. In particular, we have $A,B \subset \overline{B(o,\mathsf r/2+t)} \subset B(o,\rho \mathsf r)$.

Let $\mathcal S$ and $\mathcal A_{a,b}$ be as defined before Lemma~\ref{s:lem:sep-event}, where one explores the curve from $\pm 1$, stopping each exploration at its first entrance into $\overline{B(o,\rho\mathsf r)}$. Since $A,B \subset B(o,\rho \mathsf r)$, neither set is hit by these explorations. On the event $\mathcal A_{a,b}$, let $U$ be the remaining domain and $u,v$ the tips of the explorations from $-1,1$, respectively; see Figure~\ref{fig:separation-event} (left). By the domain Markov property and reversibility~\cite{Zha08}, conditionally on $\mathcal S$, the remaining curve has law $\PP_U^{u,v}$. Hence,
\begin{equation}\label{s:eq:cond}
    \PP(H_A \cap H_B) \ge \EE \bigl[\1_{\mathcal A_{a,b}} \, \PP_U^{u,v}(\gamma \cap A \neq \emptyset,\ \gamma \cap B \neq \emptyset)\bigr].
\end{equation}

On the event $\mathcal A_{a,b}$, Lemma~\ref{s:lem:conf}, applied after rescaling $U$ by the inverse map of $z \mapsto o+(b-a)z$, yields a conformal map $f_U:U \to \mathbb D$ with $f_U(u)=-1$, $f_U(v)=1$, satisfying $f_U(B(a,r_1\mathsf r)) \subset E_-$ and $f_U(B(b,r_1 \mathsf r)) \subset E_+$. Since $t<r_1\mathsf r$, the compact sets $f_U(A)$ and $f_U(B)$ lie in $E_-$ and $E_+$, respectively. By Corollary~\ref{s:cor:product} and conformal invariance, we obtain
\begin{equation}\label{s:eq:jointU}
    \PP_U^{u,v}(\gamma \cap A \neq \emptyset,\ \gamma \cap B \neq \emptyset)\ge c \, \PP_U^{u,v}(\gamma \cap A \neq \emptyset) \, \PP_U^{u,v}(\gamma \cap B \neq \emptyset),
\end{equation}
where $c$ depends only on $\kappa$.

We next compare the probabilities on the right-hand side of~\eqref{s:eq:jointU} with $p(A)$ and $p(B)$. By conformal covariance~\eqref{s:eq:green-covariance},
\[
    G_U(a;u,v)=|f_U'(a)|^s\,G_{\mathbb D}(f_U(a);-1,1).
\]
Lemma~\ref{s:lem:conf}(ii) and the rescaling gives $|f_U'(a)| \asymp \mathsf r^{-1}$. Since $f_U(a)$ lies in the fixed compact set $E_- \subset \mathbb D$, the second factor is bounded above and below by positive constants depending only on $\kappa$. Thus $G_U(a;u,v) \asymp \mathsf r^{-s}$, and similarly $G_U(b;u,v) \asymp \mathsf r^{-s}$.

Since $B(o,\rho \mathsf r) \subset U$, our definition of $R$ gives $B(a,R) \cup B(b,R) \subset U \subset \mathbb D$. Moreover, $A \subset B(a,\varepsilon_3 R)$ and $B \subset B(b,\varepsilon_3 R)$ because $t<\varepsilon_3 R$. It follows from Proposition~\ref{s:prop:compare} that
\[
    \PP_U^{u,v}(\gamma \cap A \neq \emptyset) \ge c \, \frac{G_U(a;u,v)}{G_{\mathbb D}(a;-1,1)} \, p(A) \ge c \, \mathsf r^{-s} p(A),
\]
where $c>0$ depends only on $\kappa$ and $D'$. The last inequality also uses the uniform upper bound for $G_{\mathbb D}(\cdot;-1,1)$ on $D'$. Likewise, $\PP_U^{u,v}(\gamma \cap B \neq \emptyset) \ge c \, \mathsf r^{-s} p(B)$.

Substituting these estimates into~\eqref{s:eq:jointU} and then~\eqref{s:eq:cond}, and applying Lemma~\ref{s:lem:sep-event}, we obtain
\[
    \PP(H_A \cap H_B) \ge c \, \mathsf r^{-2s} p(A) \, p(B) \, \PP(\mathcal A_{a,b}) \ge c \, \mathsf r^{-s} p(A) \, p(B). \qedhere
\]
\end{proof}

Finally, we present the following lemma that removes the separation condition in Proposition~\ref{prop:sle-sep}. It is a statement about general random closed sets and requires only $s>0$, which will also be used in Section~\ref{sec:nonsimple}.

\begin{lemma}\label{lem:concentration}
Let $d \ge1$ be an integer, let $X$ be a random closed subset of $\mathbb R^d$, and let $s>0$. Let $D,D' \subset \mathbb R^d$ be bounded open sets with $\overline D \subset D'$. Assume that there exist $C,c,\rho_0,d_*>0$ and $L\ge4$ such that:
\begin{enumerate}[label=(\roman*)]
    \item\label{conc:ball} $p(\overline{B(x,r)}) \le Cr^s$ for $x \in D'$ and $0<r \le \rho_0$;
    \item\label{conc:sep} $\PP(H_A \cap H_B) \ge c \, |a-b|^{-s} \, p(A) \, p(B)$ for $a,b \in D'$ and $t>0$ with $Lt \le |a-b| \le d_*$, and all closed $A \subset \overline{B(a,t)}$ and $B \subset \overline{B(b,t)}$.
\end{enumerate}
Then there exist $\varepsilon_0,c'>0$ such that $\PP(H_A \cap H_B)\ge c'r^{-s}\,p(A)\,p(B)$ for every $z \in D$, every $0<r \le \varepsilon_0$, and any two closed subsets $A,B$ of $\overline{B(z,r)}$.
\end{lemma}

\begin{proof}
Fix $\vartheta=3/4$, choose $\lambda \in (0,1)$ with $\lambda^s<\vartheta^2$, and write $\sigma=\lambda/(2L+2)$. Choose $N=N(d,\sigma)$ such that every closed ball of radius $R>0$ in $\mathbb R^d$ can be covered by $N$ closed balls of radius $\sigma R$ with centers in the original ball. Choose $\varepsilon_0 \le \min\{\rho_0,d_*/2\}$ such that $2\varepsilon_0<\dist(\overline D,\mathbb R^d \setminus D')$.

Let $z,r,A,B$ be as in the statement. We may assume that $p(A)p(B)>0$, otherwise the claim is trivial. We will recursively construct radii $r_n=\lambda^n r$, points $z_n \in \overline{B(z,r)}$, and closed sets $A_n \subset A$, $B_n \subset B$, both contained in $\overline{B(z_n,r_n)}$, such that
\begin{equation}\label{eq:conc-step}
    p(A_n) \ge \vartheta^n p(A), \qquad p(B_n) \ge \vartheta^n p(B).
\end{equation}
Start with $z_0=z$, $A_0=A$, $B_0=B$. At step $n$, cover $\overline{B(z_n,r_n)}$ by balls $\overline{B(w_i,\sigma r_n)}$, $1 \le i \le N$, with $w_i \in \overline{B(z_n,r_n)}$, and write $A_{n,i}=A_n \cap \overline{B(w_i,\sigma r_n)}$ and $B_{n,i}=B_n \cap \overline{B(w_i,\sigma r_n)}$.

We say $i$ is \emph{heavy} for $A_n$ if $p(A_{n,i})\ge p(A_n)/(4N)$, and similarly for $B_n$. Let $A_n^{\rm h}$ be the union of sets $A_{n,i}$ for which $i$ is heavy for $A_n$, and define $B_n^{\rm h}$ similarly. The sum of $p(A_{n,i})$ over all indices $i$ that are not heavy for $A_n$ is at most $p(A_n)/4$, so a union bound gives $p(A_n^{\rm h}) \ge \vartheta p(A_n)$. Likewise, $p(B_n^{\rm h}) \ge \vartheta p(B_n)$. Since $p(A_n)p(B_n)>0$, each of $A_n$ and $B_n$ has at least one heavy index. We distinguish two cases.

\textbf{Case 1.} Suppose $|w_i-w_j| \ge L \sigma r_n$ for some $i$ heavy for $A_n$ and $j$ heavy for $B_n$. Since $w_i,w_j \in \overline{B(z,2r)} \subset D'$ and $|w_i-w_j| \le 2r_n \le d_*$, condition~\ref{conc:sep} with $t=\sigma r_n$ and~\eqref{eq:conc-step} give
\[
    \PP(H_A \cap H_B) \ge \PP(H_{A_{n,i}} \cap H_{B_{n,j}}) \ge c \, (2r_n)^{-s} \frac{p(A_n) \, p(B_n)}{(4N)^2} \ge \frac{c}{2^s(4N)^2} \Bigl(\frac{\vartheta^2}{\lambda^s}\Bigr)^n r^{-s} p(A) p(B).
\]
Since $\vartheta^2>\lambda^s$, this proves the claim with $c'=c\,2^{-s}(4N)^{-2}$.

\textbf{Case 2.} Otherwise, fix $i_0$ heavy for $A_n$ and $j_0$ heavy for $B_n$, and choose $z_{n+1}\in B_{n,j_0}$. Then
\[
    A_n^{\rm h} \cup B_n^{\rm h} \subset \overline{B(z_{n+1},(2L+2)\sigma r_n)}=\overline{B(z_{n+1},r_{n+1})}.
\]
Indeed, $|w_i-w_{j_0}|<L\sigma r_n$ for every $i$ heavy for $A_n$. For every $j$ heavy for $B_n$, the triangle inequality gives $|w_j-w_{j_0}| \le |w_j-w_{i_0}|+|w_{i_0}-w_{j_0}|<2L\sigma r_n$. The desired inclusion follows from $|z_{n+1}-w_{j_0}|\le \sigma r_n$, $A_{n,i} \subset \overline{B(w_i,\sigma r_n)}$, and $B_{n,j} \subset \overline{B(w_j,\sigma r_n)}$.

Set $A_{n+1}=A_n \cap \overline{B(z_{n+1},r_{n+1})}$ and $B_{n+1}=B_n \cap \overline{B(z_{n+1},r_{n+1})}$. These sets contain $A_n^{\rm h}$ and $B_n^{\rm h}$, respectively, so~\eqref{eq:conc-step} holds at step $n+1$. Moreover, $z_{n+1}\in B\subset\overline{B(z,r)}$, as required.

Finally, Case 1 must occur after finitely many steps. Otherwise, condition~\ref{conc:ball} and~\eqref{eq:conc-step} would give $\vartheta^n p(A)\le p(A_n) \le C \lambda^{ns} r^s$ for every $n \ge 0$, which is impossible since $\lambda^s<\vartheta^2<\vartheta$ and $p(A)>0$. This concludes the proof.
\end{proof}

\begin{proof}[Proof of Theorem~\ref{thm:applications}(c)]
Lemma~\ref{lem:sle-points} gives~\eqref{eq:P1},~\eqref{eq:P2}, and hypothesis~\ref{conc:ball} of Lemma~\ref{lem:concentration} with $\rho_0=r_0$, while Proposition~\ref{prop:sle-sep} verifies hypothesis~\ref{conc:sep}. Applying Lemma~\ref{lem:concentration} yields~\eqref{eq:J} for all sufficiently small $r>0$, since $g(r)=r^{-s}$ for $r \le 1$. The result follows from Theorem~\ref{thm:main}.
\end{proof}

\section{Non-simple SLE}\label{sec:nonsimple}

In this section we prove Theorem~\ref{thm:applications}(d). Let $4<\kappa\le6$, and let $\gamma$, $s=1-\kappa/8$, $g$, $D$ and $D'$ be as in Section~\ref{s:sec:green}. Recall that $H_A=\{\gamma\cap A\neq\emptyset\}$ and $p(A)=\PP(H_A)$. Lemma~\ref{lem:sle-points} again gives~\eqref{eq:P1} and~\eqref{eq:P2}. By Lemma~\ref{lem:concentration}, to prove~\eqref{eq:J} it suffices to prove the following proposition.

\begin{proposition}\label{prop:fk-sep}
Under the assumptions of Theorem~\ref{thm:applications}(d), there are $\eps,c>0$, depending only on $\kappa$ and $D'$, such that
\[
    \PP(H_A\cap H_B)\ge c\,|a-b|^{-s}\,p(A)\,p(B)
\]
for all $a,b\in D'$ and $t>0$ with $4t\le |a-b|\le\eps$, and all closed $A\subset\overline{B(a,t)}$ and $B\subset\overline{B(b,t)}$.
\end{proposition}

We prove Proposition~\ref{prop:fk-sep} by approximating $\gamma$ by a discrete interface. For the interface to visit a given edge, its two sides have to be joined to the two marked boundary arcs by paths of opposite colors. Let $r=|a-b|$. For two sets of edges near $a$ and $b$, respectively, we first extend such paths from each set to distance of order $r$. We then join the two paths of each colour to a common path of that colour at scale $r$, at the cost of a constant factor in probability, which is ensured by RSW estimates and super strong separation. Finally, we need only one pair of arms from scale $r$ to the boundary, which gives the factor $|a-b|^{-s}$ in Proposition~\ref{prop:fk-sep}.

The remainder of this section is organized as follows. In Section~\ref{f:sec:limit}, we state a discrete version of the joint hitting estimate (Lemma~\ref{f:thm:joint}), and deduce Proposition~\ref{prop:fk-sep} and Theorem~\ref{thm:applications}(d) from it. Section~\ref{f:sec:inputs} gives the definition of the discrete model and collects the RSW and arm estimates that we need. In Section~\ref{f:sec:sep}, we state the super strong separation of interfaces (Theorem~\ref{f:thm:sep}), whose proof is given in Appendix~\ref{app:strong-separation}. Finally, in Section~\ref{f:sec:two}, we combine these ingredients to prove Lemma~\ref{f:thm:joint}.

\subsection{Joint hitting for FK interfaces}\label{f:sec:limit}

We use the critical random-cluster (FK) model on the square lattice with $q=4\cos^2(4\pi/\kappa)\in[1,4)$. For $\kappa=6$ this is critical bond percolation. Write $\PP^\eta$ for the corresponding law with Dobrushin boundary conditions on a lattice approximation $(\mathbb D_\eta;a_\eta,b_\eta)$ of $(\mathbb D;-1,1)$ of mesh $\eta$, and $\gamma^\eta$ for the interface from $a_\eta$ to $b_\eta$. We give the precise definitions in Section~\ref{f:sec:inputs}.

We use the following convergence result.

\begin{theorem}\label{f:thm:conv}
Let the boundary parametrizations of the lattice domains converge uniformly to a parametrization of $\partial\mathbb D$, with the marked points converging to $-1$ and $1$, respectively. As $\eta\downarrow0$, $\gamma^\eta$ converges in law to $\gamma$ in the metric
\[
    \mathsf d(\gamma_1,\gamma_2)=\inf_{\sigma,\tau}\sup_{0\le t\le1}|\gamma_1(\sigma(t))-\gamma_2(\tau(t))|,
\]
where the infimum is over increasing homeomorphisms $\sigma,\tau$ of $[0,1]$.
\end{theorem}

For $\kappa=16/3$ this is the convergence of FK--Ising interfaces~\cite[Theorem 2]{CDHKS14}. For the remaining values of $\kappa$, the convergence we assume is stated in~\cite[Theorem 1.1(i)]{OAI26}.

The interface $\gamma^\eta$ is a path on the medial graph, whose definition is given in Section~\ref{f:sec:inputs}. A \emph{target} $T$ is a finite set of medial edges. We say that $\gamma^\eta$ hits $T$ if it traverses an edge of $T$. Write $\alpha_2^\eta(r,R)$ for the probability in the full plane of two arms of opposite colors from scale $r$ to scale $R$.

\begin{lemma}\label{f:thm:joint}
There are constants $0<\eps<\rho$, $c>0$ and $C\ge 1$, depending only on $\kappa$ and $D'$, such that the following holds. Let $x_1,x_2\in D'$ with $0<r=|x_1-x_2|\le\eps$, and let $T_1,T_2$ be targets in the boxes of radius $r/C$ centered at $x_1,x_2$, respectively. Then, for any $0<\eta\le r/C$,
\begin{equation}\label{f:eq:joint}
    \PP^\eta(\gamma^\eta\text{ hits }T_1\text{ and }T_2) \ge \frac{c}{\alpha_2^\eta(r,\rho)} \prod_{i=1}^2\PP^\eta(\gamma^\eta\text{ hits }T_i).
\end{equation}
Moreover, assuming the convergence in Theorem~\ref{f:thm:conv}, for every fixed $0<u\le\eps$,
\begin{equation}\label{f:eq:normalize}
    \limsup_{\eta\downarrow0}\alpha_2^\eta(u,\rho)\le Cu^s.
\end{equation}
\end{lemma}

We defer the proof of Lemma~\ref{f:thm:joint} to Section~\ref{f:sec:two}.

\begin{proof}[Proof of Proposition~\ref{prop:fk-sep}]
Choose an open set $D''$ with $\overline{D'}\subset D''$ and $\overline{D''}\subset\mathbb D$. Let $\rho,\eps',c,C$ be the constants of Lemma~\ref{f:thm:joint} with $D''$ in place of $D'$. We first prove the proposition for $a,b\in D''$ and
\[
    4Ct\le r:=|a-b|\le\eps'.
\]
Fix such $a,b,t$ and closed sets $A\subset\overline{B(a,t)}$ and $B\subset\overline{B(b,t)}$. For $\delta>0$ let $T_A^{\eta,\delta}$ consist of the medial edges whose midpoints are at distance at most $\delta$ from $A$, and define $T_B^{\eta,\delta}$ similarly. For $\delta<r/(8C)$ and all sufficiently small $\eta$, these targets lie in the boxes of radius $r/C$ centered at $a,b$, respectively.

Write $E_A^{\eta,\delta}$ and $E_B^{\eta,\delta}$ for the events that $\gamma^\eta$ hits the respective targets. By Theorem~\ref{f:thm:conv} and the Portmanteau theorem,
\begin{align*}
    \liminf_{\eta\downarrow0}\PP^\eta(E_A^{\eta,\delta}) &\ge\PP(\dist(\gamma,A)<\delta), \\
    \limsup_{\eta\downarrow0}\PP^\eta(E_A^{\eta,\delta}\cap E_B^{\eta,\delta}) &\le\PP(\dist(\gamma,A)\le\delta,\ \dist(\gamma,B)\le\delta).
\end{align*}
Apply~\eqref{f:eq:joint} to $T_A^{\eta,\delta}$ and $T_B^{\eta,\delta}$. Let $\eta\downarrow0$ at fixed $\delta$ and use~\eqref{f:eq:normalize} with $u=r$. This gives
\[
    \PP(\dist(\gamma,A)\le\delta,\ \dist(\gamma,B)\le\delta) \ge c'\,r^{-s}\,\PP(\dist(\gamma,A)<\delta)\,\PP(\dist(\gamma,B)<\delta).
\]
Let $\delta\downarrow0$. Since $\gamma$, $A$ and $B$ are compact, we obtain the desired inequality.

We relax the condition $4Ct\le |a-b|$ to $4t\le |a-b|$ by a covering argument. Take $\eps\le\eps'/2$ so small that $\eps<\dist(D',\R^2\setminus D'')$. Let $a,b,t,A,B$ be as in the proposition. Cover each of $\overline{B(a,t)}$ and $\overline{B(b,t)}$ by $N=N(C)$ closed disks of radius $t/(2C)$ with centers in the respective disks. By subadditivity, we can choose one disk from each cover, with centers $a'$ and $b'$, whose intersections $A'$ with $A$ and $B'$ with $B$ satisfy $p(A')\ge p(A)/N$ and $p(B')\ge p(B)/N$. Then $a',b'\in D''$ and
\[
    4C\cdot\frac{t}{2C}=2t\le |a'-b'|\le 2|a-b|\le\eps'.
\]
Applying the first part of the proof to $A',B'$ gives the result.
\end{proof}

\begin{proof}[Proof of Theorem~\ref{thm:applications}(d)]
As in the proof of Theorem~\ref{thm:applications}(c), Lemma~\ref{lem:sle-points} gives~\eqref{eq:P1},~\eqref{eq:P2}, and hypothesis~\ref{conc:ball} of Lemma~\ref{lem:concentration}. Proposition~\ref{prop:fk-sep} gives hypothesis~\ref{conc:sep} with $L=4$. Thus Lemma~\ref{lem:concentration} gives~\eqref{eq:J}. The result follows from Theorem~\ref{thm:main}.
\end{proof}

\subsection{Preliminaries on FK percolation}\label{f:sec:inputs}

In this subsection, we review the definition and some basic properties of FK percolation. We refer to~\cite{DMT21} for more details.

Fix $1\le q<4$. We work on $\eta\mathbb Z^2$ at $p_c=\sqrt q/(1+\sqrt q)$ and write $\omega_e$ for the state of an edge $e$. On a finite graph $G=(V,E)$ with boundary condition $\xi$, the probability of $\omega\in\{0,1\}^E$ is
\[
    \phi_G^\xi(\omega)=\frac{1}{Z_G^\xi}\,p_c^{|\omega|}(1-p_c)^{|E|-|\omega|}q^{k_\xi(\omega)},
\]
where $|\omega|$ is the number of open edges and $k_\xi(\omega)$ is the number of open clusters after identifying vertices according to $\xi$. We write $\phi_\eta$ for the infinite-volume measure on $\eta\mathbb Z^2$; see~\cite[Section 1.2]{DMT21}.

\begin{figure}[htbp]
    \centering
    \input{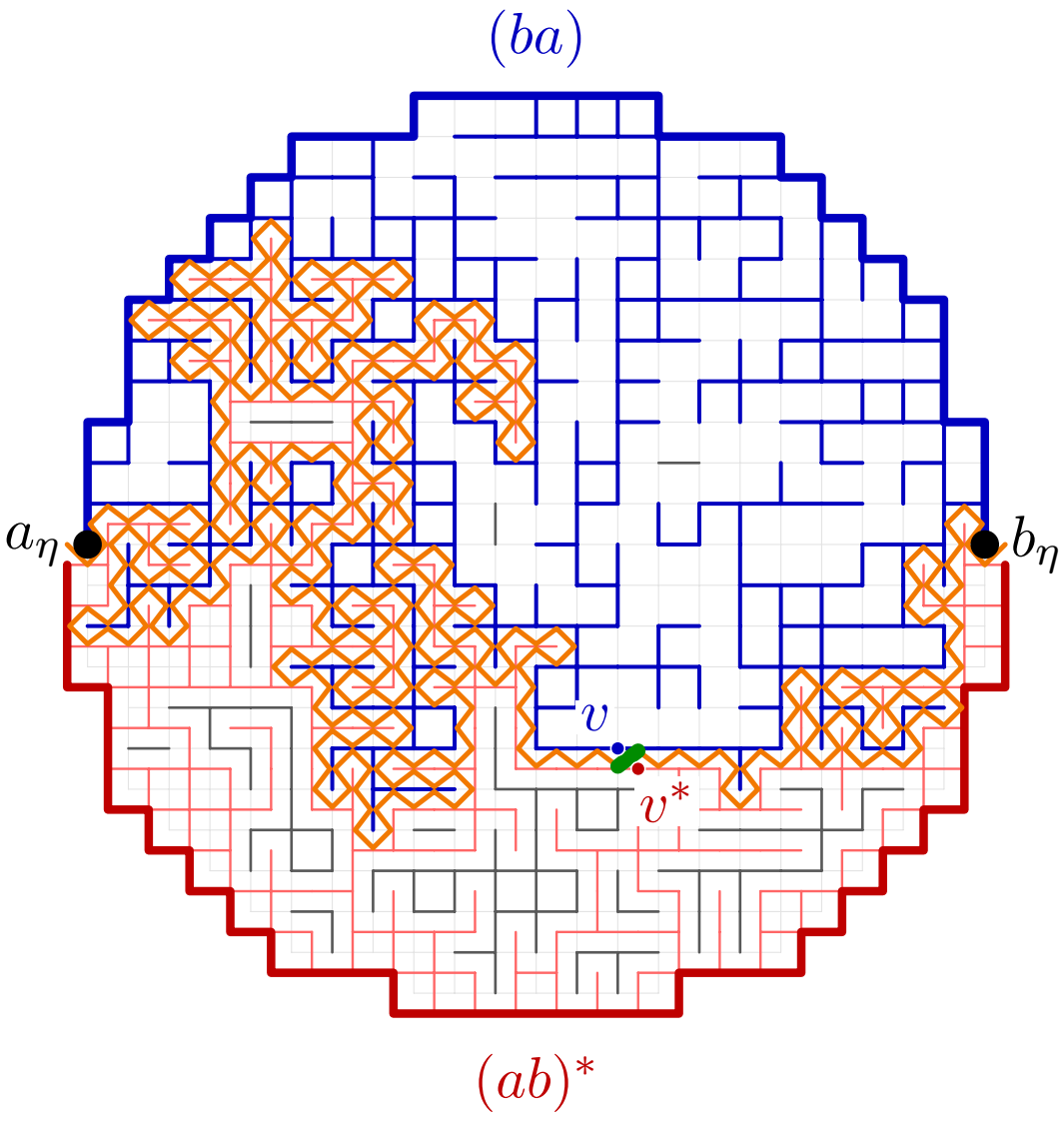}
    \caption{A sample of critical bond percolation ($q=1$) with Dobrushin boundary conditions. The arc $(ba)$ is wired (thick blue) and the dual arc $(ab)^*$ is thick red. Open edges in the cluster of $(ba)$ are blue, other open edges are grey, and open dual edges in the dual cluster of $(ab)^*$ are red. The interface $\gamma^\eta$ (orange) passes through the medial edge $(v,v^*)$ (green).}
    \label{f:fig:dobrushin}
\end{figure}

The dual graph has a vertex $v^*$ at the center of each face and an edge $e^*$ crossing each edge $e$. The edge $e^*$ is open exactly when $e$ is closed. See Figure~\ref{f:fig:dobrushin}. The medial graph has a vertex $m_e$ at the midpoint of each edge $e$. Each medial edge separates a vertex $v$ from a dual vertex $v^*$. We denote it by $(v,v^*)$ and call $v$ and $v^*$ its primal and dual sides. At $m_e$ the four medial edges are paired into two turns, around the two adjacent dual vertices if $e$ is open and around the two endpoints of $e$ if $e$ is closed. We draw the two turns slightly apart. The resulting curves are the interfaces between open and dual open clusters.

Let $\mathbb D_\eta$ be a simple square-lattice polygon with marked boundary points $a_\eta,b_\eta$, as in Section~\ref{f:sec:limit}. Write $(ab)$ for the boundary arc from $a_\eta$ to $b_\eta$ in the counterclockwise direction, and $(ba)$ for the other arc. The law $\PP^\eta$ has free boundary conditions on $(ab)$ and wired boundary conditions on $(ba)$. We draw the edges along $(ba)$ as open, since their endpoints are already identified. The free arc gives rise to the wired dual arc $(ab)^*$. The interface $\gamma^\eta$ separates the open cluster of $(ba)$ from the dual open cluster of $(ab)^*$. In particular,
\begin{equation}\label{f:eq:hit}
    \{\gamma^\eta\text{ hits }T\}=\bigcup_{(v,v^*)\in T} \{v\longleftrightarrow(ba),\ v^*\xleftrightarrow{*}(ab)^*\},
\end{equation}
where the two connections are by open and dual open paths, respectively. Indeed, the two sides of each edge of $\gamma^\eta$ are connected to the corresponding arcs along the interface. Conversely, if the interface through $(v,v^*)$ were a loop, it would enclose one of the two sides. See Figure~\ref{f:fig:dobrushin}.

\emph{Arm events.}
We refer to primal and dual as the two colors, and use $1$ for primal and $0$ for dual. Let $\Lambda_t(x)$ be the box induced by
\[
    x_\eta+\eta\{-n,\ldots,n\}^2,\qquad n=\lfloor t/\eta\rfloor,
\]
where $x_\eta$ is the nearest vertex to $x$, with ties broken by a fixed rule. We omit $x$ when $x=0$. The boundary $\partial\Lambda_t$ consists of the vertices of $\Lambda_t$ with a neighbour outside $\Lambda_t$.

The edges of $\Lambda_t$ are those with both endpoints in $\Lambda_t$, including those along its sides. Let $\Omega_t$ be the square of half-side $(n+1/2)\eta$ centered at $x_\eta$. Its boundary contains the midpoints of the edges leaving $\Lambda_t$ and the centers of the exterior faces adjacent to its sides. A primal arm to the boundary of $\Lambda_t$ ends on $\partial\Lambda_t$. A dual arm ends on $\partial\Omega_t$ and uses only duals of edges of $\Lambda_t$.

A target $T$ lies in $\Lambda_R$ if each $(v,v^*)\in T$ has $v\in\Lambda_R$ and $v^*$ at the center of a face of $\Lambda_R$. For $t\ge R$, let $\mathcal A_{10}(T;t)$ be the event that for some $(v,v^*)\in T$ there are a primal arm from $v$ and a dual arm from $v^*$ to the boundary of $\Lambda_t$. Write
\[
    \alpha_2^\eta(T;t)=\phi_\eta(\mathcal A_{10}(T;t)).
\]
For a target in $\Lambda_R(x)$, we use the same notation, with all boxes centered at $x$. Truncating the arms at their first visits to a smaller boundary shows that $\mathcal A_{10}(T;t)$ decreases in $t$.

Let $\mathcal A_\sigma(x;r,R)$ be the event of disjoint arms across the annulus between $\Lambda_r(x)$ and $\Lambda_R(x)$, with colors given in counterclockwise order by $\sigma$. Write $\mathcal A_\sigma^+(x;r,R)$ when the arms are required to lie in a half-plane bounded by a coordinate line through $x$. In particular, $\alpha_2^\eta(r,R)=\phi_\eta(\mathcal A_{10}(0;r,R))$.

\emph{RSW estimates and mixing properties.}
Given the edges outside a finite set, the conditional law on this set is the random-cluster measure with the boundary identifications induced by the outside configuration. It satisfies the FKG inequality and is stochastically increasing in the boundary wiring. The conditional probability that an edge is open given all other edges is either $p_c$ or $p_c/(p_c+q(1-p_c))$. In particular, given all other edges, any prescription of the states of $k$ edges has conditional probability at least $c_3^k$ for a constant $c_3>0$ (finite energy).

Let $\phi$ be either $\phi_\eta$ or $\PP^\eta$. We use the following estimates.
\begin{enumerate}[label=(\roman*)]
    \item \emph{RSW estimates}~\cite[Equation (1.11)]{DMT21}. For every rectangle $\mathcal Q$ of bounded aspect ratio with sides at least a fixed number of mesh steps, we have
    \begin{equation}\label{f:eq:cross}
        \phi\bigl(\mathcal Q\text{ has a horizontal primal crossing} \mid \text{the edges outside }\mathcal Q\bigr)\ge c
    \end{equation}
    and similarly for vertical and dual crossings. Here $c$ depends only on $q$ and the bound on the aspect ratio, and not on $\eta$ or the induced boundary conditions.
    \item \emph{Mixing property}~\cite[Equation (2.4)]{DMT21}. For an event $\mathcal E$ depending only on the edges of $\Lambda_r(x)$, we have almost surely
    \begin{equation}\label{f:eq:mix}
        c\,\phi_\eta(\mathcal E)\le \phi\bigl(\mathcal E\mid\text{the edges outside }\Lambda_{2r}(x)\bigr) \le C\,\phi_\eta(\mathcal E).
    \end{equation}
    \item \emph{Arm estimates.} We use the half-plane three-arm estimate. For scales above a fixed multiple of the mesh,
    \begin{equation}\label{f:eq:3arm}
        \phi_\eta(\mathcal A_{101}^+(x;r,R))+\phi_\eta(\mathcal A_{010}^+(x;r,R)) \le C(r/R)^2,\qquad r\le R.
    \end{equation}
    This follows from~\cite[Proposition 6.6]{DMT21} and duality.
\end{enumerate}

The next lemma allows us to add crossings of both colors to an event which need not be increasing in all the edges.

\begin{lemma}\label{f:lem:glue}
Let $Y_1,Y_0$ be disjoint finite sets of edges. Suppose that $\mathcal E$ is increasing in the edges of $Y_1$ and decreasing in those of $Y_0$. Let $\mathcal E_1$ be an increasing event supported in $Y_1$ and $\mathcal E_0$ a decreasing event supported in $Y_0$. If for $i=0,1$ the conditional probability of $\mathcal E_i$ given the edges outside $Y_i$ is at least $\lambda_i$, then
\begin{equation}\label{f:eq:harris}
    \phi(\mathcal E\cap\mathcal E_1\cap\mathcal E_0) \ge\lambda_1\lambda_0\,\phi(\mathcal E).
\end{equation}
\end{lemma}

\begin{proof}
Condition on the edges outside $Y_1$. By the FKG inequality for the conditional law,
\[
    \phi(\mathcal E\cap\mathcal E_1\mid Y_1^c) \ge\phi(\mathcal E\mid Y_1^c)\,\phi(\mathcal E_1\mid Y_1^c) \ge\lambda_1\,\phi(\mathcal E\mid Y_1^c),
\]
where conditioning on $Y_1^c$ means conditioning on the states of the edges there. Taking expectations gives $\phi(\mathcal E\cap\mathcal E_1)\ge\lambda_1\phi(\mathcal E)$. Since $Y_1\cap Y_0=\emptyset$, the event $\mathcal E\cap\mathcal E_1$ is decreasing in the edges of $Y_0$. Applying the same argument to this event and $\mathcal E_0$ proves~\eqref{f:eq:harris}.
\end{proof}

\subsection{Super strong separation lemma}\label{f:sec:sep}

In this subsection, we present the super strong separation lemma (Theorem~\ref{f:thm:sep}), whose proof is postponed to Appendix~\ref{app:strong-separation}.

Fix $R\ge10\eta$ and a target $T$ in $\Lambda_R$. We explore the interfaces from $\Lambda_R$ to $\Lambda_t$, where $R\le t\le2R$. Reveal all the edges of $\Lambda_R$. Follow both turns at the midpoint of each such edge, in both directions, until the interface closes or reaches the midpoint of an edge leaving $\Lambda_t$. In the latter case stop before revealing this edge. The midpoints on $\partial\Omega_t$ where the explored interfaces stop are called \emph{endpoints}.

\begin{figure}[htbp]
    \centering
    \input{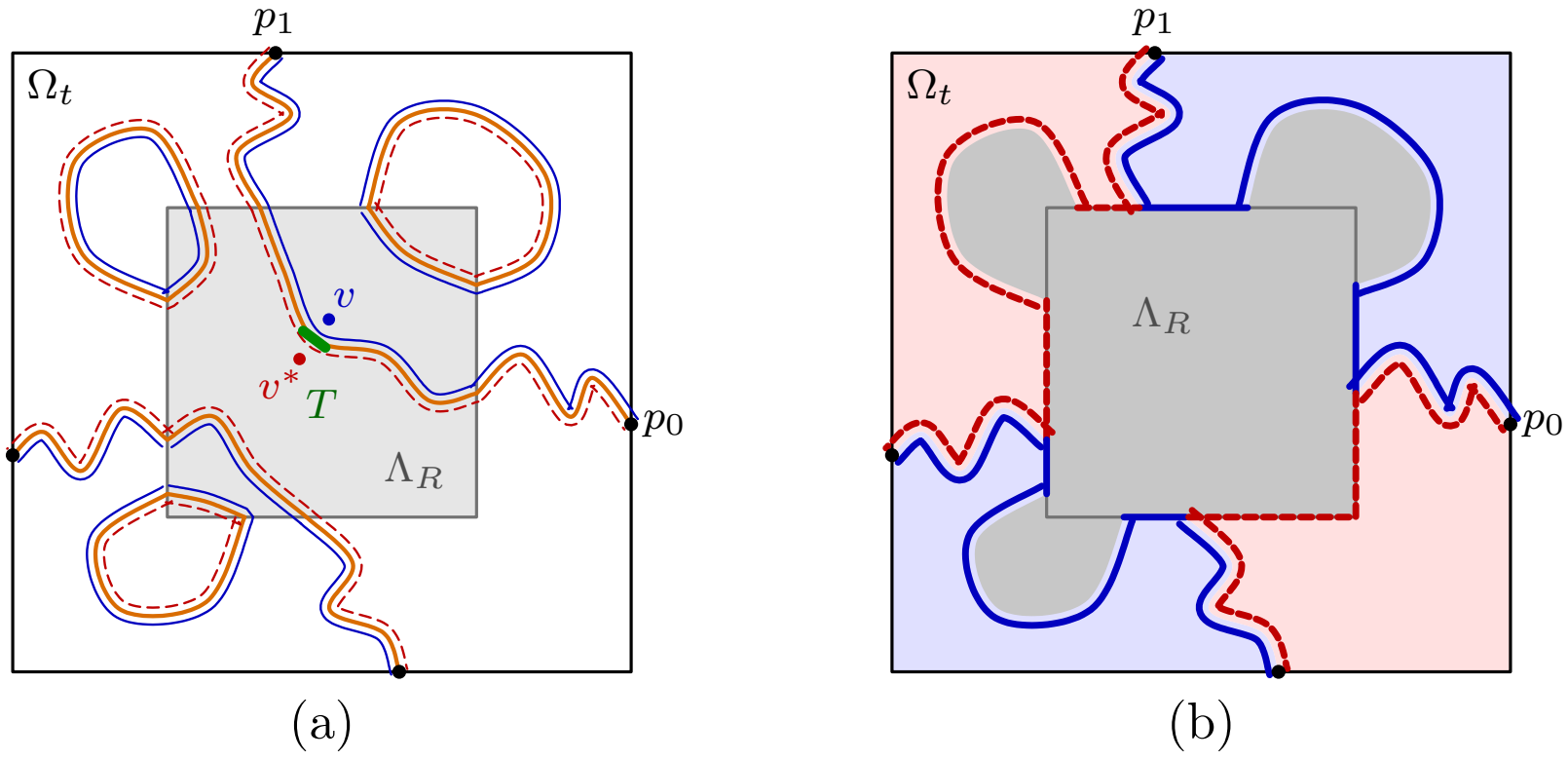}
    \caption{(a) Exploration from $\Lambda_R$ (grey) to $\partial\Omega_t$. The primal and dual sides of each explored interface (orange) are shown in solid blue and dashed red. The interface through $(v,v^*)\in T$ (green) has endpoints $p_1,p_0$. (b) The sides of the explored interfaces facing the unexplored region. The colour changes at each endpoint.}
    \label{f:fig:explore}
\end{figure}

Write $\mathcal H_t$ for the revealed history and $\Gamma_t$ for the explored interfaces. We also use $\mathcal H_t$ for the $\sigma$-algebra generated by the history. Since the next edge to be revealed is determined by the previous steps, conditioning on a history amounts to fixing the states of the revealed edges. The \emph{quality} $Q(\Gamma_t)$ is the least Euclidean distance between two endpoints, or $\infty$ if there are fewer than two. In particular, $Q(\Gamma_t)=0$ if two ends stop at the same midpoint. See Figure~\ref{f:fig:explore}.

As a consequence of the exploration, the boundary conditions imposed by $\mathcal H_t$ on the unexplored region alternate between wired and free, changing at each endpoint; see Figure~\ref{f:fig:explore}(b). We also have the following.

\begin{lemma}\label{f:lem:arms}
The event $\mathcal A_{10}(T;t)$ is determined by $\mathcal H_t$. It occurs if and only if some $(v,v^*)\in T$ lies on an explored interface with both ends on $\partial\Omega_t$. In this case, $v$ and $v^*$ are connected to the primal and dual sides of the interface at each of its ends by revealed open and dual open paths, respectively.
\end{lemma}

We now state the super strong separation lemma, which we prove in Appendix~\ref{app:strong-separation}. For a configuration $H$ of the edges of $\Lambda_R$, write $P_H=\phi_\eta[\,\cdot\mid\omega|_{\Lambda_R}=H]$.

\begin{theorem}\label{f:thm:sep}
There is a constant $c>0$, depending only on $q$, such that for any $R\ge10\eta$, any target $T$ in $\Lambda_R$ and any $H$ with $P_H[\mathcal A_{10}(T;2R)]>0$,
\begin{equation}\label{f:eq:sep}
    P_H\bigl[Q(\Gamma_{2R})>R/5\mid\mathcal A_{10}(T;2R)\bigr]\ge c.
\end{equation}
\end{theorem}

We next extend the two arms from $T$ to two prescribed rectangles. In coordinates centered at $x_\eta$, put
\[
    G_1(R)=[-R,R]\times[3R,4R], \qquad J_1(R)=[-R/2,R/2]\times[13R/4,7R/2],
\]
and let $G_0(R),J_0(R)$ be their reflections in the horizontal axis. We call a horizontal primal crossing of $J_1(R)$ a \emph{primal fence}, and a horizontal dual crossing of $J_0(R)$ a \emph{dual fence}. Let $\mathcal J_{10}(T;4R)$ be the event that for some $(v,v^*)\in T$, $v$ is joined to a primal fence and $v^*$ to a dual fence inside $\Lambda_{4R}(x)$. We require the primal path to avoid the edges of $G_0(R)$ and the dual path to avoid the duals of the edges of $G_1(R)$. Thus $\mathcal J_{10}(T;4R)$ is increasing in $G_1(R)$ and decreasing in $G_0(R)$. See Figure~\ref{f:fig:fences}(a).

\begin{corollary}\label{f:cor:fence}
There are $c>0$ and $C_3\ge10$ such that, for every $R\ge C_3\eta$ and every target $T$ in $\Lambda_R(x)$,
\begin{equation}\label{f:eq:fence}
    \phi_\eta(\mathcal J_{10}(T;4R))\ge c\,\alpha_2^\eta(T;2R).
\end{equation}
\end{corollary}

\begin{proof}
By Theorem~\ref{f:thm:sep}, the endpoints on $\partial\Omega_{2R}$ are well separated with positive conditional probability. We then extend the two arms to the fences by RSW estimates. By translation invariance, we may assume that $x=0$. Averaging~\eqref{f:eq:sep} over $H$ gives
\[
    \phi_\eta\bigl(\mathcal A_{10}(T;2R)\cap\{Q(\Gamma_{2R})>R/5\}\bigr) \ge c\,\alpha_2^\eta(T;2R).
\]
Fix a history $\mathcal H_{2R}$ in this event. By Lemma~\ref{f:lem:arms} we can choose an edge $(v,v^*)\in T$ whose interface has two ends $p_1,p_0$ on $\partial\Omega_{2R}$. Following the primal sides of the explored interfaces from $p_1$ to the next endpoint, we obtain an open path $I_1$ connected to $v$. Similarly, from $p_0$ we obtain a dual open path $I_0$ connected to $v^*$; see Figure~\ref{f:fig:explore}(b). Each $I_i$ separates $\Lambda_R$ from an arc of $\partial\Omega_{2R}$ of length at least $R/5$, and the region between $I_i$ and this arc is unexplored. It remains to connect $I_1$ to a primal fence and $I_0$ to a dual fence.

We use two \emph{tubes}, that is, chains of a bounded number of overlapping rectangles of width $cR$ with bounded aspect ratios. The first starts in $\Lambda_R$, leaves $\Omega_{2R}$ through the arc facing $I_1$, and then crosses $J_1(R)$ vertically. The second does the same with $I_0$ and $J_0(R)$. We choose them disjoint outside $\Omega_{2R}$, each avoiding the rectangle $G_i(R)$ of the other colour.

Every primal path along the first tube from $J_1(R)$ to $\Lambda_R$ meets $I_1$. Let $Y_1$ consist of the edges of $J_1(R)$ and those edges of the first tube which lie outside $\Omega_{2R}$ or in the unexplored region facing $I_1$. Since $I_1$ is open, it follows from~\eqref{f:eq:cross}, the FKG inequality and monotonicity in the boundary conditions that, given the history and the edges outside $Y_1$, $I_1$ is joined to a primal fence with probability at least $c$. The same holds for $I_0$ and a dual fence, with a set $Y_0$ defined in the same way. Since $Y_1$ and $Y_0$ are disjoint, both connections exist with probability at least $c^2$ given the history. Integrating over the histories proves~\eqref{f:eq:fence}.
\end{proof}

\subsection{Proof of Lemma~\ref{f:thm:joint}}\label{f:sec:two}

In this section, we prove Lemma~\ref{f:thm:joint}. By Corollary~\ref{f:cor:fence}, the two arms from each target can be extended to fences at a scale of order $r$. We first prove an analogous estimate for the arms coming from the two boundary arcs (Lemma~\ref{f:lem:land}). We then join all these arms at scale $r$ using RSW estimates, which gives~\eqref{f:eq:joint}. Finally, we deduce~\eqref{f:eq:normalize} from Lemma~\ref{f:lem:land} and the interface convergence.

Choose $\rho>0$ so small that $\Lambda_{8\rho}(x)\subset\mathbb D_\eta$ whenever $\dist(x,D')\le\rho$ and $\eta$ is sufficiently small.

We also need a version of the event $\mathcal J_{10}(T;4R)$ for arms coming from the boundary. With the rectangles $G_i(u),J_i(u)$ centered relative to $x_\eta$ as in Section~\ref{f:sec:sep}, let $\mathcal G_u(x)$ be the event that a primal fence in $J_1(u)$ is joined to $(ba)$ and a dual fence in $J_0(u)$ to $(ab)^*$. Both connections must stay outside $\Lambda_{3u}(x)$, and each must avoid the rectangle $G_i(u)$ of the other colour.

\begin{lemma}\label{f:lem:land}
There are $c,c_4>0$ such that for all $x$ with $\dist(x,D')\le\rho$, $0<u\le\rho/100$ and $0<\eta\le c_4u$,
\begin{equation}\label{f:eq:land}
    \PP^\eta(\mathcal G_u(x))\ge c\,\alpha_2^\eta(u,\rho).
\end{equation}
\end{lemma}

\begin{proof}
By the separation lemma~\cite[Proposition 6.2]{DMT21} and~\eqref{f:eq:mix}, with $\PP^\eta$-probability at least $c\,\alpha_2^\eta(u,\rho)$ there are a primal and a dual arm between $\Lambda_{8u}(x)$ and $\Lambda_\rho(x)$ whose endpoints are well separated on both boundaries. As in the proof of Corollary~\ref{f:cor:fence}, we can extend these arms at the cost of a constant factor. At the inner boundary, we extend them to the fences in $J_1(u)$ and $J_0(u)$ by two disjoint tubes outside $\Lambda_{3u}(x)$, each avoiding the rectangle $G_i(u)$ of the other colour. At the outer boundary, we extend them to $(ba)$ and $(ab)^*$ by two disjoint tubes whose widths are bounded below uniformly in $x$.
\end{proof}

\definecolor{prim}{RGB}{31,90,200}
\definecolor{dual}{RGB}{200,40,40}
\definecolor{intf}{RGB}{235,140,0}
\definecolor{chain}{RGB}{40,150,80}
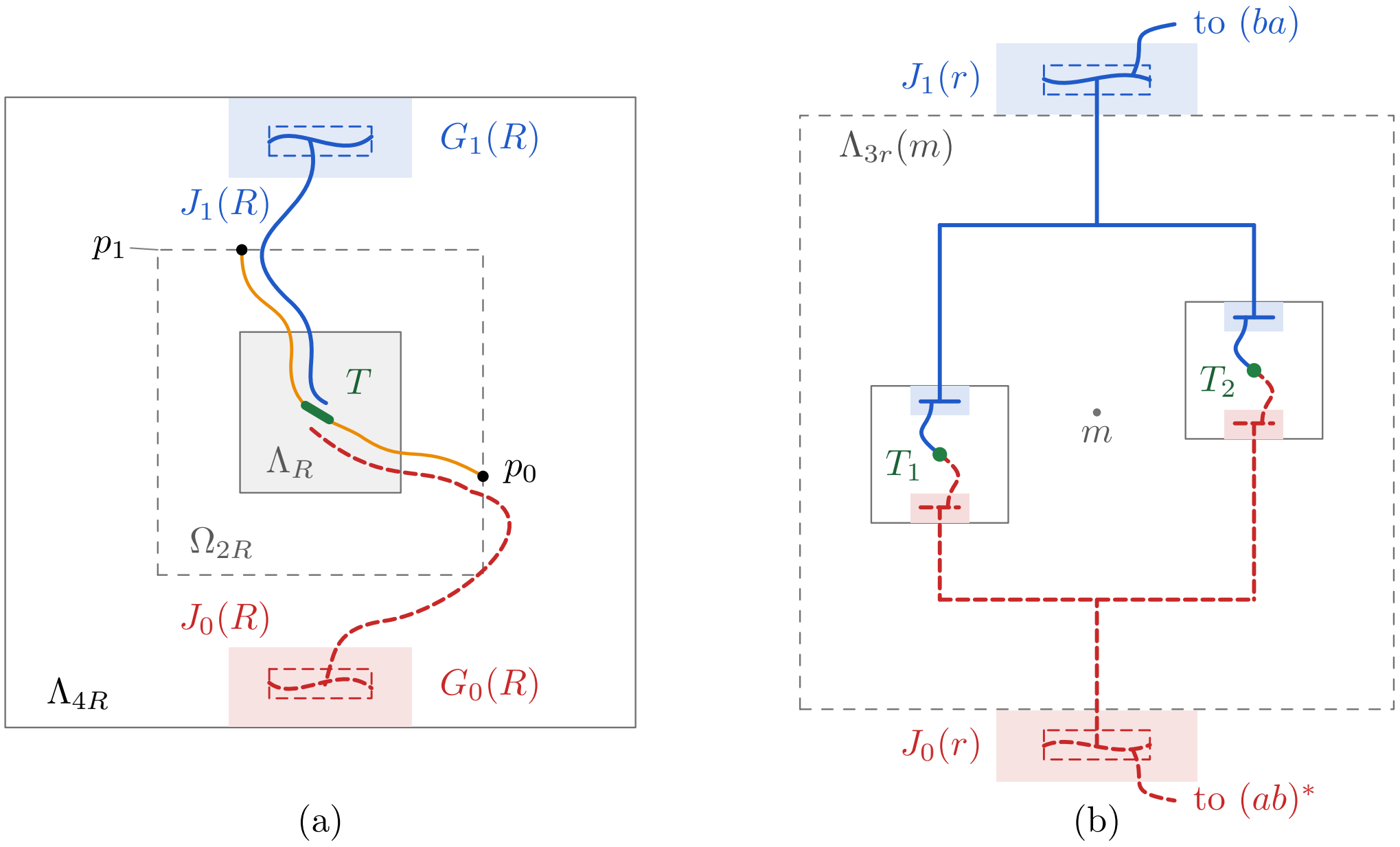
\begin{figure}[htbp]
    \centering
\begin{tikzpicture}[x=.88cm,y=.88cm,line cap=round,line join=round,font=\small,
    openpath/.style={draw=prim,line width=1.1pt},
    dualpath/.style={draw=dual,line width=1.1pt,dash pattern=on 3pt off 1.8pt},
    boxline/.style={black!55,line width=.45pt},
    target/.style={fill=chain!85!black}]
\draw[boxline] (-3.45,-3.45) rectangle (3.45,3.45);
\draw[boxline,dashed] (-1.78,-1.78) rectangle (1.78,1.78);
\draw[boxline,fill=black!6] (-.88,-.88) rectangle (.88,.88);
\foreach \sg/\col/\ty in {1/prim/openpath,-1/dual/dualpath}{
  \begin{scope}[yscale=\sg]
  \fill[\col!13] (-1,2.57) rectangle (1,3.44);
  \draw[\col,densely dashed,line width=.55pt] (-.56,2.81) rectangle (.56,3.13);
  \draw[\ty] (-.56,2.96) .. controls (-.27,3.19) and (.23,2.73) .. (.56,3.02);
  \end{scope}
}
\draw[intf,line width=.9pt] (-.86,1.78) .. controls (-.88,1.02) and (-.25,1.31) .. (-.32,.58)
    .. controls (-.37,-.03) and (.13,-.07) .. (.44,-.26)
    .. controls (.96,-.62) and (1.07,-.28) .. (1.78,-.7);
\draw[openpath] (.062,.102) .. controls (-.34,.3) and (.17,.78) .. (-.35,1.23)
    .. controls (-1.22,2.04) and (.17,2.13) .. (-.12,2.99);
\draw[dualpath] (-.1,-.18) .. controls (.72,-.88) and (1.1,-.51) .. (1.66,-.87)
    .. controls (2.7,-1.13) and (1.53,-2.15) .. (.72,-2.28)
    .. controls (.12,-2.36) and (.16,-2.65) .. (.05,-2.98);
\draw[chain!80!black,line width=2.5pt] (-.165,.077)--(.098,-.081);
\node[chain!65!black] at (.42,.34) {$T$};
\node[black!65] at (-.33,-.55) {$\Lambda_R$};
\node at (-2.30,1.8) {$p_1$};
\draw[black!50] (-2.08,1.8)--(-1.78,1.78);
\node at (2.20,-.65) {$p_0$};
\fill (-.86,1.78) circle (1.55pt) (1.78,-.7) circle (1.55pt);
\node[black!65] at (-1.08,-1.43) {$\Omega_{2R}$};
\node at (-2.65,-3.08) {$\Lambda_{4R}$};
\foreach \sg/\col/\i in {1/prim/1,-1/dual/0}{
  \node[\col] at (1.86,\sg*2.99) {$G_\i(R)$};
  \node[\col] at (-1.04,\sg*2.27) {$J_\i(R)$};
}
\node at (0,-4.49) {(a)};
\begin{scope}[shift={(8.5,0)}]
\draw[boxline,dashed] (-3.25,-3.25) rectangle (3.25,3.25);
\node[black!70] at (-2.19,2.9) {$\Lambda_{3r}(m)$};
\foreach \sg/\col/\ty in {1/prim/openpath,-1/dual/dualpath}{
  \begin{scope}[yscale=\sg]
  \fill[\col!13] (-1.1,3.26) rectangle (1.1,4.04);
  \draw[\col,densely dashed,line width=.55pt] (-.58,3.48) rectangle (.58,3.8);
  \draw[\ty] (-.58,3.65) .. controls (-.26,3.50) and (.18,3.81) .. (.58,3.64);
  \draw[\ty] (.39,3.69) .. controls (.58,4.06) and (.25,4.15) .. (.85,4.25);
  \draw[\ty] (0,3.655)--(0,2.05);
  \draw[\ty] (-1.72,2.05)--(1.72,2.05);
  \end{scope}
}
\foreach \X/\Y/\i in {-1.72/-.46/1,1.72/.46/2}{
  \begin{scope}[shift={(\X,\Y)}]
  \draw[boxline] (-.75,-.75) rectangle (.75,.75);
  \fill[prim!16] (-.32,.43) rectangle (.32,.75);
  \fill[dual!16] (-.32,-.43) rectangle (.32,-.75);
  \draw[openpath] (-.21,.58)--(.21,.58);
  \draw[dualpath] (-.21,-.58)--(.21,-.58);
  \draw[openpath] (0,.58)--(0,{2.05-\Y});
  \draw[dualpath] (0,-.58)--(0,{-2.05-\Y});
  \draw[openpath] (0,0) .. controls (-.4,.31) and (-.08,.26) .. (-.09,.58);
  \draw[dualpath] (0,0) .. controls (.4,-.31) and (.08,-.26) .. (.09,-.58);
  \fill[target] (0,0) circle (2pt);
  \node[chain!65!black] at (-.39,-.12) {$T_\i$};
  \end{scope}
}
\node[black!65,below] at (0,0) {$m$};
\fill[black!55] (0,0) circle (1.1pt);
\node[prim,right] at (.9,4.25) {to $(ba)$};
\node[dual,right] at (.9,-4.25) {to $(ab)^*$};
\node[prim,left] at (-1.1,3.65) {$J_1(r)$};
\node[dual,left] at (-1.1,-3.65) {$J_0(r)$};
\node at (0,-4.49) {(b)};
\end{scope}
\end{tikzpicture}
    \caption{(a) On $\mathcal J_{10}(T;4R)$, the two sides of an edge of $T$ are joined to the horizontal crossings of $J_1(R)$ and $J_0(R)$. The shaded rectangles are $G_1(R)$ and $G_0(R)$. (b) The two local events and $\mathcal G_r(m)$, with the scales adjusted for clarity. The solid blue paths join both targets to $(ba)$, and the dashed red paths join them to $(ab)^*$.}
    \label{f:fig:fences}
\end{figure}

\begin{proof}[Proof of Lemma~\ref{f:thm:joint}]
Let $r=|x_1-x_2|\le\eps$, where $\eps\le\rho/100$, and put $R=r/100$ and $m=(x_1+x_2)/2$. Let $C_3$ and $c_4$ be as in Corollary~\ref{f:cor:fence} and Lemma~\ref{f:lem:land}. Choose $C$ in the statement so large that $r/C\le R$, $R\ge C_3\eta$ and $\eta\le c_4r$ whenever $\eta\le r/C$. Write
\[
    \pi_i=\PP^\eta(\gamma^\eta\text{ hits }T_i),\qquad \pi_{12}=\PP^\eta(\gamma^\eta\text{ hits }T_1\text{ and }T_2).
\]
We show that
\begin{align}
    \pi_i &\le C'\,\alpha_2^\eta(T_i;2R)\,\alpha_2^\eta(r,\rho),\qquad i=1,2,\label{f:eq:single} \\
    \pi_{12}&\ge c\,\alpha_2^\eta(T_1;2R)\,\alpha_2^\eta(T_2;2R)\,\alpha_2^\eta(r,\rho).\label{f:eq:double}
\end{align}

If $\gamma^\eta$ hits $T_i$, then by~\eqref{f:eq:hit} both $\mathcal A_{10}(T_i;2R)$ and $\mathcal A_{10}(x_i;r,\rho)$ occur. The latter event is supported outside $\Lambda_{4R}(x_i)$. Applying~\eqref{f:eq:mix} first in $\Lambda_{2R}(x_i)$ and then in $\Lambda_\rho(x_i)$ gives~\eqref{f:eq:single}.

To prove~\eqref{f:eq:double}, note that the box $\Lambda_{8R}(x_i)$ is disjoint from the other box of radius $4R$, and both enlarged boxes lie in $\Lambda_{3r}(m)$. Hence, by two applications of~\eqref{f:eq:mix}, followed by~\eqref{f:eq:fence} and~\eqref{f:eq:land},
\begin{align*}
    &\PP^\eta\bigl(\mathcal J_{10}(T_1;4R)\cap\mathcal J_{10}(T_2;4R)\cap\mathcal G_r(m)\bigr) \\
    &\qquad\ge c\,\phi_\eta(\mathcal J_{10}(T_1;4R))\,\phi_\eta(\mathcal J_{10}(T_2;4R))\,\PP^\eta(\mathcal G_r(m)) \\
    &\qquad\ge c'\,\alpha_2^\eta(T_1;2R)\,\alpha_2^\eta(T_2;2R)\,\alpha_2^\eta(r,\rho).
\end{align*}

It remains to join the three primal fences and the three dual fences. By Lemma~\ref{f:lem:glue} and~\eqref{f:eq:cross}, this can be done inside $\Lambda_{4r}(m)$ at the cost of a constant factor in probability. Here we use two disjoint families of tubes, one for each colour, which meet the supports of the three events only in the rectangles $G_1$ and $G_0$, respectively. See Figure~\ref{f:fig:fences}(b). For each $i$ the two sides of some edge of $T_i$ are then joined to the two marked arcs. By~\eqref{f:eq:hit}, $\gamma^\eta$ hits both $T_1$ and $T_2$. This proves~\eqref{f:eq:double}. Combining~\eqref{f:eq:single} and~\eqref{f:eq:double} gives~\eqref{f:eq:joint}.

Finally, fix $x\in D'$ and $0<u\le\eps$. On $\mathcal G_u(x)$ both boundary clusters meet $B(x,C'u)$ for an absolute constant $C'$, and hence $\gamma^\eta$ hits $B(x,C'u)$. By~\eqref{f:eq:land},
\[
    c\,\alpha_2^\eta(u,\rho)\le\PP^\eta(\dist(x,\gamma^\eta)\le C'u).
\]
Let $\eta\downarrow0$ at fixed $u$. By Theorem~\ref{f:thm:conv} and the Portmanteau theorem for closed sets,
\[
    \limsup_{\eta\downarrow0}\alpha_2^\eta(u,\rho) \le c^{-1}\PP(\dist(x,\gamma)\le C'u)\le C''u^s,
\]
where the last inequality follows from Lemma~\ref{lem:sle-points} provided $C'\eps\le r_0$. Decreasing $\eps$ and increasing $C$ if necessary gives~\eqref{f:eq:normalize}.
\end{proof}

\appendix

\section{Characterization of the hybrid capacity}\label{app:hybrid-capacity}

In this appendix, we prove Lemma~\ref{lem:hybrid-removal}, which characterizes the Riesz--Newtonian hybrid capacity defined in~\eqref{eq:hybrid-capacity}. We first recall some basic facts about Riesz energy. For $0<s<3$ and finite signed Borel measures $\mu,\nu$ with $I_s(|\mu|),I_s(|\nu|)<\infty$, define their mutual $s$-energy by
\[
    I_s(\mu,\nu):=\iint |x-y|^{-s}\,\mu(dx)\,\nu(dy).
\]
Note that $I_s(\mu,\mu)=I_s(\mu)$. The Riesz kernel is strictly positive definite, so this bilinear form is an inner product and satisfies the energy Cauchy--Schwarz inequality
\begin{equation}\label{eq:energy-cauchy-schwarz}
    |I_s(\mu,\nu)|\le\sqrt{I_s(\mu)I_s(\nu)};
\end{equation}
see~\cite[Section 3.1, Lemma 3.1.2 and Equation (1), and Section 8.1]{Fuglede60}. In particular, for positive measures $\mu,\nu$ of finite $s$-energy, bilinearity gives
\begin{equation}\label{eq:energy-difference}
    I_s(\mu-\nu)=I_s(\mu)+I_s(\nu)-2I_s(\mu,\nu).
\end{equation}
Let $(\mu_n)_{n\ge 1}$ and $\mu$ be measures of finite $s$-energy. We say that $\mu_n$ converges \emph{strongly in $s$-energy} to $\mu$ if $I_s(\mu_n-\mu)\to0$ as $n\to\infty$.

\begin{proof}[Proof of Lemma~\ref{lem:hybrid-removal}]
If $K$ is Newtonian polar, take $N=K$. Otherwise, call $\nu\in\mathcal P(K)$ \emph{admissible} if $I_1(\nu)<\infty$. By~\eqref{eq:hybrid-capacity}, $a=\Cap_{s;1}(K)^{-1}\in(0,\infty)$ is the infimum of $I_s$ over admissible measures. Choose an admissible minimizing sequence $\nu_n$, so that $I_s(\nu_n)\to a$. The midpoint $(\nu_n+\nu_m)/2$ is a probability measure on $K$, and~\eqref{eq:energy-cauchy-schwarz} with $s=1$ gives $I_1(\frac{\nu_n+\nu_m}{2}) \le \frac{I_1(\nu_n)+I_1(\nu_m)}{2}<\infty$. Thus, it is admissible and $I_s(\frac{\nu_n+\nu_m}{2})\ge a$. Using~\eqref{eq:energy-difference}, we obtain
\[
    I_s(\nu_n-\nu_m) =2I_s(\nu_n)+2I_s(\nu_m) -4I_s(\tfrac{\nu_n+\nu_m}{2}) \le2\bigl(I_s(\nu_n)-a\bigr) +2\bigl(I_s(\nu_m)-a\bigr).
\]
Since $I_s(\nu_n)\to a$, the right-hand side tends to zero as $n,m\to\infty$. Hence $(\nu_n)$ is Cauchy in $s$-energy. By~\cite[Section 3.3, Theorem 7.4 and Section 8.1]{Fuglede60}, there exists $\nu_*\in\mathcal P(K)$ such that $\nu_n\to\nu_*$ strongly in $s$-energy and vaguely, with
\begin{equation}\label{eq:hybrid-minimum-energy}
    I_s(\nu_*)=a.
\end{equation}
Let $\sigma\in\mathcal P(K)$ satisfy $I_1(\sigma)<\infty$, so that $I_s(\sigma)<\infty$ as well. For $0<t<1$, the probability $(1-t)\nu_n+t\sigma$ has finite Newtonian energy and is therefore admissible. Using~\eqref{eq:energy-difference} again gives
\[
    a\le I_s\bigl((1-t)\nu_n+t\sigma\bigr) =(1-t)^2I_s(\nu_n)+2t(1-t)I_s(\nu_n,\sigma)+t^2I_s(\sigma).
\]
Strong convergence in $s$-energy and~\eqref{eq:energy-cauchy-schwarz} imply $I_s(\nu_n,\sigma)\to I_s(\nu_*,\sigma)$. Letting $n\to\infty$ and using~\eqref{eq:hybrid-minimum-energy}, we obtain
\[
    0\le 2(1-t)(I_s(\nu_*,\sigma)-a)+t(I_s(\sigma)-a).
\]
Finally, letting $t\downarrow0$ yields
\begin{equation}\label{eq:hybrid-variational}
    I_s(\nu_*,\sigma)\ge a.
\end{equation}
We now define the set
\begin{equation}\label{eq:hybrid-polar-set}
    N=\Bigl\{x\in K:\int|x-y|^{-s}\,\nu_*(dy)<a \Bigr\}.
\end{equation}
By lower semicontinuity of the potential, $N$ is Borel. If $\Cap_1(N)>0$, there exists $\sigma\in\mathcal P(N)$ with $I_1(\sigma)<\infty$. Since $\sigma(N)=1$ and the potential of $\nu_*$ is strictly less than $a$ on the event $N$, we have $I_s(\nu_*,\sigma)<a$, contradicting~\eqref{eq:hybrid-variational}. Thus $\Cap_1(N)=0$. For every finite-$s$-energy probability $\tau$ carried by $K\setminus N$, we have, by~\eqref{eq:energy-cauchy-schwarz},
\[
    a\le I_s(\nu_*,\tau)\le\sqrt{aI_s(\tau)}.
\]
Thus $I_s(\tau)\ge a$ for every $\tau\in\mathcal P(K\setminus N)$, the case of infinite energy being immediate. Taking the infimum over $\tau$ and then reciprocals gives $\Cap_s(K\setminus N)\le a^{-1}$.

Conversely, let $M\subset K$ be any Borel set with $\Cap_1(M)=0$. Then, every admissible $\nu$ satisfies $\nu(M)=0$. Hence every such $\nu$ belongs to $\mathcal P(K\setminus M)$, and therefore
\[
    \inf_{\tau\in\mathcal P(K\setminus M)}I_s(\tau) \le \inf_{\substack{\nu\in\mathcal P(K)\\ I_1(\nu)<\infty}}I_s(\nu)=a.
\]
Taking reciprocals yields $\Cap_s(K\setminus M)\ge a^{-1}=\Cap_{s;1}(K)$. Thus every set in the minimum in~\eqref{eq:hybrid-removal} gives a value at least $\Cap_{s;1}(K)$, and $N$ attains this value, proving~\eqref{eq:hybrid-removal}.
\end{proof}

\section{Conformal estimates}\label{app:conformal}

In this appendix, we prove several conformal estimates used in Section~\ref{sec:simple}.

\begin{lemma}[Koebe estimates]\label{s:lem:koebe}
Let $\Omega\subsetneq\mathbb C$ be simply connected and let $a\in\Omega$.
\begin{enumerate}[label=(\roman*)]
    \item The conformal radius satisfies
    \[
        \dist(a,\partial\Omega) \le \CR(a;\Omega)\le 4\dist(a,\partial\Omega).
    \]
    \item Write $r=\dist(a,\partial\Omega)$ and fix $\vartheta \in (0,1)$. If $f$ is univalent on $\Omega$, then
    \[
        |f'(w)| \asymp |f'(a)| \qquad \text{for every } |w-a|\le \vartheta r,
    \]
    where the implicit constant depends only on $\vartheta$. Moreover, for every $0<\rho\le\vartheta r$, there are $c_\vartheta,C_\vartheta>0$ depending only on $\vartheta$ such that
    \[
        B(f(a),c_\vartheta \rho |f'(a)|) \subset f(B(a,\rho)) \subset B(f(a),C_\vartheta \rho |f'(a)|).
    \]
    \item Let $K \subset \mathbb C$ be a nontrivial compact set containing $a$, such that $\widehat{\mathbb C} \setminus K$ is simply connected. If $R_K=\max_{w\in K}|w-a|$, then
    \[
        R_K/4 \le \operatorname{lcap}(K) \le R_K.
    \]
\end{enumerate}
\end{lemma}

\begin{proof}
Part (i) follows from the Schwarz lemma and the Koebe quarter theorem; see~\cite[Lemma 2.1 and Theorem 3.16]{Law05}. Part (ii) follows from the distortion theorem~\cite[Theorem 3.20]{Law05} and the growth theorem~\cite[Theorem 3.21]{Law05}.

For (iii), let $U$ be the image of $\widehat{\mathbb C} \setminus K$ under the inversion $w \mapsto 1/(w-a)$, then $U$ is a simply connected domain containing $0$, with $\dist(0,\partial U)=R_K^{-1}$ and $\CR(0;U)=\operatorname{lcap}(K)^{-1}$. Applying (i) to $U$ at $0$ gives (iii).
\end{proof}

\begin{lemma}[Uniform distortion estimates for annuli]\label{s:lem:ann-derivative}
There exist absolute constants $\varepsilon_1,\delta_1 \in (0,1/4)$ and $0<c<C$ such that the following holds. Let $E \subset B_{\varepsilon_1}$ be a nontrivial compact set containing $0$, and let $\psi: \mathbb D \setminus E \to \mathbb A_m$ be a conformal bijection mapping $\partial \mathbb D$ onto $\partial \mathbb D$. Then $\psi$ extends analytically across $\partial\mathbb D$, and
\begin{equation}\label{s:eq:bi-Lipschitz}
    c|z_1-z_2| \le |\psi(z_1)-\psi(z_2)| \le C|z_1-z_2|, \qquad \text{for } 1-\delta_1 \le |z_1|,|z_2| \le 1.
\end{equation}
In particular, we have $c(1-|z|) \le 1-|\psi(z)| \le C(1-|z|)$ for every $z$ with $1-\delta_1 \le |z| \le 1$, and $c \le |\psi'(\zeta)| \le C$ for every $\zeta \in \partial \mathbb D$.
\end{lemma}

\begin{proof}
By Schwarz reflection, $\psi$ extends conformally to the annulus $\{z \in \mathbb C: 1/2<|z|<2\}$. Since $E \subset B_{\varepsilon_1}$, monotonicity of annulus modulus gives $e^{-m} \le \varepsilon_1$. Thus, by~\cite[Lemma 3.3]{Law11MC}, taking $\varepsilon_1>0$ sufficiently small ensures that $1/2 \le |\psi'(\zeta)| \le 2$ for every $\zeta \in \partial \mathbb D$. Integrating along $\partial \mathbb D$ for $\psi$ and $\psi^{-1}$ shows that~\eqref{s:eq:bi-Lipschitz} holds for $z_1,z_2 \in \partial \mathbb D$.

Moreover, applying Lemma~\ref{s:lem:koebe}(ii) on $B(\zeta,1/4)$ and using the derivative bounds above, we obtain absolute constants $0<c<C$ such that, uniformly in $\zeta \in \partial \mathbb D$,
\[
    c|z_1-z_2| \le |\psi(z_1)-\psi(z_2)| \le C |z_1-z_2| \qquad \text{for every } z_1,z_2 \in B(\zeta,1/16).
\]

Choose $\delta_1 \in (0,1/128)$ sufficiently small, depending only on $c$ and $C$. Let $z_1,z_2$ satisfy $1-\delta_1 \le |z_1|,|z_2|\le 1$, and set $\zeta_j=z_j/|z_j|$ for $j=1,2$ and $d=|z_1-z_2|$. If $d<1/32$, then $z_1,z_2 \in B(\zeta_1,1/16)$, so~\eqref{s:eq:bi-Lipschitz} follows directly from the preceding estimate.

Suppose instead $d \ge 1/32$. Since $|z_j-\zeta_j| \le \delta_1$ for $j=1,2$, we have $d-2\delta_1 \le |\zeta_1-\zeta_2| \le d+2\delta_1$. The boundary estimate then gives $c(d-2\delta_1) \le |\psi(\zeta_1)-\psi(\zeta_2)| \le C(d+2\delta_1)$. On the other hand, the preceding estimate yields $|\psi(z_j)-\psi(\zeta_j)| \le C\delta_1$ for $j=1,2$. Hence, by the triangle inequality, $|\psi(z_1)-\psi(z_2)| \le C(d+4\delta_1)$ and $|\psi(z_1)-\psi(z_2)| \ge cd-2(c+C)\delta_1$. Since $d\ge 1/32$, taking $\delta_1$ sufficiently small gives $|\psi(z_1)-\psi(z_2)| \asymp d$, with absolute implicit constants. This proves~\eqref{s:eq:bi-Lipschitz}, from which the remaining assertions follow immediately.
\end{proof}

\begin{lemma}[Conformal images of annular spirals]\label{s:lem:annular-spiral}
Let $\varepsilon_1 \in (0,1/4)$ be as in Lemma~\ref{s:lem:ann-derivative}. There exists an absolute constant $C>1$ such that the following holds. Let $0<r \le R$ and $0<R'<\varepsilon_1 r$. Suppose that $V \subseteq \mathbb C$ is a simply connected domain containing $B_r$, and that $F \subset B_{\varepsilon_1 r}$ is a connected compact set containing $0$. Let $f:V \setminus F \to \mathbb A_m$ be a conformal bijection mapping $\partial V$ onto $\partial \mathbb D$. Let $u$ and $x$ be prime ends of $V \setminus F$ on the outer and inner boundary components, respectively. Assume that there exist a simple curve in $V \cap B_R$ joining $0$ to $u$, and a simple curve in $\widehat{\mathbb C} \setminus (F \cup \overline{B_{R'}})$ joining $\infty$ to $x$. Choose $\theta,\phi \in \mathbb R$ such that $f(u)=e^{i\theta}$, $f(x)=e^{-m+i\phi}$ and $|\phi-\theta| \le 4\pi$, and define the curve $\sigma:[0,1] \to \overline{\mathbb A_m}$ by
\[
    \sigma(t)=e^{-mt} \, e^{i((1-t)\theta+t\phi)}, \qquad 0 \le t \le 1.
\]
Then $f^{-1}(\sigma) \subset B_{CR} \setminus \overline{B_{R'/C}}$.
\end{lemma}

\begin{proof}
We first prove that $f^{-1}(\sigma(0,1)) \subset B_{CR}$, using only the assumption at $u$.

Let $g:V \to \mathbb D$ be conformal with $g(0)=0$, and write $v=g(u) \in \partial \mathbb D$ and $E=g(F)$. By the Schwarz lemma, we have $E \subset B_{\varepsilon_1}$, so Lemma~\ref{s:lem:ann-derivative} applies to $\psi=f \circ g^{-1}:\mathbb D \setminus E \to \mathbb A_m$. Moreover, monotonicity of annulus modulus gives $e^{-m} \le \varepsilon_1<1/4$.

Let $\ell$ be the given simple curve from $0$ to $u$ in $V \cap B_R$, and let $[0,v)$ be the radial segment from $0$ to $v$ in $\mathbb D$. By the diameter version of the Gehring--Hayman inequality~\cite[Theorem 4.20]{Pom92}, we have $\diam(g^{-1}([0,v))) \le c \diam(\ell) \le 2cR$, where $c$ is an absolute constant. Since $\dist(0,\partial V) \le R$, it follows that for every point $w$ on the segment $[0,v)$,
\begin{equation}\label{s:eq:radial-bound}
    |g^{-1}(w)| \le 2cR, \qquad \dist(g^{-1}(w),\partial V) \le (2c+1)R.
\end{equation}

For $0<t<1$, the triangle inequality, together with $e^{mt}-1 \ge mt$, yields
\[
    \frac{|\sigma(t)-f(u)|}{1-|\sigma(t)|} \le 1+\frac{|\phi-\theta| t}{e^{mt}-1} \le 1+\frac{4\pi}{\log 4}.
\]
Write $z_t=\psi^{-1}(\sigma(t))$. If $1-\delta_1 \le |z_t| \le 1$, then the preceding bound and Lemma~\ref{s:lem:ann-derivative} imply $|z_t-v| \le C|\sigma(t)-f(u)| \le C'(1-|z_t|)$. If $|z_t|<1-\delta_1$, the same bound follows from $|z_t-v| \le 2$ and $1-|z_t|>\delta_1$. Hence there exists an absolute constant $A \ge 1$ such that $|z_t-v| \le A(1-|z_t|)$ for every $0<t<1$.

Fix $t \in (0,1)$, write $z=z_t$, and set $y=|z|v$. Then $|z-y| \le (A+1)(1-|z|)$ and $|y|=|z|$. It follows that
\[
    \left| \frac{z-y}{1-\bar{y}z} \right|^2=\frac{|z-y|^2}{|z-y|^2+(1-|z|^2)^2} \le \frac{(A+1)^2}{1+(A+1)^2}:=\rho^2<1,
\]
where $\rho \in (0,1)$ is an absolute constant. Let $\tau_y(w)=(y+w)/(1+\bar{y}w)$ be an automorphism of $\mathbb D$. Since $|\tau_y^{-1}(z)| \le \rho$, applying Lemma~\ref{s:lem:koebe}(ii) to $g^{-1} \circ \tau_y$ at $0$ with $\vartheta=(1+\rho)/2$, followed by Lemma~\ref{s:lem:koebe}(i), yields
\[
    |g^{-1}(z)-g^{-1}(y)| \le C \CR(g^{-1}(y);V) \le 4C \dist(g^{-1}(y),\partial V).
\]
Since $y$ lies on the segment $[0,v)$, by~\eqref{s:eq:radial-bound} and the triangle inequality,
\[
    |f^{-1}(\sigma(t))|=|g^{-1}(z_t)| \le (2c+4C(2c+1))R.
\]
This proves $f^{-1}(\sigma) \subset B_{CR}$, after increasing $C$ if necessary.

We now show that $f^{-1}(\sigma) \subset \widehat{\mathbb C} \setminus \overline{B_{R'/C}}$.

Consider the inversion $z \mapsto 1/z$, let $V^*$ and $F^*$ be the images of $\widehat{\mathbb C} \setminus F$ and $\widehat{\mathbb C} \setminus V$, respectively. Then $V^*$ is a simply connected domain containing $\overline{B_{1/(\varepsilon_1 r)}}$, and $F^* \subset \overline{B_{1/r}}$ is a connected compact set containing $0$. Moreover, under the inversion, the given simple curve from $\infty$ to $x$, lying in $\widehat{\mathbb C} \setminus (F \cup \overline{B_{R'}})$, becomes a simple curve from $0$ to $1/x$ lying in $V^* \cap B_{1/R'}$.

Define $f^*(w)=e^{-m}/f(1/w)$. Then $f^*$ maps $V^* \setminus F^*$ conformally to $\mathbb A_m$ and maps $\partial V^*$ onto $\partial \mathbb D$. The curve $\sigma^*(t)=e^{-m}/\sigma(1-t)$ has the same form as $\sigma$. Applying the preceding argument (which remains valid with closed balls) gives $|(f^*)^{-1}(\sigma^*(t))|\le C/R'$, or equivalently $|f^{-1}(\sigma(t))| \ge R'/C$. Combining these two bounds and increasing $C$ if necessary completes the proof.
\end{proof}

\section{Super strong separation}\label{app:strong-separation}

In this appendix, we prove Theorem~\ref{f:thm:sep}. The separation is \emph{super strong} in the sense that the estimate holds uniformly over the initial configuration in $\Lambda_R$, regardless of how close the endpoints on $\partial\Omega_R$ are to one another. Gassmann, Manolescu, and Mohanarangan~\cite[Theorem 8]{GMM26} recently proved the super strong separation lemma using an exploration algorithm. The half-plane version was previously obtained in~\cite{DGLZ24} for critical percolation. Our proof is different from that in~\cite{GMM26} and closer in spirit to that in~\cite[Appendix A]{GPS13} for critical percolation, and relies mainly on the half-plane three-arm estimate and a recursion over scales.

Take $R,T,H$ and $P_H$ as in the theorem, with the boxes centered at the origin. Write
\[
    A_t=\mathcal A_{10}(T;t),\qquad S=A_{2R}\cap\{Q(\Gamma_{2R})>R/5\}.
\]
All explorations start from $\Lambda_R$. Assuming $P_H[A_{2R}]>0$, we show that $P_H[S]\ge c\,P_H[A_{2R}]$.

\addtocontents{toc}{\protect\setcounter{tocdepth}{1}}
\subsection{Nearby endpoints imply three-arm events}

\begin{lemma}\label{app:lem:gap}
There exists $C>0$ such that for $R\le t<u\le 2R$ and $z\ge\eta$,
\[
    P_H[A_u\cap\{Q(\Gamma_u)<z\}] \le C\frac{Rz}{(u-t)^2}\,P_H[A_t].
\]
\end{lemma}

\begin{figure}[!htbp]
    \centering
    \begin{minipage}{.43\linewidth}
        \centering
        \input{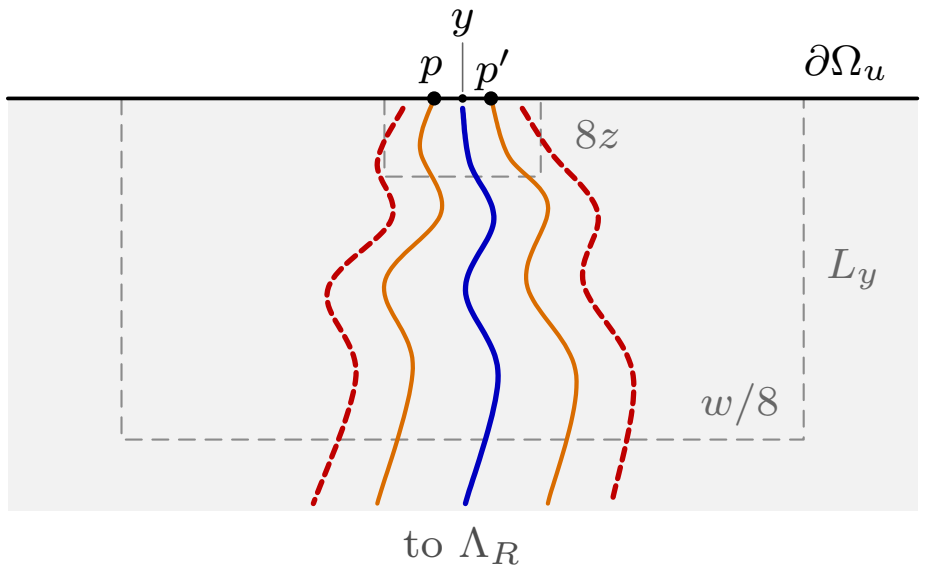}
    \end{minipage}\hfill
    \begin{minipage}{.55\linewidth}
        \caption{Two nearby endpoints $p,p'$ with a primal arc between them. The open path between the two interfaces (solid blue) and the two dual open paths on their other sides (dashed red) give three arms in $L_y$.}
        \label{app:fig:gap}
    \end{minipage}
\end{figure}

\begin{proof}
Put $w=u-t$ and let $\mathcal F_t$ be the $\sigma$-algebra generated by the edges of $\Lambda_t$. Since $A_u\subset A_t$ and both $A_t$ and $\{\omega|_{\Lambda_R}=H\}$ belong to $\mathcal F_t$, it suffices to show that
\begin{equation}\label{app:eq:gap}
    \phi_\eta[Q(\Gamma_u)<z\mid\mathcal F_t]\le C Rz/w^2.
\end{equation}
Since $w\le R$, we may assume that $z<w/64$. Cover $\partial\Omega_u$ by $O(R/z)$ disks of radius $2z$ centered at vertices $y$ of $\partial\Lambda_{u+\eta}$, and let $L_y$ be a half-plane containing $\Omega_u$ with $y$ on its boundary.

If $Q(\Gamma_u)<z$, then there are two consecutive endpoints $p,p'$ within distance $6z$ of some $y$. The interfaces ending at $p$ and $p'$ both come from $\Lambda_R$. Hence the cluster between them and the clusters on their other sides give three disjoint arms of alternating colors in $L_y$ from scale $8z$ to scale $w/8$; see Figure~\ref{app:fig:gap}. By~\eqref{f:eq:3arm} and~\eqref{f:eq:mix}, for each $y$ this has conditional probability at most $C(z/w)^2$ given $\mathcal F_t$. A union bound over $y$ proves~\eqref{app:eq:gap}.
\end{proof}

\subsection{Extending separated arms}

\begin{lemma}\label{app:lem:land}
There is a constant $C\ge1$ such that, for $4R/3\le u\le 5R/3$ and $100\eta\le z\le R$, almost surely on $A_u\cap\{Q(\Gamma_u)\ge z\}$,
\[
    P_H[S\mid\mathcal H_u]\ge C^{-1}(z/R)^C.
\]
\end{lemma}

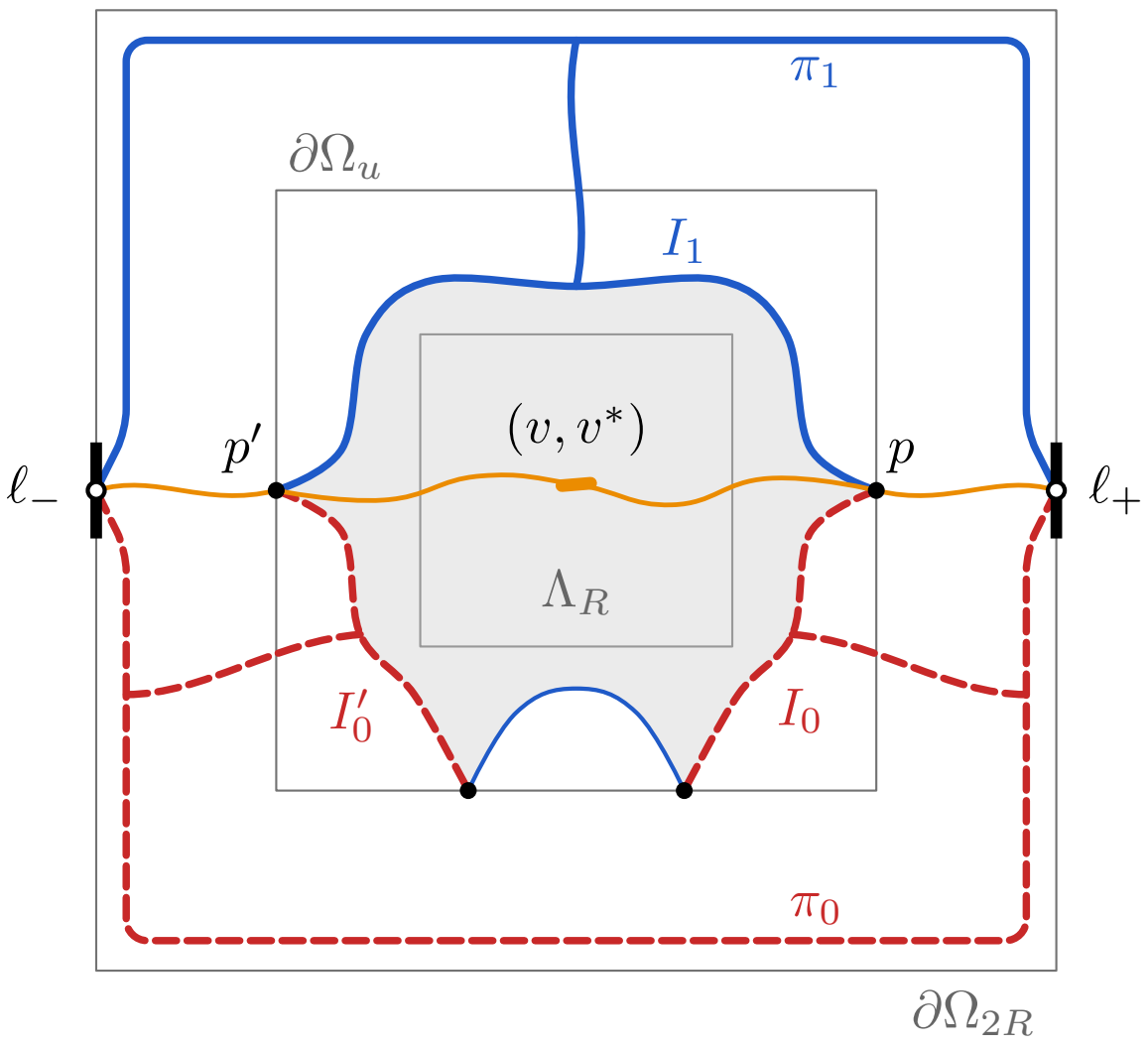
\begin{figure}[!htbp]
\centering
\begin{tikzpicture}[scale=.8,font=\small,line cap=round,line join=round,
 op/.style={draw=prim,line width=1.4pt},
 du/.style={draw=dual,line width=1.4pt,dash pattern=on 4pt off 2pt}]
\draw[black!55] (-4,-4) rectangle (4,4);
\draw[black!55] (-2.5,-2.5) rectangle (2.5,2.5);
\path[fill=black!8]
  plot[smooth,tension=.6] coordinates {(2.5,0) (1.95,.35) (1.75,1.3) (1.2,1.75) (0,1.7) (-1.2,1.75) (-1.75,1.3) (-1.95,.35) (-2.5,0)}
  -- plot[smooth,tension=.6] coordinates {(-2.5,0) (-1.95,-.35) (-1.8,-1.2) (-1.35,-1.7) (-.9,-2.5)}
  -- plot[smooth,tension=.7] coordinates {(-.9,-2.5) (-.5,-1.85) (0,-1.65) (.5,-1.85) (.9,-2.5)}
  -- plot[smooth,tension=.6] coordinates {(.9,-2.5) (1.35,-1.7) (1.8,-1.2) (1.95,-.35) (2.5,0)} -- cycle;
\draw[black!40] (-1.3,-1.3) rectangle (1.3,1.3);
\node[black!60] at (0,-.85) {$\Lambda_R$};
\node[black!60,below left] at (4,-4) {$\partial\Omega_{2R}$};
\node[black!60,above right,inner sep=2pt] at (-2.5,2.5) {$\partial\Omega_u$};
\draw[op] plot[smooth,tension=.6] coordinates {(2.5,0) (1.95,.35) (1.75,1.3) (1.2,1.75) (0,1.7) (-1.2,1.75) (-1.75,1.3) (-1.95,.35) (-2.5,0)};
\draw[du] plot[smooth,tension=.6] coordinates {(2.5,0) (1.95,-.35) (1.8,-1.2) (1.35,-1.7) (.9,-2.5)};
\draw[du] plot[smooth,tension=.6] coordinates {(-2.5,0) (-1.95,-.35) (-1.8,-1.2) (-1.35,-1.7) (-.9,-2.5)};
\draw[op,line width=.8pt] plot[smooth,tension=.7] coordinates {(.9,-2.5) (.5,-1.85) (0,-1.65) (-.5,-1.85) (-.9,-2.5)};
\draw[intf,line width=.9pt] plot[smooth,tension=.8] coordinates {(2.5,0) (1.6,.1) (.8,-.12) (0,.05) (-.8,.12) (-1.6,-.08) (-2.5,0)};
\draw[intf,line width=2.4pt] (-.12,.04)--(.12,.06);
\node[above] at (0,.12) {$(v,v^*)$};
\draw[op,rounded corners=4pt] (4,0) -- (3.75,.5) -- (3.75,3.75) -- (-3.75,3.75) -- (-3.75,.5) -- (-4,0);
\draw[du,rounded corners=4pt] (4,0) -- (3.75,-.5) -- (3.75,-3.75) -- (-3.75,-3.75) -- (-3.75,-.5) -- (-4,0);
\draw[op] (0,1.7) .. controls (.15,2.4) and (-.15,3) .. (0,3.75);
\foreach \sx in {-1,1}{
  \draw[du] ({1.8*\sx},-1.2) .. controls ({2.5*\sx},-1.25) and ({3.1*\sx},-1.7) .. ({3.75*\sx},-1.7);
  \draw[intf,line width=.9pt] ({2.5*\sx},0) .. controls ({3.1*\sx},-.15) and ({3.5*\sx},.15) .. ({4*\sx},0);
  \fill ({2.5*\sx},0) circle (2pt);
  \fill ({.9*\sx},-2.5) circle (2pt);
  \draw[line width=2.2pt,line cap=butt] ({4*\sx},-.4)--({4*\sx},.4);
  \draw[fill=white,line width=.8pt] ({4*\sx},0) circle (2pt);
}
\node[above right,inner sep=2pt] at (2.5,.05) {$p$};
\node[above left,inner sep=2pt] at (-2.5,.05) {$p'$};
\node[prim,above,inner sep=2pt] at (.9,1.8) {$I_1$};
\node[dual,below right,inner sep=1pt] at (1.62,-1.6) {$I_0$};
\node[dual,below left,inner sep=1pt] at (-1.62,-1.6) {$I_0'$};
\node[prim,below,inner sep=3pt] at (2,3.75) {$\pi_1$};
\node[dual,above,inner sep=3pt] at (2,-3.75) {$\pi_0$};
\node[right] at (4.1,0) {$\ell_+$};
\node[left] at (-4.1,0) {$\ell_-$};
\end{tikzpicture}
\caption{The event $F$. The region explored from $\Lambda_R$ to $\partial\Omega_u$ is shaded. The solid blue and dashed red paths are primal and dual, respectively, and the interfaces are in orange. The interfaces from $p$ and $p'$ reach $\partial\Omega_{2R}$ on $\ell_+$ and $\ell_-$, respectively. The other endpoints of $\Gamma_u$ are enclosed by $\pi_0$ and its connections to $I_0$ and $I_0'$.}
\label{app:fig:extend}
\end{figure}

\begin{proof}
We argue as in the proof of Corollary~\ref{f:cor:fence}, with two changes. The endpoints are now only at distance $z$ from one another, so we need $O(1+\log(R/z))$ rectangles. We also have to prevent the other interfaces from reaching $\partial\Omega_{2R}$.

Fix a history as in the statement. By Lemma~\ref{f:lem:arms}, we can choose an edge $(v,v^*)\in T$ whose interface has an end $p$ on $\partial\Omega_u$. As in the proof of Corollary~\ref{f:cor:fence}, following the two sides of the explored interfaces from $p$ to the next endpoints, we obtain an open path $I_1$ connected to $v$ and a dual open path $I_0$ connected to $v^*$. Let $p'$ be the endpoint at the other end of $I_1$, and let $I_0'$ be the dual open path on the other side of $p'$ (possibly $I_0'=I_0$). Each of these paths separates $\Lambda_R$ from an arc of $\partial\Omega_u$ of length at least $z$, and the region between them is unexplored.

Let $\ell_+$ and $\ell_-$ be the intervals of length $R/5$ centered at the midpoints of the right and left sides of $\partial\Omega_{2R}$. Let $F$ be the event that the following paths exist; see Figure~\ref{app:fig:extend}.
\begin{itemize}
    \item An open path $\pi_1$ from $\ell_-$ to $\ell_+$ in the upper half of $\Lambda_{2R}\setminus\Lambda_{11R/6}$, which is joined to $I_1$.
    \item A dual open path $\pi_0$ from $\ell_-$ to $\ell_+$ in the lower half of $\Lambda_{2R}\setminus\Lambda_{11R/6}$, which is joined to both $I_0$ and $I_0'$.
\end{itemize}
The paths $\pi_1$ and $\pi_0$ require a bounded number of rectangles. To join them to $I_1$, $I_0$ and $I_0'$, we use three disjoint tubes which start in $\Lambda_R$ and leave $\Omega_u$ through the corresponding arcs. They consist of $O(1+\log(R/z))$ rectangles of bounded aspect ratio. As in the proof of Corollary~\ref{f:cor:fence}, for $C$ large enough,
\[
    P_H[F\mid\mathcal H_u]\ge c^{C'(1+\log(R/z))}\ge C^{-1}(z/R)^C.
\]
Since $F\subset S$ (see Figure~\ref{app:fig:extend}), this proves the lemma.
\end{proof}

\subsection{Iteration over scales}\label{app:iteration}

We first give a lower bound at the initial scale.

\begin{lemma}\label{app:lem:seed}
There is a constant $C\ge1$ such that $P_H[A_{5R/3}]\ge C^{-1}(\eta/R)^C$ for $R\ge100\eta$.
\end{lemma}

\begin{proof}
Since $P_H[A_{2R}]>0$, the event $A_R$ occurs for the configuration $H$. By Lemma~\ref{f:lem:arms}, there is $(v,v^*)\in T$ whose interface has an end $p$ on $\partial\Omega_R$, where its primal and dual sides are connected to $v$ and $v^*$, respectively. We extend these two arms from $p$ to $\partial\Omega_{5R/3}$ by a construction similar to that in the proof of Lemma~\ref{app:lem:land}, starting at scale $\eta$. By finite energy, with conditional probability at least $c$ we can first extend them to distance of order $\eta$ from $\Lambda_R$ and from each other. We then use two disjoint tubes consisting of $O(1+\log(R/\eta))$ rectangles of bounded aspect ratio. Hence $P_H[A_{5R/3}]\ge c^{C'(1+\log(R/\eta))}\ge C^{-1}(\eta/R)^C$ for $C$ large enough.
\end{proof}

\begin{proof}[Proof of Theorem~\ref{f:thm:sep}]
Let $B\ge1$ be such that Lemmas~\ref{app:lem:gap},~\ref{app:lem:land} and~\ref{app:lem:seed} hold with $C=B$. For $n\ge0$ let
\[
    t_n=\left(\frac{4}{3}+\frac{2^{-n}}{3}\right)R,\qquad z_n=4^{-n}\delta R,\qquad f_n=P_H[A_{t_n}],
\]
where $0<\delta\le1$ will be chosen below. Suppose that $z_n\ge100\eta$. By Lemma~\ref{app:lem:land} with $u=t_n$, and Lemma~\ref{app:lem:gap} with $u=t_n$ and $t=t_{n+1}$,
\[
    P_H[A_{t_n}\cap\{Q(\Gamma_{t_n})\ge z_n\}]\le B(4^n/\delta)^B P_H[S],\qquad P_H[A_{t_n}\cap\{Q(\Gamma_{t_n})<z_n\}]\le 36B\delta f_{n+1}.
\]
We choose $\delta$ so small that $36B\delta\le4^{-(B+1)}$. Adding the two bounds gives
\begin{equation}\label{app:eq:rec}
    f_n\le B\delta^{-B}4^{nB}P_H[S]+4^{-(B+1)}f_{n+1}.
\end{equation}
Let $N$ be the first $n$ such that $z_n<100\eta$. Iterating~\eqref{app:eq:rec} up to $N$ and using $f_N\le1$, we get
\[
    f_0\le B\delta^{-B}P_H[S]\sum_{n=0}^{N-1}4^{-n}+4^{-(B+1)N} \le 2B\delta^{-B}P_H[S]+\left(\frac{100\eta}{\delta R}\right)^{B+1}.
\]
By Lemma~\ref{app:lem:seed}, $f_0\ge B^{-1}(\eta/R)^B$. Hence, if $R\ge C\eta$ for a large constant $C$, then the last term is at most $f_0/2$, and thus $P_H[S]\ge cf_0\ge cP_H[A_{2R}]$. The case $10\eta\le R<C\eta$ follows from finite energy.
\end{proof}

\addtocontents{toc}{\protect\setcounter{tocdepth}{\arabic{tocdepth}}}
\bibliographystyle{alpha}
\bibliography{ref}

\end{document}